\pdfoutput=1
\documentclass[reqno, 12pt]{amsart}

\def\ssign{\textsection\nobreak\hspace{1pt plus 0.3pt}}
\makeatletter
\@ifundefined{@secnumfont}{}{%
	\newif\if@sectsign \@sectsigntrue
	\def\@seccntformat#1{%
		\protect\textup{\protect\@secnumfont
			\ifnum\pdfstrcmp{#1}{section}=\z@
				\if@sectsign \protect\ssign\csname the#1\endcsname\protect\enspace
				\else \csname the#1\endcsname\protect\@secnumpunct\fi
			\else
				\csname the#1\endcsname\protect\@secnumpunct
			\fi
		}%
	}%
	\@ifundefined{appendix}{}{\g@addto@macro\appendix{\@sectsignfalse}}%
}
\makeatother

\makeatletter
\@namedef{section}{\@startsection{section}{1}%
	\z@{-.7\linespacing\@plus-\linespacing}{.5\linespacing}%
{\normalfont\scshape\centering}}
\g@addto@macro\ps@headings{\let\sectionmark\@gobble}
\let\sectionmark\@gobble
\makeatother

\makeatletter
\@ifclassloaded{amsbook}{%
	\usepackage{etoolbox}%
	\patchcmd{\chapter}{\@afterindenttrue}{\@afterindentfalse}{}{\ERROR}%
}{}
\makeatother

\usepackage[T1]{fontenc}
\usepackage{lmodern}
\usepackage[british]{babel}
\usepackage[babel]{microtype}

\usepackage{amsmath,amssymb,amsthm}
\usepackage{mathrsfs}
\usepackage{mathabx}\changenotsign
\usepackage{dsfont}
\usepackage{scalerel}
\usepackage{graphicx}
\usepackage{trimclip}
\usepackage{tikz}
\usetikzlibrary{calc}

\usepackage{geometry}
\usepackage{xcolor}
\usepackage[backref]{hyperref}
\hypersetup{
	colorlinks,
	linkcolor={red!60!black},
	citecolor={green!60!black},
	urlcolor={blue!60!black}
}

\usepackage[open,openlevel=2,atend]{bookmark}

\usepackage[abbrev,msc-links,backrefs]{amsrefs}
\usepackage{doi}

\renewcommand{\PrintDOI}[1]{\doi{#1}}

\providecommand{\cfudot}[1]{\d{\^{#1}}}

\makeatletter
\let\BR@sec@label\@empty
\let\BR@sec@href\@empty
\@namedef{BR@issec@part}{}
\@namedef{BR@issec@chapter}{}
\@namedef{BR@issec@section}{}
\@namedef{BR@issec@subsection}{}
\@namedef{BR@issec@subsubsection}{}
\AtBeginDocument{%
	\@ifpackageloaded{backref}{%
		\let\BR@org@refstepcounter\refstepcounter
		\def\refstepcounter#1{%
			\BR@org@refstepcounter{#1}%
			\@ifundefined{BR@issec@#1}{}{%
				\global\let\BR@sec@label\@currentlabel
				\global\let\BR@sec@href\@currentHref
			}%
		}%
		\let\BR@org@backout\Hy@backout
		\def\Hy@backout#1{%
			\begingroup
				\ifx\BR@sec@label\@empty\else
					\let\@currentlabel\BR@sec@label
					\let\@currentHref\BR@sec@href
				\fi
				\BR@org@backout{#1}%
			\endgroup
		}%
	}{}%
}
\makeatother

\numberwithin{equation}{section}
\numberwithin{figure}{section}
\makeatletter
\renewcommand{\thefootnote}{\@fnsymbol{\ifcase\value{footnote}\or1\or2\or3\or5\or6\or7\or8\or9\fi}}
\makeatother

\usepackage{calc}
\usepackage{enumitem}
\def\rmlabel{\upshape({\itshape \roman*\,})}

\def\alabel{\upshape(\makebox[\widthof{\itshape a}][c]{\itshape \alph*}\,)}

\def\nlabel{\upshape({\itshape \arabic*\,})}

\theoremstyle{plain}
\newtheorem{thm}{Theorem}[section]
\newtheorem{fact}[thm]{Fact}
\newtheorem{prop}[thm]{Proposition}

\newtheorem{lemma}[thm]{Lemma}

\theoremstyle{definition}
\newtheorem{dfn}[thm]{Definition}

\newtheorem{quest}[thm]{Question}

\theoremstyle{remark}
\newtheorem{rem}[thm]{Remark}
\newtheorem{clm}[thm]{Claim}

\let\eps=\varepsilon
\let\theta=\vartheta
\let\rho=\varrho
\let\phi=\varphi

\let\polishlcross=\l
\protected\def\l{\ifmmode\ell\else\polishlcross\fi}
\ifdefined{\def\l{l}}\fi

\usepackage{textcase}

\makeatletter
\def\@defbb#1{\expandafter\def\csname#1#1\endcsname{{\mathds{#1}}}}
\def\@defcal#1{\expandafter\def\csname c#1\endcsname{{\mathcal{#1}}}}
\def\@defscr#1{\expandafter\def\csname cc#1\endcsname{{\mathscr{#1}}}}
\def\@deffrak#1{\expandafter\def\csname f#1\endcsname{{\mathfrak{#1}}}}
\@tfor\next:=BCDEFGHIJKLMNOPQRTUVWXYZ\do{\expandafter\@defbb\next}
\@tfor\next:=ABCDEFGHIJKLMNOPQRSTUVWXYZ\do{\expandafter\@defcal\next}
\@tfor\next:=ABCDEFGHIJKLMNOPQRSTUVWXYZ\do{\expandafter\@defscr\next}
\@tfor\next:=ABCDEFGHIJKLMNOPQRSTUVWXYZ\do{\expandafter\@deffrak\next}
\@tfor\next:=abcdefghjklmnopqrstuvwxyz\do{\expandafter\@deffrak\next}
\makeatother
\let\Aoverring=\AA
\protected\def\AA{\ifmmode{\mathds{A}}\else\Aoverring\fi}
\let\Eszett=\SS
\protected\def\SS{\ifmmode{\mathds{S}}\else\Eszett\fi}
\ifdefined
\fi

\makeatletter
\def\moverlay{\mathpalette\mov@rlay}
\def\mov@rlay#1#2{\leavevmode\vtop{   \baselineskip\z@skip
		\lineskiplimit-\maxdimen
\ialign{\hfil$\m@th#1##$\hfil\cr#2\crcr}}}
\newcommand{\charfusion}[3][\mathord]{
	#1{\ifx#1\mathop\vphantom{#2}\fi
		\mathpalette\mov@rlay{#2\cr#3}
	}
\ifx#1\mathop\expandafter\displaylimits\fi}
\makeatother

\newcommand{\dcup}{\charfusion[\mathbin]{\cup}{\cdot}}

\newcommand{\cdotarg}{\,{\cdot}\,}

\DeclareFontFamily{U}  {MnSymbolC}{}
\DeclareSymbolFont{MnSyC}         {U}  {MnSymbolC}{m}{n}
\DeclareFontShape{U}{MnSymbolC}{m}{n}{
	<-6>  MnSymbolC5
	<6-7>  MnSymbolC6
	<7-8>  MnSymbolC7
	<8-9>  MnSymbolC8
	<9-10> MnSymbolC9
	<10-12> MnSymbolC10
<12->   MnSymbolC12}{}
\DeclareMathSymbol{\powerset}{\mathord}{MnSyC}{180}

\def\tand{\ \text{and}\ }
\def\qand{\quad\text{and}\quad}
\def\qqand{\qquad\text{and}\qquad}

\let\setminus=\smallsetminus
\let\emptyset=\varnothing

\let\to=\lra
\let\mapsto=\longmapsto
\makeatletter
\def\@shortto@sub_#1{_{\begingroup\let\to\rightarrow#1\endgroup}}
\newcommand{\@withshortto}[1]{#1\@ifnextchar_\@shortto@sub\relax}
\@for\@op:=lim,limsup,liminf,varlimsup,varliminf,varinjlim,varprojlim,projlim,injlim\do{%
	\@ifundefined{\@op}{}{%
		\expandafter\let\csname @save@\@op\expandafter\endcsname\csname\@op\endcsname
		\protected\expandafter\edef\csname\@op\endcsname{\noexpand\@withshortto\expandafter\noexpand\csname @save@\@op\endcsname}%
	}%
}
\makeatother

\makeatletter
\newcommand{\stmry@slash}[2]{%
	\hbox{\check@mathfonts
		\ifx#1\scriptstyle\fontsize{\sf@size}{\z@}\selectfont
		\else\ifx#1\scriptscriptstyle\fontsize{\ssf@size}{\z@}\selectfont
		\fi\fi
		\usefont{U}{stmry}{m}{n}\char#2}}
\newcommand{\arrownot}{\mathrel{\mathpalette\stmry@slash{"58}}}
\newcommand{\Arrownot}{\mathrel{\mathpalette\stmry@slash{"59}}}
\makeatother

\newlength\tarrowwd \newlength\tarrowmin \newlength\tarrowdp
\DeclareRobustCommand{\tarrow}[2][-1.6pt]{\settowidth\tarrowwd{$\scriptstyle#2$}%
	\addtolength\tarrowwd{10pt}\settowidth\tarrowmin{$\longrightarrow$}%
	\settodepth{\tarrowdp}{$\scriptstyle#2$}%
	\mathrel{\mathop{\ifdim\tarrowwd>\tarrowmin
		\hbox to \tarrowwd{\rightarrowfill}\else \longrightarrow \fi}%
		\limits^{\vphantom{f}\raisebox{\dimexpr#1+\tarrowdp\relax}[0pt][0pt]{$\scriptstyle#2$}}}}
\DeclareMathSymbol{\cstar}{\mathbin}{symbols}{"03}

\makeatletter
\@ifpackageloaded{mathabx}{}{%
	\DeclareFontFamily{U}{matha}{\hyphenchar\font45}%
	\DeclareFontShape{U}{matha}{m}{n}{<-11> matha10 <11-> matha12}{}%
	\DeclareSymbolFont{matha}{U}{matha}{m}{n}%
}%
\DeclareMathSymbol{\hp@RU}{\mathord}{matha}{"E1}
\DeclareMathSymbol{\hp@LU}{\mathord}{matha}{"E0}
\newcommand{\hpsc}{0.6}\newcommand{\hpgapn}{3}\newcommand{\hpbot}{0.68}
\newcommand{\hpbarb}{0.55}\newcommand{\hpoh}{0.1}\newcommand{\hpminf}{0.5}\newcommand{\hpov}{0.04}\newcommand{\hpdx}{0}
\newcommand{\rhpinL}{0.1}\newcommand{\rhpinR}{0.0}
\newcommand{\lhpinL}{0.1}\newcommand{\lhpinR}{0.0}
\newsavebox\hpA\newsavebox\hpG\newsavebox\hpB\newsavebox\hpF\newsavebox\hpL\newsavebox\hpSl
\newdimen\hp@li\newdimen\hp@L\newdimen\hp@gap\newdimen\hp@dx\newdimen\hp@bs\newdimen\hp@oh\newdimen\hp@rw\newdimen\hp@ov\newdimen\hp@ri\newdimen\hp@xi\newif\ifhp@cramp
\def\hp@nil{}
\def\@hpfirst#1#2\hp@nil{\ifcat A\noexpand#1\sbox\hpF{$\m@th\SavedStyle#1$}\else\sbox\hpF{$\m@th\SavedStyle#1#2$}\fi}
\def\@hplast#1{\ifx#1\hp@nil\else\def\@hplastv{#1}\expandafter\@hplast\fi}
\newcommand{\hp@setA}[1]{%
	\sbox\hpA{$\m@th\SavedStyle\kern-\nulldelimiterspace\radical\z@{#1}$}%
	\dimen@=1.25\fontdimen8\textfont3
	\if D\m@switch \dimen@=\fontdimen8\textfont3 \advance\dimen@.25\fontdimen5\textfont2 \fi
	\if S\m@switch \dimen@=1.25\fontdimen8\scriptfont3 \fi
	\if s\m@switch \dimen@=1.25\fontdimen8\scriptscriptfont3 \fi
	\advance\dimen@-\ht\hpA \ht\hpA=-\dimen@}
\newcommand{\hp@common}[3]{%
	\ifhp@cramp \hp@setA{#3}\else \sbox\hpA{$\m@th\SavedStyle#3$}\fi
	\@hpfirst#3\hp@nil \@hplast#3\hp@nil \sbox\hpL{$\m@th\SavedStyle\@hplastv$}%
	\hp@li=#1\wd\hpF \hp@ri=#2\wd\hpL
	\hp@L=\wd\hpA \advance\hp@L-\hp@li \advance\hp@L-\hp@ri
	\hp@bs=\hpbarb\wd\hpG \hp@oh=\hpoh\ht\hpG
	\hp@xi=\fontdimen8\textfont3
	\if S\m@switch\hp@xi=\fontdimen8\scriptfont3\fi \if s\m@switch\hp@xi=\fontdimen8\scriptscriptfont3\fi
	\hp@dx=\hpdx\wd\hpA \hp@ov=\hpov\wd\hpG}
\newcommand{\hp@overgap}{\hp@gap=\hpgapn\hp@xi \@tempdima=\hpbot\ht\hpG \advance\hp@gap-\@tempdima}
\newcommand{\hp@overbox}[2]{\mathord{\vbox{\offinterlineskip\ialign{##\cr
	\hbox to\wd\hpA{\kern#1#2\hfil}\cr
	\noalign{\kern\hp@gap}\hbox{\usebox\hpA}\cr}}}}
\newcommand{\hpdrawR}{%
	\ifdim\hp@L<\wd\hpG
		\clipbox{\dimexpr\wd\hpG-\hp@L\relax{} 0pt 0pt \dimexpr-\hp@oh\relax{}}{\usebox\hpG}%
	\else
		\hbox to\dimexpr\hp@rw+\hp@ov\relax{\cleaders\hbox{\usebox\hpSl}\hfil}\kern-\hp@ov\usebox\hpB%
	\fi}
\newcommand{\hp@bR}[3]{\hp@cramptrue
	\sbox\hpG{\scalebox{\hpsc}{$\m@th\SavedStyle\hp@RU$}}%
	\hp@common{#1}{#2}{#3}%
	\ifdim\hp@L<\hpminf\wd\hpG \hp@L=\hpminf\wd\hpG \fi
	\hp@rw=\hp@L \advance\hp@rw-\wd\hpG \advance\hp@rw\hp@bs
	\sbox\hpB{\clipbox{\dimexpr\hp@bs\relax{} 0pt 0pt \dimexpr-\hp@oh\relax{}}{\usebox\hpG}}%
	\sbox\hpSl{\clipbox{\dimexpr\wd\hpG*1/5\relax{} 0pt \dimexpr\wd\hpG*39/50\relax{} 0pt}{\usebox\hpG}}%
	\hp@overgap \hp@overbox{\dimexpr\wd\hpA-\hp@ri-\hp@L+\hp@dx\relax}{\hpdrawR}}
\newcommand{\hpdrawL}{%
	\ifdim\hp@L<\wd\hpG
		\clipbox{0pt 0pt \dimexpr\wd\hpG-\hp@L\relax{} \dimexpr-\hp@oh\relax{}}{\usebox\hpG}%
	\else
		\usebox\hpB\kern-\hp@ov\hbox to\dimexpr\hp@rw+\hp@ov\relax{\cleaders\hbox{\usebox\hpSl}\hfil}%
	\fi}
\newcommand{\hp@bL}[3]{\hp@cramptrue
	\sbox\hpG{\scalebox{\hpsc}{$\m@th\SavedStyle\hp@LU$}}%
	\hp@common{#1}{#2}{#3}%
	\ifdim\hp@L<\hpminf\wd\hpG \hp@L=\hpminf\wd\hpG \fi
	\hp@rw=\hp@L \advance\hp@rw-\wd\hpG \advance\hp@rw\hp@bs
	\sbox\hpB{\clipbox{0pt 0pt \dimexpr\hp@bs\relax{} \dimexpr-\hp@oh\relax{}}{\usebox\hpG}}%
	\sbox\hpSl{\clipbox{\dimexpr\wd\hpG*39/50\relax{} 0pt \dimexpr\wd\hpG*1/5\relax{} 0pt}{\usebox\hpG}}%
	\hp@overgap \hp@overbox{\dimexpr\hp@li+\hp@dx\relax}{\hpdrawL}}
\NewDocumentCommand\rharp{O{\rhpinL}O{\rhpinR}m}{\ThisStyle{\hp@bR{#1}{#2}{#3}}}
\NewDocumentCommand\lharp{O{\lhpinL}O{\lhpinR}m}{\ThisStyle{\hp@bL{#1}{#2}{#3}}}
\makeatother
\let\seq=\rharp

\makeatletter
\@ifpackageloaded{tikz}{}{\RequirePackage{tikz}}
\@ifpackageloaded{scalerel}{}{\RequirePackage{scalerel}}
\@ifpackageloaded{graphicx}{}{\RequirePackage{graphicx}}
\@ifpackageloaded{xcolor}{}{\RequirePackage{xcolor}}

\newcommand{\glyphscale}{1.2}
\newcommand{\glyphkern}{0.75mu}
\newcommand{\glyphdotr}{.35}
\newcommand{\glyphringr}{.30}
\newcommand{\glyphringw}{0.10cm}
\newcommand{\glyphedgew}{0.28cm}
\newcommand{\glyphcompanions}{{pi}{\pi},{d}{d},{e}{e},{ccK}{\ccK},{E}{E}}
\@namedef{glyph@skip@eee}{}

\newcommand{\gdot}[1]{\draw[fill] (#1:1) circle (\glyphdotr);}
\newcommand{\gcirc}[1]{\draw[line width=\glyphringw] (#1:1) circle (\glyphringr);}
\newcommand{\gedge}[2]{\draw[line width=\glyphedgew] (#1:1) -- (#2:1);}

\newcommand{\glyph@use}[2]{%
	\edef\glyph@now{\current@color}%
	\expandafter\ifx\csname glyph@#1@col\endcsname\glyph@now\else
		\expandafter\global\expandafter\setbox\csname glyph@#1@box\endcsname
			\hbox{\tikz{#2}}%
		\expandafter\xdef\csname glyph@#1@col\endcsname{\glyph@now}%
	\fi
	\mathord{\mkern\glyphkern
		\scaleobj{\glyphscale}{%
			\scalerel*{\usebox{\csname glyph@#1@box\endcsname}}{x}}%
		\mkern\glyphkern}%
}

\newcommand{\glyph@companion}[3]{%
	\ifcsname glyph@skip@#1#3\endcsname\else
		\ifcsname #1#3\endcsname
			\errmessage{NewGlyph: companion
				\expandafter\string\csname #1#3\endcsname\space is already defined}%
		\fi
		\expandafter\DeclareRobustCommand\csname #1#3\endcsname{#2_{\csname #3\endcsname}}%
	\fi
}
\newcommand{\NewGlyph}[2]{%
	\expandafter\newsavebox\csname glyph@#1@box\endcsname
	\expandafter\gdef\csname glyph@#1@col\endcsname{\glyph@unset}%
	\expandafter\DeclareRobustCommand\csname #1\endcsname{\glyph@use{#1}{#2}}%
	\@for\glyph@pair:=\glyphcompanions\do{%
		\expandafter\glyph@companion\glyph@pair{#1}%
	}%
}
\makeatother

\NewGlyph{vdeg}{\gdot{90}\gcirc{210}\gcirc{330}}
\NewGlyph{vv}  {\gcirc{90}\gdot{210}\gdot{330}}
\NewGlyph{pdeg}{\gcirc{90}\gdot{210}\gdot{330}\gedge{210}{330}}
\NewGlyph{vvv} {\gdot{90}\gdot{210}\gdot{330}}
\NewGlyph{ev}  {\gdot{90}\gdot{210}\gdot{330}\gedge{210}{330}}
\NewGlyph{ee}  {\gdot{90}\gdot{210}\gdot{330}\gedge{90}{330}\gedge{90}{210}}
\NewGlyph{eee} {\gdot{90}\gdot{210}\gdot{330}\gedge{90}{330}\gedge{90}{210}\gedge{210}{330}}

\newcommand{\qedge}[7]{
	\ifx\relax#4\relax
		\def\qoffs{0pt}
	\else
		\def\qoffs{#4}
	\fi

	\def\qhedge{
		($#1+#3!\qoffs!-90:#2-#3$) --
		($#2+#1!\qoffs!-90:#3-#1$) --
		($#3+#2!\qoffs!-90:#1-#2$) -- cycle}

	\coordinate (12) at ($#1!\qoffs!90:#2$);
	\coordinate (13) at ($#1!\qoffs!-90:#3$);
	\coordinate (23) at ($#2!\qoffs!90:#3$);
	\coordinate (21) at ($#2!\qoffs!-90:#1$);
	\coordinate (31) at ($#3!\qoffs!90:#1$);
	\coordinate (32) at ($#3!\qoffs!-90:#2$);

	\def\nqhedge{
		(13) let \p1=($(13)-#1$), \p2=($(12)-#1$) in
			arc[start angle={atan2(\y1,\x1)}, delta angle={atan2(\y2,\x2)-atan2(\y1,\x1)-360*(atan2(\y2,\x2)-atan2(\y1,\x1)>0)}, x radius=\qoffs, y radius=\qoffs] --
		(21) let \p1=($(21)-#2$), \p2=($(23)-#2$) in
			arc[start angle={atan2(\y1,\x1)}, delta angle={atan2(\y2,\x2)-atan2(\y1,\x1)-360*(atan2(\y2,\x2)-atan2(\y1,\x1)>0)}, x radius=\qoffs, y radius=\qoffs] --
		(32) let \p1=($(32)-#3$), \p2=($(31)-#3$) in
			arc[start angle={atan2(\y1,\x1)}, delta angle={atan2(\y2,\x2)-atan2(\y1,\x1)-360*(atan2(\y2,\x2)-atan2(\y1,\x1)>0)}, x radius=\qoffs, y radius=\qoffs] --
		cycle}

		\ifx\relax#5\relax
		\def\qlwidth{1pt}
	\else
		\def\qlwidth{#5}
	\fi

		\ifx\relax#7\relax
		\fill \nqhedge;
	\else
		\fill[#7]\nqhedge;
	\fi

		\ifx\relax#6\relax
		\draw[line width=\qlwidth,rounded corners=\qoffs]\nqhedge;
	\else
		\draw[line width=\qlwidth,#6]\nqhedge;
	\fi
}

\newsavebox\cherrybox
\savebox\cherrybox{\tikz{

        \qedge{(-2.5,-2.5)}{(-2,0.5)}{(2,0.5)}{0.9cm}{0.1cm}{black}{black!90!black,opacity=0.2}
        \qedge{(-2,0.5)}{(2,0.5)}{(2.5,-2.5)}{0.9cm}{0.1cm}{black}{black!90!black,opacity=0.2}
		\draw[black,fill=black] (-2,0.5) circle (.5);
        \draw[black,fill=black] (-0.7,0.5) circle (.2);
        \draw[black,fill=black] (0,0.5) circle (.2);
        \draw[black,fill=black] (0.7,0.5) circle (.2);
        \draw[black,fill=black] (2,0.5) circle (.5);

        \draw[black,fill=black] (2.5,-2.5) circle (.5);
        \draw[black,fill=black] (-2.5,-2.5) circle (.5);

        \draw[opacity=0] (-1,2.5) rectangle (2,2.5);
        }}
\newcommand{\cherry}{\mathord{\raisebox{-.4ex}{\scaleobj{2.5}{\scalerel*{\usebox{\cherrybox}}{x}}}}}
\newcommand{\picherry}{\pi_{\scaleobj{0.7}{{\cherry}}}}

\newsavebox\edgedotbox
\savebox\edgedotbox{\tikz{
        \filldraw[color=black!90, opacity =0.25] (0,-0.5) ellipse (3.2 and 1.3);
        \draw[line width=3, black] (0,-0.5) ellipse (3.2 and 1.3);

        \draw[black,fill=black] (0, 3) circle (0.48);
        \draw[black,fill=black] (-2.0, -0.5) circle (0.48);
        \draw[black,fill=black] (2.0, -0.5) circle (0.48);

        \draw[black,fill=black] (-0.8, -0.5) circle (0.2);
        \draw[black,fill=black] (0, -0.5) circle (0.2);
        \draw[black,fill=black] (0.8, -0.5) circle (0.2);

}}
\newcommand{\edgedot}{\mathord{\raisebox{-.4ex}{\scaleobj{2}{\scalerel*{\usebox{\edgedotbox}}{x}}}}}

\let\preceq=\preccurlyeq

\DeclareMathAlphabet\mathbfcal{OMS}{cmsy}{b}{n}

\def\jalabel{\upshape({\itshape \alph*\,})$_j$}

\def\red{\text{\rm red}}
\def\blue{\text{\rm blue}}
\def\vr{v_{\red}}
\def\vb{v_{\blue}}

\newcommand{\Qplus}{\cQ^+}
\newcommand{\Kthree}{K^{(k)}_{3,\dots,3}}
\newcommand{\pdense}{\mathsf p}

\newtheorem{constr}{Construction}

\title[Tight Hamilton cycles in uniformly dense hypergraphs]{A generalisation of Dirac's theorem to uniformly dense hypergraphs}

\author[P.~Ara\'ujo]{Pedro Ara\'ujo}
\address{Departamento de Matem\'atica, Universidade Federal de Pernambuco, Recife, Brazil}
\email{pedrocampos.araujo@ufpe.br}

\author[S.~Piga]{Sim\'on Piga}
\address{Extremal Combinatorics and Probability Group, Institute for Basic Science, Daejeon,
South Korea}
\email{sipiga@ibs.re.kr}

\author[M.~Schacht]{Mathias Schacht}
\address{Fachbereich Mathematik, Universit\"at Hamburg, Hamburg, Germany}
\email{schacht@math.uni-hamburg.de}
\thanks{The first author received funding from ANID grant CMM Basal FB210005 and from the Czech Science
Foundation, grants 23-06815M and 20-27757Y (with institutional support RVO:67985807).
The second author was supported by the Czech Science Foundation, grant 26-23695S.
Part of this research was carried out at the Institute of Computer Science of the Czech Academy of Sciences in late 2025 and early 2026.}


\begin{document}
\begin{abstract}
	We study uniform density conditions in~$k$-uniform hypergraphs,
	which combined with non-vanishing minimum degree assumptions yield tight Hamilton cycles.
\end{abstract}

\maketitle

\section{Introduction}
\subsection{Dirac-type problems in hypergraphs}
We continue the investigation of sufficient conditions that ensure Hamiltonicity in hypergraphs.
Dirac's theorem states that every graph with $n\geq 3$ vertices and minimum degree at least $n/2$ is Hamiltonian. R\"odl, Ruci\'nski, and Szemer\'edi~\cites{RRSz,RRSz2} showed an asymptotically optimal extension of that result for~$k$-uniform hypergraphs, utilising the notions of~`codegree' and `tight cycles'.
There have been quite a few similar extensions of Dirac's theorem for hypergraphs using different generalisations
of the notions of `minimum degree' and `cycle' (see, e.g.,~\cite{LSM22} and the references therein).
In all these cases, the optimality of the results is verified by rigid structured constructions.
Here we work with `uniformly dense hypergraphs' where such rigid structures are avoided.
To give a precise definition we start with graphs.

We say that an~$n$-vertex graph~$G$ is $(\rho,d)$-bidense if every pair of sets $X,Y\subseteq V(G)$ has at least $d|X||Y|-\rho n^2$ edges crossing, double counting the edges in the intersection.
Using a result of Chv\'atal and Erd\H{o}s~\cite{chvatalerdos}, it is not hard to see that for every $d,\alpha>0$ there exists $\rho>0$ such that every sufficiently large $(\rho,d)$-bidense~$n$-vertex graph with $\delta(G)\geq \alpha n$ contains a Hamilton cycle.
Here some minimum degree condition is unavoidable, since adding an isolated vertex does not affect the uniform density condition. We note that the notion of bidense graphs is closely related to the theory of quasirandom graphs introduced by Chung, Graham, and Wilson~\cite{CGW89}.

Turning to hypergraphs, we work with so-called \textit{tight paths} and \textit{tight cycles}.
A~$k$-uniform tight path is formed by an ordered set of vertices in which every sequential set of~$k$ vertices forms an edge, and if repetitions of vertices are allowed, we speak of a \emph{tight walk}.
A tight cycle is defined analogously but with a cyclical ordering, and a \emph{tight Hamilton cycle} is a tight cycle containing all vertices of the hypergraph.
Since all cycles considered in this paper are tight, we sometimes simply speak of \emph{Hamilton cycles}.
Moreover, for a~$k$-uniform hypergraph~$H$ and a vertex~$v\in V(H)$ the \emph{degree of~$v$} is denoted by~$d_H(v)$ and corresponds to the number of edges containing~$v$.
The minimum degree among all vertices is denoted by~$\delta_1(H)$.
Similarly, the \emph{codegree}~$d_H(\seq v)$ of a~$(k-1)$-tuple~$\seq v$ is the number of edges containing all its entries, and for~$j\in[k-1]$ we denote by~$\delta_j(H)$ the minimum number of edges containing a given~$j$-set of vertices.

\subsection{Uniformly dense hypergraphs}
There are many non-equivalent generalisations of $(\rho,d)$-bidense graphs in the~$k$-uniform setting
(see~\cites{QR,Towsner} for the related theory of quasirandom hypergraphs).
For a set~$X$ and~$j\in\NN$ we write~$X^{(j)}$ for the set of all~$j$-element subsets of~$X$.
Given a finite set~$V$ and a set $Q\subseteq [k]$ we write~$V^Q$ for the set of all maps from~$Q$ to~$V$.
It will be convenient to identify the Cartesian power~$V^k$ with~$V^{[k]}$ by regarding any~$k$-tuple $\seq{v}=(v_1, \dots, v_k)$ as
being the function $i\longmapsto v_i$.
We denote by~$\seq{v}\longmapsto \seq{v}\,|\,Q$ the projection from~$V^{k}$ to~$V^Q$
and the extension of any set~$G_Q\subseteq V^Q$ is
\[
	\cK_k(G_Q)
	=\bigl\{\seq{v}\in V^{k}\colon (\seq{v}\,|\,Q)\in G_Q\bigr\}\,.
\]
We may think of $G_Q\subseteq V^Q$ as a directed hypergraph.
For example, if $k=5$ and $Q=\{1,3,5\}$ then~$G_Q$ must be a set of directed triples and $\cK_k(G_Q)$ is a set of directed~$5$-tuples whose first, third, and fifth vertices form a triple in~$G_Q$.
For a subset $\cQ\subseteq\powerset([k])$ of the power set of~$[k]$ a~$\cQ$-family is a collection~$\ccG=\{G_Q\colon Q\in \cQ\}$ with $G_Q\subseteq V^Q$ for all $Q\in\cQ$.
Thus, for a~$\cQ$-family~$\ccG$ we define
\begin{equation*}
	\cK_k(\ccG)=\bigcap_{Q\in\cQ}\cK_k(G_Q)
\end{equation*}
\noindent and for a~$k$-uniform hypergraph $H=(V, E)$ our focus lies in the set
\begin{align}\label{edges}
	E_H(\ccG)=\bigl\{(v_1, \dots, v_k)\in \cK_k(\ccG)\colon\{v_1, \dots, v_k\}\in E\bigr\}\,.
\end{align}
We write~$e_H(\ccG)=|E_H(\ccG)|$, and if~$\ccG$ consists of the sets~$A_1,\dots,A_m$, we also write $\cK_k(A_1,\dots,A_m)$, $E_H(A_1,\dots,A_m)$, and $e_H(A_1,\dots,A_m)$.
We omit the subscript~$H$ when the hypergraph is clear from the context.
The following generalisation of~$(\rho, d)$-bidense graphs to~$k$-uniform hypergraphs depending on a family~$\cQ\subseteq \powerset([k])$ appeared in~\cite{RRS18}.
\begin{dfn} \label{dfn:dense}
	Let~$\rho>0$ and~$d\in[0,1]$, let~$H=(V,E)$ be a~$k$-uniform hypergraph on~$n$ vertices,
	and let $\cQ\subseteq\powerset([k])$ be given. We say that~$H$ is
	\emph{$(\rho, d, \cQ)$-dense} if for every family $\ccG=\{G_Q\colon Q\in \cQ\}$ associating each $Q\in\cQ$ to some $G_Q\subseteq V^Q$ we have
	\[
		|E_H(\ccG)|
		\geq d\,|\cK_k(\ccG)|-\rho n^k\,.
	\]
\end{dfn}
Sometimes we say that a hypergraph~$H$ is~$\cQ$-dense to mean that there is a density~$d>0$ for which~$H$ is~$(\rho, d, \cQ)$-dense, with~$\rho=o(1)$.
Obviously, these notions are equivalent under permutations $\sigma\in\fS_k$ of the ground set~$[k]$.
If $[k]^{(1)}\subseteq \powerset([k])$ is the set of all singletons then a~$[k]^{(1)}$-family~$\ccS=\{S_i \subseteq V\colon i\in [k]\}$ is a collection of~$k$ subsets of vertices.
Then,~$\cK_k(\ccS)$ is the set of ordered tuples $(v_1,\dots, v_k)\in V^k$ such that $v_i\in S_i$ for every~$i\in [k]$.
The associated uniform density notion, namely the $(\rho,d,[k]^{(1)})$\nobreakdash-density, is among the most studied generalisations of $(\rho,d)$-bidense graphs, and for~$k=2$ a graph is $(\rho,d,[2]^{(1)})$-dense if and only if it is $(\rho,d)$-bidense.
For~$3$-uniform hypergraphs it is denoted by~$(\rho,d, \vvv)$-density, where~$\vvv=\{\{1\},\{2\}, \{3\}\}$.
Other notions of uniform density for~$3$-uniform hypergraphs that have been studied with respect to Hamiltonicity are given by~$\ev=\big\{\{1\},\{2,3\} \big\}$ and~$\ee=\big\{\{1,2\}, \{2,3\} \big\}$ (see, e.g.,~\cites{cherry,cherry2,3uniformpaper}).

There is a natural partial order on the different notions of uniform density. Given two subsets~$\cQ$,
$\cR\subseteq \powerset([k])$ we write
\[
	\cQ\preceq \cR
\]
if there is some permutation $\sigma\in\fS_k$ such that for every~$Q\in \cQ$ there is an~$R\in \cR$ such that~$\sigma(Q)\subseteq R$.
In this way we have~$\vvv \preceq \ev \preceq \ee$ and
it is not hard to check that, if~$\cQ\preceq\cR$, then every~$(\rho, d, \cR)$-dense hypergraph is~$(\rho, d, \cQ)$-dense as well.

\subsection{Hamilton cycles in uniformly dense hypergraphs}
In earlier work~\cite{3uniformpaper}, we addressed the question of tight Hamiltonicity in~$3$-uniform hypergraphs for the three sets~$\vvv$, $\ev$, and~$\ee$ under an additional non-vanishing degree assumption.
More precisely, it was first shown that for any $\rho>0$ and $d<1$ there are~$(\rho,d,\vvv)$-dense hypergraphs with non-vanishing minimum degree which do not contain a tight Hamilton cycle.
At the other extreme, it was proved that if $\rho\ll d, \eps$ then every large~$n$-vertex~$(\rho,d,\ee)$-dense~$3$-uniform hypergraph~$H$ with~$\delta_1(H)\geq \eps n^2$ contains a tight Hamilton cycle.
This last result was also proved independently by Gan and Han~\cite{cherry2}.
In contrast, for the~$\ev$-density the situation is more subtle and there is a `threshold' density to enforce Hamilton cycles.
More precisely, we showed that given~$\rho\ll \eps$, every large~$n$-vertex~$(\rho,1/4+\eps,\ev)$-dense~$3$-uniform hypergraph~$H$ with~$\delta_1(H)\geq \eps n^2$ contains a tight Hamilton cycle.
Moreover, an example showed that the constant~$1/4$ is asymptotically optimal.
In the present paper, all these three results for the~$\vvv$-, $\ev$-, and~$\ee$-densities are extended to hypergraphs of higher uniformities.

Our first result states that if every set in~$\cQ\subseteq \powerset([k])$ has fewer than~$k-1$ elements, then for every~$d<1$ and~$\rho>0$ there are large~$(\rho, d, \cQ)$-dense hypergraphs with non-vanishing minimum degree not containing Hamilton cycles.
Roughly speaking, this means that such uniform density conditions are `not strong enough' to enforce a Hamilton cycle, even when these are accompanied by a non-vanishing minimum degree condition.
Since the strongest of these conditions is given by the collection~$[k]^{(k-2)}$ of all $(k-2)$-subsets of~$[k]$, we only need to prove the result for the~$[k]^{(k-2)}$-density.

\begin{prop}\label{prop:Q}
	For every integer $k\geq 3$ and
	every real~$\eta>0$ there exists an~$\eps>0$ such that for every~$\rho>0$ and~$n$ sufficiently large the following holds.
	There exists an~$n$-vertex~$(\rho, 1-\eta, [k]^{(k-2)})$-dense~$k$-uniform hypergraph~$H$
	with~$\delta_1(H)\geq \eps n^{k-1}$, not containing a Hamilton cycle.
\end{prop}

Let~$\Qplus = [k]^{(k-2)}\cup \{[k-1]\}$.
The following is our main result and states that for~$\Qplus$ there is a `threshold' density that enforces the existence of Hamilton cycles.

\begin{thm}
	\label{thm:main}
	For every integer $k\geq 3$ and every~$\eps>0$ there exist~$\rho>0$ and~$n_0$ such that
	every~$(\rho,2^{1-k}+\eps,\Qplus)$-dense~$k$-uniform hypergraph~$H$ on~$n\geq n_0$ vertices
	with~$\delta_1(H)\geq \eps n^{k-1}$ contains a tight Hamilton cycle.
\end{thm}

The constant~$2^{1-k}$ is optimal as shown by a construction in \ssign\ref{section:digress} (see Lemma~\ref{cor:Q^+}).
In the case~$k=3$, the family~$\Qplus$ corresponds to the~$\ev$-density condition, and this case was already resolved in~\cite{3uniformpaper}.

As we mentioned above, loosely speaking, Proposition~\ref{prop:Q} states that at least one set of size at least~$k-1$ is needed in the density condition in order to enforce Hamilton cycles.
Our next result shows that if~$\cQ\subseteq \powerset([k])$ contains two such sets, then~$\cQ$-dense hypergraphs with arbitrarily small density and non-vanishing minimum degree contain Hamilton cycles.
Since the weakest of these conditions is given by~$\cherry = \{[k-1], [2,k]\}$, where~$[2,k]=\{2,\dots, k\}$, we only need to show the result for the~$\cherry$-density.

\begin{thm}
	\label{thm:main2}
	For every integer $k\geq 3$ and
	for every~$d,\eps>0$ there exist~$\rho>0$ and~$n_0$ such that every~$(\rho,d,\cherry)$-dense~$k$-uniform hypergraph~$H$ on~$n\geq n_0$ vertices with~$\delta_1(H)\geq \eps n^{k-1}$ contains a tight Hamilton cycle.
\end{thm}
For~$3$-uniform hypergraphs the~$\cherry$-density corresponds to the~$\ee$-condition.
Theorem~\ref{thm:main2} for~$k=3$ was conjectured by Aigner-Horev and Levy~\cite{cherry} and proven
independently by Gan and Han~\cite{cherry2} and the authors~\cite{3uniformpaper}.

\subsection*{Organisation}
In \ssign\ref{section:digress} we introduce some constructions for the general problem of tight Hamiltonicity in uniformly dense hypergraphs and study for which families~$\cQ$ this problem exhibits a non-trivial density threshold.
In \ssign\ref{section:overview} we give an overview of the methods for Theorems~\ref{thm:main} and~\ref{thm:main2}.
In particular, we state a result (see Theorem~\ref{thm:meta}) that says that~$\edgedot$-density together with a non-vanishing minimum degree and a certain~\textit{connectivity property} ensures tight Hamiltonicity.
Here~$\edgedot = [k]^{(1)}\cup \{[k-1]\}\subseteq \powerset([k])$ and note that~$\edgedot \preceq \Qplus$ and~$\edgedot \preceq \cherry$.
In \ssign\ref{section:regularity} we introduce the vocabulary and main results concerning the Hypergraph Regularity Method.
In \ssign\ref{section:reachable} we prove a stepping stone result for the Connecting Lemmata.
In \ssign\ref{section:connecting} we prove the Connecting Lemmata both for the~$\Qplus$- and~$\cherry$-densities.
In \ssign\ref{section:absorption} we prove Theorem~\ref{thm:meta} using the Absorption Method.
Finally, in \ssign\ref{sec:ConcludingRemarks} we discuss related extremal problems for tight cycles of fixed length.

\section{Constructions}
\label{section:digress}

For an~$(n-2)$-element set~$V$ and a colouring~$\phi\colon V^{(k-1)}\to \{\red, \blue\}$ of its~$(k-1)$-subsets, we construct an~$n$-vertex~$k$-uniform hypergraph~$H(\phi)$ which does not contain a Hamilton cycle (Construction~\ref{constr:k-1}).
Depending on our choice of~$\phi$, we will obtain~$\delta_1(H(\phi))= \Omega(n^{k-1})$ and different uniform density properties (see Proposition~\ref{prop:Q} and Lemma~\ref{cor:Q^+}).

Given a map~$\phi\colon V^{(j)}\to \{\red, \blue\}$ and an ordered~$j$-tuple~$e=(v_1,\dots, v_{j})\in V^{j}$ we sometimes write~$\phi(e)$ to mean~$\phi(\{v_1,\dots, v_{j}\})$.

\begin{constr}\label{constr:k-1}\rm
	Let~$n\geq k\geq 3$ and let~$V$ be a set on~$(n-2)$ vertices.
	Given a map~$\phi\colon V^{(k-1)} \to \{\red, \blue\}$ we define a~$k$-uniform hypergraph~$\hat {H}(\phi)$ where~$E\big(\hat H(\phi)\big)$ contains all~$k$-tuples~$e$ that span a copy of~$K_k^{(k-1)}$ monochromatic under~$\phi$.
	We say an edge~$e\in E\big(\hat H(\phi)\big)$ is \emph{red} (resp.\ \emph{blue}) if it spans a red (resp.\ blue) copy of~$K_k^{(k-1)}$ under~$\phi$.
	It is not hard to check that the edges of any tight path in~$\hat H(\phi)$ are either all red or all blue, since consecutive edges share a~$(k-1)$-set and every edge has the colour of each of its~$(k-1)$-subsets.
	We finally construct the hypergraph~$H(\phi)\supseteq \hat H(\phi)$ by adding two special vertices~$\vr$ and~$\vb$ whose neighbourhoods are given by
	\[
		N_{H(\phi)}(\vr) = \{f\in V^{(k-1)} \colon \phi(f) =\red\}
		\tand
		N_{H(\phi)}(\vb) = \{f\in V^{(k-1)} \colon \phi(f)=\blue\}\,.
	\]
	Then,~$\vr$ is covered only by tight cycles whose edges in~$\hat H(\phi)$ are all red and~$\vb$ is covered only by tight cycles whose edges in~$\hat H(\phi)$ are all blue.
	In particular,~$H(\phi)$ does not contain a Hamilton cycle.
\end{constr}

We shall employ Construction~\ref{constr:k-1} to establish Proposition~\ref{prop:Q}.

\begin{proof}[Proof of Proposition~\ref{prop:Q}]
	For given $k\geq 3$ and $\eta>0$
	we may choose~$\eps \ll \eta$.
	Given~$p\in [0,1]$, let~$\phi_p\colon V^{(k-1)}\to \{\red, \blue\}$ be a randomly defined function where
	\[
		\PP({\phi_{p}}(e)=\red)
		= p\,,
	\]
	independently for every~$e\in V^{(k-1)}$.
	Thus, if~$H(\phi_{p})$ is given by Construction~\ref{constr:k-1}, then it is easy to see that asymptotically almost surely (a.a.s.)
	\[
		\delta_1\big(H(\phi_{p})\big)
		= (1\pm o(1))\cdot \min\big\{p, 1-p, p^k+(1-p)^k\big\}\binom{n}{k-1}\,.
	\]
	Moreover, for every fixed~$\rho>0$ a.a.s.\ the random hypergraph
	$H(\phi_{p})$ is~$\big(\rho, d, [k]^{(k-2)}\big)$-dense for~$d= p^{k} + (1-p)^{k}$.
	Since~$\eps\ll \eta$ we conclude the proof by fixing~$p<1$ such that~$1-\eta \leq p^{k}$ and~$1-p \geq 2(k-1)!\,\eps$.
\end{proof}

The following lemma shows that Theorem~\ref{thm:main} is asymptotically optimal.

\begin{lemma}\label{cor:Q^+}
	For every integer $k\geq 3$ and
	for every~$\eps\in\big(0,2^{1-k}/(k-1)!\big)$, every~$\rho>0$, and~$n$ sufficiently large, there exists an~$n$-vertex~$k$-uniform~$(\rho, 2^{1-k}-\eps, \Qplus)$-dense hypergraph~$H$, with~$\delta_1(H)\geq \eps n^{k-1}$, not containing a Hamilton cycle.
\end{lemma}

For the proof we use the following well-known fact.
It asserts that the red~$s$-sets of a random colouring form a quasirandom~$s$-uniform hypergraph
with respect to cliques of~$(s-1)$-tuples.

\begin{fact}\label{fact:disc}
	For every integer~$s\geq 2$, $p\in(0,1)$, and~$\xi>0$ the following holds.
	Let~$V$ be an~$n$-element set and let~$\phi\colon V^{(s)}\to\{\red,\blue\}$ be a random map
	with~$\PP\big(\phi(f)=\red\big)=p$, independently for every~$f\in V^{(s)}$.
	Then a.a.s.\ for every~$[s]^{(s-1)}$-family~$\ccF$
	the set~$\cK_s(\ccF)$ contains~$p\,|\cK_s(\ccF)|\pm\xi n^s$ tuples forming a red~$s$-set.\qed
\end{fact}

\begin{proof}[Proof of Lemma~\ref{cor:Q^+}]
	We introduce the following notation.
	Given an ordered tuple~$e= (v_1,\dots, v_k)$ we write
	\[
		e(i_-) = (v_1,\dots, v_{i-1}, v_{i+1},\dots, v_k)
	\]
	and
	\[
		e(i_-,j_-) = (v_1,\dots, v_{i-1}, v_{i+1}, \dots, v_{j-1}, v_{j+1}, \dots, v_k)\,.
	\]

	We proceed as in the proof of Proposition~\ref{prop:Q} but we take~$p=1/2$.
	Let~$H = H(\phi_{1/2})$, given by Construction~\ref{constr:k-1}.
	The degree condition is easy to see.
	To prove the density condition we need to check that any set of~$(k-1)$-tuples together with~$\binom{k}{2}$ sets of~$(k-2)$-tuples spans a~$2^{1-k}$ proportion of the possible edges.
	For this, fix a~$\Qplus$-family given by~$\ccG=\{G_{k-1}\} \cup \{G_{ij}\}_{ij\in [k]^{(2)}}$, where each element~$e\in G_{k-1}$ is an ordered tuple of size~$k-1$ and for each~$ij\in [k]^{(2)}$, each element in~$G_{ij}$ is an ordered tuple of size~$k-2$.
	More formally, every~$e\in G_{k-1}$ is a map~$e\colon [k-1]\to V(H)$ and each element~$f\in G_{ij}$ is a map~$f\colon [k]\setminus \{i,j\}\to V(H)$, for each~$ij\in [k]^{(2)}$.
	We shall prove that
	\begin{align}\label{eq:density-sampleQ+}
		|E(\ccG)|\geq \frac{|\cK_k(\ccG)|}{2^{k-1}} - \rho n^k\,,
	\end{align}
	where in this context
	\begin{align*}
		\cK_k(\ccG)=\big\{e \in V^{k}
		\colon
		e(k_-) \in G_{k-1}
		\text{ and }
		e(i_-,j_-)\in G_{ij}
		\text{ for each~$i<j$ in~$[k]$}\big\}\,,
	\end{align*}
	and
	\[
		E(\ccG) = \big\{(v_1, \dots, v_k)\in \cK_k(\ccG)
		\colon \{v_1,\dots, v_k\}\in E(H)\big\}\,.
	\]

	Note that since~$\vr$ and~$\vb$ have negligible effect on the number of edges, we may assume neither of them is included in any tuple in~$G_{k-1}$ or~$G_{ij}$ for all~$ij\in [k]^{(2)}$.

	Given an~$e\in G_{k-1}$ define~$P_e = \{(e,v) \in V^k\colon (e,v)\in \cK_k(\ccG)\}$ and~$N_e = P_e\cap E(\ccG)$.
	Note that~$N_e$ will correspond to the vertices~$v\in V(H)$ such that~$(e,v)\in \cK_k(\ccG)$ for which all the~$(k-1)$-tuples containing~$v$ are the same colour as~$e$ under~$\phi_{1/2}$.
	We apply Fact~\ref{fact:disc} to~$\phi_{1/2}$ with~$s=k-1$ and~$\xi=\rho/(4k)$, and we assume that~$\phi_{1/2}$ has the property stated there.
	Since fewer than~$k^2n^{k-2}$ tuples in~$V^{k-1}$ have a repeated entry, the blue~$(k-1)$-sets then satisfy the same with~$2\xi$ in place of~$\xi$, provided~$n$ is sufficiently large.
	We show that~\eqref{eq:density-sampleQ+} follows deterministically.

	Fix a colour~$c\in\{\red,\blue\}$ and let~$G^c$ be the set of those~$e\in G_{k-1}$ with distinct entries whose underlying set has colour~$c$.
	For~$x\in V^k$ and~$i\in[k]$ let~$\chi_i(x)=1$ if the entries of~$x(i_-)$ are distinct and form a set of colour~$c$, and let~$\chi_i(x)=0$ otherwise.
	Then
	\[
		\sum_{e\in G^c}|N_e|
		=
		\sum_{x\in\cK_k(\ccG)}\prod_{i=1}^{k}\chi_i(x)\,.
	\]
	For~$m=0,\dots,k-1$ let~$Z_m$ be the right-hand side with the factors~$\chi_1,\dots,\chi_m$ replaced by~$1/2$, so that~$Z_{k-1}=2^{1-k}\sum_{e\in G^c}|P_e|$.
	Given~$m\in[k-1]$, we fix the~$m$-th entry~$x_m$ of~$x$ and write~$y=x(m_-)$.
	Then~$\chi_m(x)$ depends only on~$y$, while each remaining factor in~$Z_{m-1}$ depends on~$y$ only through a tuple obtained from~$y$ by deleting one entry.
	These factors are the indicators of~$x(k_-)\in G_{k-1}$ and of~$x(i_-,j_-)\in G_{ij}$ for~$ij\in[k]^{(2)}$, and~$\chi_i(x)$ for~$m<i\leq k$.
	Hence their product is the indicator function of~$\cK_{k-1}(\ccF)$ for some~$[k-1]^{(k-2)}$-family~$\ccF$ depending on~$x_m$.
	Consequently, Fact~\ref{fact:disc} yields~$|Z_{m-1}-Z_m|\leq 2\xi n^{k-1}\cdot n$.
	Note that~$\sum_{e\in G_{k-1}}|P_e|=|\cK_k(\ccG)|$ and that the~$e\in G_{k-1}$ with a repeated entry contribute fewer than~$k^2n^{k-1}$ to this sum.
	Summing over~$m\in[k-1]$ and over both colours, we arrive at
	\[
		|E(\ccG)|
		=
		\sum_{e\in G_{k-1}}|N_e|
		\geq
		\frac{|\cK_k(\ccG)|}{2^{k-1}}-4(k-1)\xi n^k-k^2n^{k-1}
		\geq
		\frac{|\cK_k(\ccG)|}{2^{k-1}}-\rho n^k
	\]
	for every~$\Qplus$-family~$\ccG$, provided~$n$ is sufficiently large.
	This establishes~\eqref{eq:density-sampleQ+}.
\end{proof}

\begin{rem}
	Observe that for the hypergraph~$H(\phi)$ of Construction~\ref{constr:k-1} we have~$\delta_2(H(\phi))= 0$ for every~$\phi$, due to the special vertices~$\vr$ and~$\vb$.
	Thus, one might believe that Theorem~\ref{thm:main} could consider hypergraphs with lower~$\Qplus$-density, if we replace the condition~$\delta_1(H) = \Omega(n^{k-1})$ by $\delta_2(H)=\Omega(n^{k-2})$ or~$\delta_{k-1}(H)=\Omega(n)$.
	However, it is not hard to check that even after adding \emph{all} edges containing both~$\vr$ and~$\vb$ to~$H(\phi)$, the hypergraph is still not Hamiltonian for~$n\geq 2k-1$, and if~$\phi$ is chosen randomly, we have~$\delta_{k-1}(H)=\Omega(n)$ a.a.s.
\end{rem}

Let~$\cQ^{j} = \{[k-1]\} \cup [k]^{(j)}$ and note that~$\cQ^0 \preceq \cQ^{1} = \edgedot \preceq \cQ^{2} \preceq \dots \preceq \cQ^{k-2} =\Qplus$.
We now introduce another example that generalises Construction~\ref{constr:k-1} to obtain~$(\rho, d, \cQ^j)$-dense~$k$-uniform hypergraphs not containing Hamilton cycles, for some~$d>0$ and~$j\in [k-2]$.

Roughly speaking, our idea is to colour the~$(j+1)$-tuples with red and blue and to include a~$k$-tuple~$e$ as an edge if and only if either~$e$ spans a red monochromatic copy of~$K_{k}^{(j+1)}$, or each~$f\in e^{(k-1)}$ contains a blue~$(j+1)$-tuple.
In this way edges of the first kind are \emph{not} tightly connected to edges of the second kind.
By adding two special vertices like in Construction~\ref{constr:k-1} we can avoid Hamilton cycles.
By taking a randomly defined colouring~$\phi$ we obtain a~$\cQ^j$-dense hypergraph.

\begin{constr}\label{constr:general} \rm
	Let~$n\geq k> j$ with~$k\geq 3$ and~$j<k-1$ and let~$V$ be an~$(n-2)$-vertex set.
	Given a map~$\phi\colon V^{(j+1)} \to \{\red, \blue\}$ we define a~$k$-uniform hypergraph~$\hat {H}_j(\phi)$ where~$e\in E(\hat {H}_j(\phi))$ if one of the following holds
	\begin{enumerate}[label=\rmlabel]
		\item\label{alt:red} $e$ spans a red monochromatic copy of~$K_k^{(j+1)}$, or
		\item \label{alt:notred} each~$f\in e^{(k-1)}$ contains a blue~$(j+1)$-tuple.
	\end{enumerate}
	When alternative~\ref{alt:red} holds we say that~$e$ is~\emph{red}.
	When alternative~\ref{alt:notred} holds we say that~$e$ is~\emph{anti-red}.
	Note that in Construction~\ref{constr:k-1} blue edges are anti-red.

	Similarly to the case of Construction~\ref{constr:k-1}, it is not hard to check that the edges of any tight path in~$\hat {H}_j(\phi)$ are either all red or all anti-red, since if two consecutive edges share the~$(k-1)$-set~$f$ and one of them is red, then~$f$ contains no blue~$(j+1)$-tuple, so the other one cannot be anti-red.
	Thus, we construct~${H}_j(\phi)\supseteq \hat {H}_j(\phi)$ analogously as in Construction~\ref{constr:k-1} above.
	More precisely, we add two special vertices~$\vr$ and~$\vb$ whose neighbourhoods are given by
	\[
		N_{{H}_j(\phi)}(\vr) = \{f\in V^{(k-1)} \colon \text{$f$ spans a red copy of~$K_{k-1}^{(j+1)}$}\}
	\]
	and
	\[
		N_{{H}_j(\phi)}(\vb) = \{f\in V^{(k-1)} \colon \text{$f$ contains a blue~$(j+1)$-tuple}\}\,.
	\]
	Then,~$\vr$ is covered only by tight cycles whose edges in~$\hat {H}_j(\phi)$ are all red and~$\vb$ is covered only by tight cycles whose edges in~$\hat {H}_j(\phi)$ are all anti-red.
	In particular,~${H}_j(\phi)$ does not contain a Hamilton~cycle.
\end{constr}

Note that Construction~\ref{constr:general} is equivalent to Construction~\ref{constr:k-1} when~$j=k-2$.
With similar arguments as in Lemma~\ref{cor:Q^+}, it is easy to show that for every~$p\in(0,1)$ and every~$\rho>0$ the hypergraph~$H_j(\phi_p)$ (with~$\phi_p$ defined on~$V^{(j+1)}$ analogously) is a.a.s.~$(\rho, d, \cQ^j)$-dense for some~$d=d(p)>0$ (see more details in the proof of Lemma~\ref{cor:general} below).
However, optimising the function~$d(p)$ is not as straightforward as in Construction~\ref{constr:k-1}.
In~$\hat{H}_j(\phi_p)$ a~$(k-1)$-set~$S$ whose~$(j+1)$-subsets are all red is contained only in red edges, while a~$(k-1)$-set~$S$ containing a blue~$(j+1)$-set is contained only in anti-red edges, and the fewest such edges are to be expected if~$S$ contains exactly one blue~$(j+1)$-set~$f$.
The optimal~$p$ balances these two cases, which leads to the following definition.

\begin{dfn}\label{dfn:pstar}
	Let~$j<k-1$,~$p\in [0,1]$, and let~$S$ be a set of size~$k-1$.
	Let~$G_{S,1-p}^{(j)}$ be the random~$j$-uniform hypergraph with vertex set~$S$ in which every edge is chosen independently at random with probability~$1-p$.
	Fix a subset~$f\in S^{(j+1)}$ and define the function
	\[
		\mathfrak p_j(p)
		= \big(\PP(\text{for every~$T\in S^{(k-2)}$ with~$f\not\subseteq T$ we have~$G_{S,1-p}^{(j)}[T] \neq \emptyset$})\big)^{\binom{k-1}{j}^{-1}}\,.
	\]
	Now, define~$\pdense_j\in (0,1)$ as the fixed point of $\mathfrak p_j(\cdotarg)$.
	That is,~$\pdense_j$ satisfies
	\[
		\pdense_j
		= \mathfrak p_j(\pdense_j)\,.
	\]
\end{dfn}
Observe that~$\pdense_j$ is well defined since~$\mathfrak p_{j}$ is a continuous decreasing function (by monotonicity, since the event in its definition is increasing) with~$\mathfrak p_{j}(0) = 1$ and~$\mathfrak p_{j}(1) = 0$.

\begin{rem}\label{rem:p>1/2}
	For further reference, note that for~$1\leq j\leq k-3$ the union bound yields
	\begin{align*}
		\mathfrak p_j(1/2)
		 & =
		\Big(1-
		\PP\big(\text{there exists~$T\in S^{(k-2)}$ with~$f\not\subseteq T$ such that~$G_{S,1/2}^{(j)}[T] = \emptyset$}\big)\Big)^{\binom{k-1}{j}^{-1}} \\
		 & \geq
		\bigg(1 - \sum_{T\in S^{(k-2)}}
		\PP(G_{S,1/2}^{(j)}[T] =\emptyset)\bigg)^{\binom{k-1}{j}^{-1}}
		=
		\bigg(1 -
		(k-1)\cdot\Big(\frac{1}{2}\Big)^{\binom{k-2}{j}}
		\bigg)^{\binom{k-1}{j}^{-1}} \\
		 & =
		\bigg(
		1- \frac{k-1}{2^{\binom{k-2}{j}}}\bigg)^{\binom{k-1}{j}^{-1}}
		>\frac{1}{2}\,,
	\end{align*}
	which implies that~$\pdense_j > 1/2$.
\end{rem}

Observe that~$\mathfrak p_{k-2}(p) = (1-p)$, meaning that~$\pdense_{k-2} = 1/2$.
In the proof of Lemma~\ref{cor:Q^+} we show that~$H(\phi_{1/2})$ has in fact~$\Qplus$-density~$2^{1-k}$.
The following lemma generalises Lemma~\ref{cor:Q^+} by showing that~$H_j(\phi_{\pdense_j})$ has~$\cQ^j$-density~$\pdense_j^{\binom{k-1}{j}}$.

\begin{lemma}\label{cor:general}
	Let~$k\geq 3$ and~$j\in[k-2]$.
	There is~$\eps>0$ such that for every~$\rho>0$ and~$n$ sufficiently large there is an~$n$-vertex~$(\rho, \pdense_j^{\binom{k-1}{j}},\cQ^j)$-dense~$k$-uniform hypergraph~$H$ with~$\delta_1(H)\geq \eps \binom{n}{k-1}$, not containing a Hamilton cycle.
\end{lemma}

\begin{proof}
	Let~$p\in(0,1)$ and let~$H = H_j(\phi_p)$, where later we will take~$p = \pdense_j$.
	The degree condition is easy to see and for the~$\cQ^j$-density condition we shall proceed as in the proof of Lemma~\ref{cor:Q^+}.

	Fix a~$\cQ^j$-family given by~$\ccG=\{G_{k-1}\} \cup \{G_{T}\}_{T\in [k]^{(j)}}$, where each element~$e\in G_{k-1}$ is an ordered tuple of size~$k-1$ and for each~$T\in [k]^{(j)}$, each element in~$G_{T}$ is an ordered tuple of size~$j$.
	More formally, every~$e\in G_{k-1}$ is a map~$e\colon [k-1]\to V(H)$ and each element~$f\in G_{T}$ is a map~$f\colon T\to V(H)$, for each~$T\in [k]^{(j)}$.
	As before, we shall prove that
	\begin{align}\label{eq:density-sampleQj}
		|E(\ccG)|\geq \pdense_j^{\binom{k-1}{j}}|\cK_k(\ccG)| - \rho n^k\,.
	\end{align}

	As before, since~$\vr$ and~$\vb$ have negligible effect on the number of edges, we may assume neither of them is included in any tuple in~$G_{k-1}$ or~$G_{T}$ for all~$T\in [k]^{(j)}$.

	As in the proof of Lemma~\ref{cor:Q^+}, given an~$e\in G_{k-1}$ define
	\[
		P_e=\{(e,v)\in V^k\colon (e,v)\in \cK_k(\ccG)\}
	\]
	and~$N_e = P_e\cap E(\ccG)$.
	Let~$e=(v_1,\dots,v_{k-1})\in G_{k-1}$ have distinct entries and let~$S = \{v_1, \dots, v_{k-1}\}$.
	We fix the colours of all~$(j+1)$-subsets of~$S$ and bound the probability that~$(e,v)\in N_e$ for a given~$(e,v)\in P_e$ with distinct entries, where only the colours of the~$(j+1)$-sets~$g\cup\{v\}$ with~$g\in S^{(j)}$ are random.

	Suppose first that~$e$ spans a red copy of~$K_{k-1}^{(j+1)}$ under~$\phi_p$.
	Then~$(e,v)\in N_e$ if and only if~$(e,v)$ is a red edge, i.e.\ if and only if all the sets~$g\cup\{v\}$ with~$g\in S^{(j)}$ are red.
	Thus,
	\begin{align}\label{eq:red}
		\PP\big((e,v)\in N_e\big)
		=
		p^{\binom{k-1}{j}}\,.
	\end{align}

	Suppose now that~$e$ contains a blue~$(j+1)$-tuple.
	Then~$(e,v)\in N_e$ if and only if~$(e,v)$ is an anti-red edge, i.e.\ if and only if for every~$T\in S^{(k-2)}$ the set~$T \cup \{v\}$ contains a blue~$(j+1)$-tuple.
	This event is increasing in the set of blue~$(j+1)$-subsets of~$S$, and so for a lower bound on its probability we may assume that~$S$ has \emph{exactly one} blue subset~$f\in S^{(j+1)}$.
	Define a~$j$-uniform hypergraph~$G_v$ with vertex set~$S$, where~$g\in S^{(j)}$ is an edge if and only if~$\phi_p(g\cup \{v\}) = \blue$.
	In this way,~$G_v$ corresponds to the random hypergraph~$G_{S,1-p}^{(j)}$ from Definition~\ref{dfn:pstar}.
	Moreover, $(e,v)\in N_e$ if and only if for every $T\in S^{(k-2)}$ with~$f\not\subseteq T$ we have $G_v[T] \neq \emptyset$.
	Therefore,
	\begin{align}\label{eq:blue}
		\PP\big((e,v)\in N_e\big)
		\geq
		\PP\big(G_v[T]\neq \emptyset\ \text{for every}\ T\in S^{(k-2)}\ \text{with}\ f\not\subseteq T\big)
		=(\mathfrak p_j(p))^{\binom{k-1}{j}}\,.
	\end{align}

	Finally, if we take~$p=\pdense_j$ then we have~$\mathfrak p_j(\pdense_j) = \pdense_j$.
	Consequently,~\eqref{eq:red} and~\eqref{eq:blue} show that for every~$(e,v)\in P_e$ with distinct entries and every fixed colouring of~$S^{(j+1)}$, the probability that~$(e,v)\in N_e$ is at least~$\pdense_j^{\binom{k-1}{j}}$.
	With this bound in place of~$2^{1-k}$, the proof of~\eqref{eq:density-sampleQj} is similar to that of~\eqref{eq:density-sampleQ+}, now using Fact~\ref{fact:disc} with~$s=j+1$ and~$p=\pdense_j$.
	The only new point is that, for a fixed colouring of~$S^{(j+1)}$, the indicator of~$(e,v)\in N_e$ is not a single product but a sum of boundedly many products of indicators of the colours of the sets~$g\cup\{v\}$ with~$g\in S^{(j)}$.
	The argument is applied to each of these products, where now the~$k-j-1$ entries outside the respective~$(j+1)$-set are fixed.
\end{proof}

Lemma~\ref{cor:general} provides examples of~$\cQ^j$-dense hypergraphs which do not contain a Hamilton cycle, which raises the question whether these probabilistic constructions are asymptotically optimal.

\begin{quest}\label{quest:general}
	Let~$\eps>0$ and~$k,j\in \NN$ with~$k\geq 4$ and~$1\leq j\leq k-3$.
	Is it true that for a sufficiently small~$\rho>0$, every~$(\rho, \pdense_{j}^{\binom{k-1}{j}}+\eps, \cQ^j)$-dense~$k$-uniform hypergraph~$H$ on a sufficiently large number~$n$ of vertices with~$\delta_1(H)\geq \eps \binom{n}{k-1}$ contains a Hamilton cycle?
\end{quest}
For~$j=k-2$ we have~$\cQ^{k-2}=\Qplus$ and~$\pdense_{k-2}^{\binom{k-1}{k-2}}=\pdense_{k-2}^{k-1}=2^{1-k}$, so Theorem~\ref{thm:main} answers this case in the affirmative.
An interesting open case of Question~\ref{quest:general} is when~$j=1$, which corresponds to~$\cQ^1=\edgedot$.

\section{Overview}
\label{section:overview}

The proofs of Theorems~\ref{thm:main} and~\ref{thm:main2} rely on the Absorption Method. In the case of Hamiltonicity, it breaks down the problem into three parts.
First we find an \textit{absorbing path}, which is a tight path that is capable of `absorbing' any sufficiently small linear-sized set of vertices into a new path with the same ends.
We then move to finding an \textit{almost covering}, which is a small collection of vertex-disjoint tight paths that covers almost all the vertices of the hypergraph. We then use a \textit{connecting lemma} to connect the previously mentioned paths into a tight cycle covering almost all vertices of the hypergraph. The leftover vertices are then absorbed by the absorbing path into a tight Hamilton cycle.

The first two aspects of this method follow from a straightforward adaptation of the~$3$-uniform case, so here we focus on explaining the proof of the Connecting Lemma while a more detailed explanation of the method will be given in \ssign\ref{section:absorption}.
Since the assumptions of Theorem~\ref{thm:main} allow the existence of $(k-1)$-tuples with codegree~$0$, we cannot expect every pair of tuples to be connected.
We want to find weak conditions on tuples $\seq u, \seq v \in V^{k-1}$ that ensure many tight paths that start at~$\seq u$ and end at~$\seq v$.
This motivates the following definition.

\begin{dfn}[Connectable tuples]
	\label{dfn:connectable}
	For $\beta>0$ and $k\in \NN$, we say that a~$k$-uniform hypergraph~$H=(V,E)$ is~$\beta$-connecting if every $(k-1)$-tuple $\seq v \in V^{k-1}$ has codegree either~$0$ or at least $\beta |V|$.
	We say that a $(k-1)$-tuple $\seq v \in V^{k-1}$ with distinct entries is~$\beta$-connectable in a hypergraph~$H$ if there exists a~$\beta$-connecting spanning subhypergraph $H_\beta \subseteq H$ (i.e.\ $V(H_\beta)=V(H)$) in which~$\seq v$ has positive codegree~$d_{H_\beta}(\seq v)$.
	We call a tight path in~$H$ \emph{$\beta$-connectable} if both of its end~$(k-1)$-tuples, read in the direction leading away from the path, are~$\beta$-connectable.

	For~$(k-1)$-tuples~$\seq u$ and~$\seq v$ and~$m\in\NN$, a \emph{$\seq u, \seq v$-path with~$m$ inner vertices} is a sequence of distinct vertices~$x_1,\dots,x_m$, none of which is an entry of~$\seq u$ or~$\seq v$, such that any~$k$ consecutive vertices of the sequence formed by the entries of~$\seq u$, then~$x_1,\dots,x_m$, then the entries of~$\seq v$ in reverse order form an edge.
	If~$\seq v$ is the reverse of~$\seq u$, such a path corresponds to a tight cycle on~$m+k-1$ vertices.
	For $r\in \NN$ and $\alpha,\beta>0$, we say that a hypergraph~$H$ on~$n$ vertices is $(\beta,\alpha, r)$-connectable if for every $\l \in \{0,\dots,k-1\}$ and every pair of (not necessarily distinct)~$\beta$-connectable tuples $\seq u,\seq v$ there are at least $\alpha n^{r+\l}$ $\seq u, \seq v$-paths with $r+\l$ inner vertices.
\end{dfn}

In \ssign\ref{section:absorption} we actually prove that connectability is the bottleneck of tight Hamiltonicity in uniformly dense hypergraphs.
Basically, if~$H$ is a~$k$-uniform hypergraph with a mild~$\edgedot$-density (which is the weakest notion of interest, see \ssign\ref{section:digress}), has non-vanishing minimum degree, and is connectable, then~$H$ contains a tight Hamilton cycle.

\begin{thm}
	\label{thm:meta}
	Let $k\geq 3$.
	For every $d,\eps>0$ and $r\in \NN$ there exists $\beta>0$ such that for every $\alpha>0$ there exist $\rho>0$ and $n_0\in \NN$ for which the following holds.
	Let~$H$ be a~$k$-uniform $(\rho,d,\edgedot)$-dense hypergraph on $n\geq n_0$ vertices with $\delta_1(H)\geq \eps \binom{n}{k-1}$ that is $(\beta,\alpha, r)$-connectable.
	Then~$H$ contains a tight Hamilton cycle.
\end{thm}

Our main theorem is derived by a combination of Theorem~\ref{thm:meta} and a connecting lemma for~$\Qplus$-dense hypergraphs (see Lemma~\ref{lemma:connecting}).
The latter says that if $\rho,\alpha\ll \eps, \beta $ then every sufficiently large $(\rho, 2^{1-k}+\eps, \Qplus)$-dense~$k$-uniform hypergraph is $(\beta,\alpha, 4k-3)$-connectable. In the same way, Theorem~\ref{thm:main2} follows from Theorem~\ref{thm:meta} and a connecting lemma for~$\cherry$-dense hypergraphs (see Lemma~\ref{lemma:CherryConnecting}). To sketch the proof of Lemma~\ref{lemma:connecting}, we need one more key definition.
\begin{dfn}[Reachable tuples]
	\label{dfn:reachable}
	Given a~$k$-uniform hypergraph~$H=(V,E)$ on~$n$ vertices, $\seq v\in V^{k-1}$, $\zeta\in(0,1]$, and a positive integer~$\l$, we say that a~$(k-1)$-tuple~$\seq w\in V^{k-1}$ is \emph{$(\seq v, \l,\zeta)$-reachable} if there are at least~$\zeta n^{\l}$ $\seq v \seq w$-paths with~$\l$ inner vertices, where, unlike for the~$\seq u, \seq v$-paths above, the entries of~$\seq w$ appear at the end in their given order.

	The directed~$(k-1)$-uniform \emph{hypergraph of reachable tuples~$\seq \cR(\seq v,\l, \zeta)$} consists of all the tuples~$\seq w\in V^{k-1}$ that are $(\seq v, \l,\zeta)$-reachable in~$H$.
\end{dfn}

In particular, for a suitable choice of the parameters one can show that the hypergraph of reachable tuples of any~$\beta$-connectable tuple has size~$\Omega(n^{k-1})$.

The proof of the Connecting Lemma relies on the Hypergraph Regularity Method, for which some notation needs to be introduced.
In summary, the Hypergraph Regularity Lemma states that most edges of a sufficiently large hypergraph lie on a well-structured system of sets or \textit{complexes}.
In our context, a complex is a structure that supports the edges and behaves as expected in a random hypergraph.

Given~$\beta$-connectable tuples $\seq u, \seq v\in V^{k-1}$ we apply the Regularity Lemma to $(k-1)$-uniform hypergraphs built from their reachable tuples for some appropriate length.
In Lemma~\ref{lemma:everywhere} we prove that reachable tuples are uniformly dense in a strong sense, and so they have positive density on the resulting complexes.
On such a complex with~$k$ vertex classes, the~$\Qplus$-density guarantees that among the~$k$-cliques extending a tuple reachable from~$\seq u$ on the first~$k-1$ classes more than a~$2^{1-k}$ proportion are edges of~$H$.
By the Counting Lemma, the densities of the~$k-1$ hypergraphs formed by the other~$(k-1)$-sets contained in many of these edges then have a product larger than~$2^{1-k}$, and so their average is larger than~$1/2$ by the AM-GM inequality.
Since the same holds for~$\seq v$, for some~$j\in[k-1]$ the densities of the two hypergraphs avoiding the~$j$-th class add up to more than~$1$, and hence these two hypergraphs have a large intersection.
Each tuple in the intersection extends to edges leading back to~$\seq u$ and to edges leading back to~$\seq v$, which by supersaturation yields many paths connecting~$\seq u$ and~$\seq v$ as desired.

\section{Hypergraph Regularity}
\label{section:regularity}
In this section we go over the concepts and definitions needed for the Hypergraph Regularity Method.
\subsection{Regular complexes}
Before we dive into the definitions needed for stating the Hypergraph Regularity Lemma, we recall the standard notions for the graph case. We say that a bipartite graph~$P^{(2)}$ with vertex partition $V_1\dcup V_2$ is $(\delta, d_2)$-regular if for all subsets $U_1\subseteq V_1$ and $U_2\subseteq V_2$
\[
	\big|e(U_1,U_2)-d_2|U_1||U_2|\big|
	\leq \delta |V_1||V_2|\,.
\]

To generalise this notion, and aiming for an analogue of a counting lemma, it is important to consider how hypergraphs at the~$j$-uniform level are built upon $(j-1)$-uniform~$j$-cliques.
Throughout the paper the superindex ${(j)}$ on a hypergraph will always mean that the hypergraph is~$j$-uniform.
For an~$i$-uniform hypergraph~$P$ and~$j\geq i$ we denote by~$\cK_j(P)$ the set of all~$j$-sets of vertices whose~$i$-subsets are all edges of~$P$, where for partite hypergraphs~$P$ we only consider~$j$-sets with at most one vertex in each vertex class.
Given hypergraphs~$P^{(j-1)}$ and~$P^{(j)}$ we define the \emph{relative density $d(P^{(j)}|P^{(j-1)})$} of~$P^{(j)}$ with respect to~$P^{(j-1)}$ by
\[
	d\big(P^{(j)}|P^{(j-1)}\big)
	= \frac{\big|\cK_j (P^{(j-1)})\cap E(P^{(j)})\big|}{\big|\cK_j(P^{(j-1)})\big|}
\]
\noindent and if $\cK_j(P^{(j-1)})=\emptyset$ then we set $d(P^{(j)}|P^{(j-1)})=0$.

We have already defined $(\delta,d_2)$-regular graphs, so let $j\geq 3$ and $\delta,d_j\geq 0$.
Let~$P^{(j)}$ and~$P^{(j-1)}$ be two~$j$-partite hypergraphs on the same vertex partition.
We say that~$P^{(j)}$ is \emph{$(\delta,d_j)$-regular} with respect to~$P^{(j-1)}$ if for every subhypergraph $F\subseteq P^{(j-1)}$
\[
	\Big|\big|E(P^{(j)})\cap \cK_j (F)\big|-d_j\big|\cK_j(F)\big|\Big|
	\leq \delta \big|\cK_j(P^{(j-1)})\big|\,.
\]
As an example, a~$3$-uniform hypergraph is regular w.r.t.\ a graph if, for every subgraph of the graph, the triangles of this subgraph span roughly the average proportion of~$3$-uniform edges.

Moreover, if~$P^{(j)}$ and~$P^{(j-1)}$ are~$\l$-partite, for some $\l\geq j$, on $V_1\dcup V_2\dcup \dots \dcup V_\l$ then we say~$P^{(j)}$ is $(\delta,d_j)$-regular w.r.t.\ $P^{(j-1)}$ if it is regular for all of its $\binom{\l}{j}$ naturally induced~$j$-partite subhypergraphs.
We use the same convention for~$j=2$, where~$P^{(1)}$ stands for the vertex partition~$V_1\dcup \dots \dcup V_\l$.
Now we are ready to define the \textit{regular complexes}.

\begin{dfn}[Regular complex]Let $\l \geq k-1$. We say a family of hypergraphs $\big(P^{(2)}, \dots, P^{(k-1)}\big)$ is a $(k-1,\l)$-complex with vertex partition $V_1\dcup \dots \dcup V_{\l}$ if
	\begin{enumerate}[label=\rmlabel]
		\item \label{partito} $P^{(j)}$ is an~$\l$-partite~$j$-uniform hypergraph with vertex partition $V_1\dcup \dots \dcup V_{\l}$ for every $j=2,\dots, k-1$ and
		\item \label{shadow} $P^{(j)}\subseteq \cK_j(P^{(j-1)})$ for every~$j=3,\dots, k-1$.
	\end{enumerate}
	\noindent Such a complex is $(\delta, \boldsymbol{d})$-regular for $\delta>0$ and $\boldsymbol{d}=(d_2, \dots, d_{k-1})\in \RR^{k-2}_{\geq 0}$ if in addition
	\begin{enumerate}[label=\rmlabel]
		\setcounter{enumi}{2}
		\item $P^{(2)}$ is $(\delta, d_2)$-regular and~$P^{(j)}$ is $(\delta, d_j)$-regular w.r.t.~$P^{(j-1)}$ for $j=3,\dots,k-1$.
	\end{enumerate}
\end{dfn}

\subsection{Equitable partitions}
Here we inductively define a well-structured family of partitions $\mathbfcal{P} = \big(\cP^{(1)},\dots, \cP^{(k-1)}\big)$, where~$\cP^{(j)}$ is a partition of~$j$-sets of vertices.
It is convenient to think of~$\cP^{(j)}$ as a \textit{colouring} of these~$j$-sets, where the colourings from higher uniformities \emph{refine} the colourings from lower uniformities.
For~$j=1$, a colouring of the~$1$-sets corresponds simply to a vertex partition.
Then, we colour the~$2$-sets whose vertices lie in two different vertex classes, and we use different colours for different pairs of vertex classes.
Next, we colour the~$3$-sets whose~$2$-subsets are all coloured and have different colours, and two~$3$-sets may only receive the same colour if their~$2$-subsets show the same colour pattern.
Continuing in this way, we obtain colourings such that if two~$j$-sets have the same colour, then their~$i$-subsets show the same colour pattern for every $1\leq i<j$.
In particular, all~$j$-sets of a given colour are supported by the same $(j-1,j)$-complex.

Let us be more precise now.
Let $V_1\dcup \dots \dcup V_{t_1} = V$ be a partition of a vertex set~$V$ and set $\cP^{(1)}=\{V_1,\dots,V_{t_1}\}$.
For any $1\leq j\leq t_1$ we consider~$j$-sets which are transversal in~$\cP^{(1)}$, or rainbow in the colouring language, i.e.
\[
	\cK_j\big(\cP^{(1)}\big)
	=\big\{J\in V^{(j)} \colon |J\cap V_i| \leq 1 \text{ for all } V_i \in \cP^{(1)}\big\}\,.
\]

Suppose that for each $1\leq i \leq j-1$ we are given partitions~$\cP^{(i)}$ of $\cK_i\big(\cP^{(1)}\big)$ into~$i$-uniform~$i$-partite hypergraphs with vertex classes from~$\cP^{(1)}$.
We shall state which partitions of~$\cK_{j}(\cP^{(1)})$ are allowed to play the r\^ole of~$\cP^{(j)}$ in the equitable partition.
For that we need to pass through some more definitions.
For each $J'\in \cK_{j-1}\big(\cP^{(1)}\big)$ we denote by~$P^{(j-1)}_{J'}$ the hypergraph induced by $(j-1)$-sets in $\cK_{j-1}(\cP^{(1)})$ with the same colour as $J'$.
We will use the hat accent~`$\,\hat\ \,$' on a partite hypergraph to point out that its vertex partition has more vertex classes than the uniformity requires.
In the next level, for every $J \in \cK_j\big(\cP^{(1)}\big)$ we define the \textit{polyad} of~$J$ by
\[
	\hat{P}_J^{(j-1)}
	= \bigcup \big\{ P_{J'}^{(j-1)} \colon J'\in J^{(j-1)}\big\}\,,
\]

\noindent or the union of the hypergraphs containing each of the $(j-1)$-subsets of~$J$ in the previous partition.
For example, if $J\in \cK_3(\cP^{(1)})$ is a triple whose pairs are coloured red, blue, and green then~$\hat{P}_J^{(2)}$ is the graph induced by red, blue, and green edges.
In general, $\hat{P}_J^{(j-1)}$ is a~$j$-partite $(j-1)$-uniform hypergraph with vertex classes $V_i\in \cP^{(1)}$ such that $|V_i\cap J| = 1$ and edge set $\bigcup_{J'\in J^{(j-1)}} E\big( P_{J'}^{(j-1)} \big)$. Note that by definition
\[
	J
	\in \cK_j\big( \hat{P}_J^{(j-1)}\big)\,.
\]

More generally, for every $1\leq i <j$ we define the polyads
\[
	\hat{P}^{(i)}_J
	= \bigcup \big\{ P^{(i)}_I \colon I \in J^{(i)}\big\}\,.
\]
Consider now the family of all polyads
\[
	\hat{\cP}^{(j-1)}
	= \big\{\hat{P}_J^{(j-1)}\big\}_{J\in \cK_{j}(\cP^{(1)})}
\]
\noindent and observe that $\big\{\cK_j\big(\hat{P}^{(j-1)}\big)\ \colon \hat{P}^{(j-1)} \in \hat{\cP}^{(j-1)}\big\}$ is a partition of $\cK_j\big(\mathcal{P}^{(1)}\big)$.
Finally, we only allow~$\cP^{(j)}$ to be a refinement of such a partition or, in mathematical notation,
\begin{equation}
	\label{eq:struc-prop}
	\cP^{(j)} \prec\big\{\cK_j\big(\hat{P}^{(j-1)}\big)\ \colon \hat{P}^{(j-1)} \in \hat{\cP}^{(j-1)}\big\}\,.
\end{equation}

We build a structured family of partitions inductively, imposing property~\eqref{eq:struc-prop} at every level.
For~$j=2$ this property says that two pairs of the same colour lie between the same two vertex classes from~$\cP^{(1)}$.
Since we only colour transversal triples, i.e.\ those in $\cK_3\big(\cP^{(1)}\big)$, it follows that the three pairs of such a triple have three different colours.
For~$j=3$ the property then says that two triples of the same colour have the same three colours on their pairs, and hence their vertices lie in the same three classes.
In general, if two~$j$-sets have the same colour, then their~$i$-subsets are coloured in the same pattern for every $1\leq i<j$.
This leads to the following definition.

\begin{dfn}[Family of partitions]
	Let~$V$ be a set and $\boldsymbol{t} = (t_1,\dots,t_{k-1})\in \NN^{k-1}_{>0}$. We say that $\mathbfcal{P} = \mathbfcal{P}(k-1, \boldsymbol{t})=\big(\cP^{(1)}, \dots, \cP^{(k-1)}\big)$ is a family of partitions on~$V$ if
	\begin{enumerate}[label=\rmlabel]
		\item $\cP^{(1)}$ is a partition $V_1\dcup\dots\dcup V_{t_1}=V$ with~$t_1$ classes and
		\item for $j=2,\dots, k-1$ we have that~$\cP^{(j)}$ is a partition of $\cK_j\big(\cP^{(1)}\big)$ satisfying~\eqref{eq:struc-prop}.
		      Moreover,~$\big|\big\{P^{(j)} \in \cP^{(j)} \colon P^{(j)} \subseteq \cK_j(\hat{P}^{(j-1)})\big\}\big|=t_j$ for every polyad $\hat{P}^{(j-1)} \in \hat{\cP}^{(j-1)}$.
	\end{enumerate}
\end{dfn}

In some phrasings of Szemer\'edi's Regularity Lemma it is common to have the notion of a partition which encapsulates all the properties required by the Regularity Method. This notion is especially useful in the Hypergraph Regularity setup where the descriptions become more complex.

For the next definition, we need to introduce the following notation.
For a fixed~$J\in \cK_{j}(\cP^{(1)})$ we consider the~$(j-1,j)$-complex of polyads given by
\begin{equation}
	\label{dfn:complex_where}
	\hat{\mathbfcal{P}}_J^{(j-1)} = \big\{\hat{P}^{(2)}_J,\dots , \hat{P}^{(j-1)}_J\big\}\,.
\end{equation}

\begin{dfn}[Equitable family of partitions]
	Let $\mu,\delta>0$ and let~$V$ be a set of~$n$ vertices. We say a family of partitions $\mathbfcal{P} = \mathbfcal{P}(k-1, \boldsymbol{t})$ on~$V$ is $(\mu,\delta)$-equitable if
	\begin{enumerate}[label=\rmlabel]
		\item \label{equitable-it:fewsparce} $\big|V^{(k)}\setminus \cK_k \big(\cP^{(1)}\big)\big| \leq \mu |V|^k$,
		\item $\cP^{(1)} = \big\{ V_i \colon i\in [t_1]\big\}$ satisfies $|V_1|\leq \cdots \leq |V_{t_1}| \leq |V_1|+1$,
		\item for every $K\in \cK_k\big(\cP^{(1)}\big)$ the $(k-1,k)$-complex $\hat{\mathbfcal{P}}_K^{(k-1)}$ is $(\delta, \boldsymbol{d})$-regular for $\boldsymbol{d}=(1/t_2,\dots,1/t_{k-1})$,
		\item and for every $j\in [k-1]$ and for every $K\in \cK_k\big(\cP^{(1)}\big)$ we have
		      \[
			      \big|\cK_k\big(\hat{P}_K^{(j)}\big) \big|
			      =(1\pm \mu)\prod_{i=1}^j \left(\frac{1}{t_i}\right)^{\binom{k}{i}}n^k\,.
		      \]

	\end{enumerate}
\end{dfn}

\subsection{Regularity and counting lemmata}

We have defined $(\mu,\delta)$-equitable families of partitions, which are the outcome of the Hypergraph Regularity Lemma. Now we state a version of the Regularity Lemma that follows from the one proved by R\"odl and the third author in~\cite{hypregularity} (in their notation with~$r=1$, after rescaling~$\delta_k$, adjusting the class sizes, and using the Counting Lemma for the last property of equitability).

\begin{lemma}[Regularity Lemma]
	\label{lemma:regularity}
	For every $k\geq 2$, $\mu>0$, $\delta_k>0$, and for every function $\delta\colon\NN^{k-1}\to (0,1]$ there exist integers~$T_0$ and~$n_0$ such that the following holds for every~$k$-uniform hypergraph $H=(V,E)$ on $n\geq n_0$ vertices.

	There is $\boldsymbol{t}=(t_1,\dots, t_{k-1})\in \NN^{k-1}_{>0}$ and a family of partitions $\mathbfcal{P}=\mathbfcal{P}(k-1,\boldsymbol{t})$ satisfying:
	\begin{enumerate}[label=\alabel]
		\item \label{reg-it:equitable} $\mathbfcal{P}$ is~$T_0$-bounded (i.e.\ $t_i\leq T_0$ for every~$i\in[k-1]$) and $(\mu,\delta(\boldsymbol{t}))$-equitable and
		\item \label{reg-it:fewirregular} for all but at most $\delta_k \big|\cK_k(\cP^{(1)})\big|$ sets $K\in \cK_k(\cP^{(1)})$ the hypergraph~$H$ is $(\delta_k, d_K)$-regular w.r.t.\ the polyad $\hat{P}^{(k-1)}_K\in \hat{\cP}^{(k-1)}$, where $d_K = d\big(H|\hat{P}_K^{(k-1)}\big)$.\qed
	\end{enumerate}

\end{lemma}

We now state a version of the so-called \textit{Counting Lemma}.

\begin{lemma}[Counting Lemma]
	\label{lemma:CountingLemma}
	For $\l\geq k\geq 2$ and $\mu, d_k>0$ there exists $\delta_k>0$ and there are functions $\delta\colon\NN^{k-2}\to (0,1]$ and $N\colon\NN^{k-2}\to \NN$ such that the following holds for every $\boldsymbol{t}=(t_2,\dots, t_{k-1}) \in \NN^{k-2}_{>0}$. Suppose
	\begin{enumerate}[label=\nlabel]
		\item $\mathbfcal{P}=(P^{(i)})_{i=2}^{k-1}$ is a $(\delta(\boldsymbol{t}), (d_2, \dots, d_{k-1}))$-regular $(k-1,\l)$-complex with $d_j\geq 1/t_j$ for every~$j\in\{2,\dots,k-1\}$ and with parts $V_1\dcup \dots \dcup V_{\l}$ each with $m \geq N(\boldsymbol{t})$ vertices, and
		\item $\mathcal{H}^{(k)}\subseteq \mathcal{K}_k(P^{(k-1)})$ is $(\delta_k,d_{\Lambda})$-regular w.r.t.~$P^{(k-1)}[\Lambda]$ with $d_\Lambda >d_k$ for every $\Lambda \in [\l]^{(k)}$.
	\end{enumerate}
	\noindent Then
	\[
		\big|\mathcal{K}_\l(\mathcal{H}^{(k)})\big|
		= (1\pm \mu)\prod_{j=2}^{k-1}d_j^{\binom{\l}{j}}\times \prod_{\Lambda\in [\l]^{(k)}}d_\Lambda \times m^\l\,.
	\]
	\qed
\end{lemma}

The statement presented in~\cite{countinglemma} required a slightly different definition of `regular hypergraph', but as mentioned in~\cite{rinregularity}*{Remark 1.6}, the version presented here also holds.
The upper bound and densities~$d_\Lambda$ depending on~$\Lambda$ can be derived from the lower bound by standard arguments (random sparsification, and lower bounds for the numbers of cliques of all~$2^{\binom{\l}{k}}$ types obtained by replacing some of the~$\mathcal{H}^{(k)}[\Lambda]$ by their complements in~$\cK_k(P^{(k-1)}[\Lambda])$).

Finally, we need a~`local version' of the Counting Lemma, which is not hard to prove using Lemma~\ref{lemma:CountingLemma} and the Cauchy--Schwarz inequality.
We state it for~$\l=k+1$.

\begin{lemma}[Counting Lemma -- local version]
	\label{lemma:CountingLemmaLoc}
	For $k\geq 2$ and $\mu, d_k>0$ there exists $\delta_k>0$ and there are functions $\delta\colon\NN^{k-2}\to (0,1]$ and $N\colon\NN^{k-2}\to \NN$ such that the following holds for every $\boldsymbol{t}=(t_2,\dots, t_{k-1}) \in \NN^{k-2}_{>0}$. Suppose
	\begin{enumerate}[label=\nlabel]
		\item $\mathbfcal{P}=(P^{(i)})_{i=2}^{k-1}$ is a $(\delta(\boldsymbol{t}), (d_2, \dots, d_{k-1}))$-regular $(k-1,k+1)$-complex with $d_j\geq 1/t_j$ for every~$j\in\{2,\dots,k-1\}$ and with parts $V_1\dcup \dots \dcup V_{k+1}$ each with $m \geq N(\boldsymbol{t})$ vertices, and
		\item $\mathcal{H}^{(k)}\subseteq \mathcal{K}_k(P^{(k-1)})$ is $(\delta_k,d_{\Lambda})$-regular w.r.t.~$P^{(k-1)}[\Lambda]$ with $d_\Lambda >d_k$ for every $\Lambda \in [k+1]^{(k)}$.
	\end{enumerate}
	\noindent Then, for all but at most~$\mu\big|\mathcal{H}^{(k)}[V_1\dcup\dots \dcup V_k]\big|$ edges~$e\in \mathcal{H}^{(k)}[V_1\dcup\dots \dcup V_k]$ we have
	\[
		\big|\{K\in \cK_{k+1}(\mathcal{H}^{(k)})\colon e\subseteq K\}\big|
		=
		(1\pm \mu)
		\prod_{j=2}^{k-1}d_j^{\binom{k}{j-1}}\times
		\prod_{\substack{\Lambda\in [k+1]^{(k)} \\ \Lambda \ni k+1}}d_{\Lambda} \times m\,.
	\]
	\qed
\end{lemma}

By standard arguments, Lemmata~\ref{lemma:CountingLemma} and~\ref{lemma:CountingLemmaLoc} remain valid if the parts only satisfy
\[
	|V_i|=(1\pm\delta(\boldsymbol{t}))m\,,
\] 
when~$m^\l$ and~$m$ are replaced by~$|V_1|\cdots|V_\l|$ and~$|V_{k+1}|$, respectively.

\section{Reachable tuples are everywhere}
\label{section:reachable}

The first step towards the Connecting Lemmata is to show that the tuples reachable from a given~$\beta$-connectable tuple are spread over the whole hypergraph.
More precisely, this section is devoted to showing that the~$(k-1)$-uniform directed hypergraph of reachable tuples (see Definition~\ref{dfn:reachable}) is~$[k-1]^{(k-2)}$-dense, where this density is defined analogously to the one for non-directed hypergraphs.
The density~$d'$ obtained in Lemma~\ref{lemma:everywhere} might be much smaller than~$1/2$, so the sets of tuples reachable from two connectable tuples need not intersect.
In a nutshell, we shall therefore prove Lemma~\ref{lemma:connecting} by extending the tuples reachable from each of two given connectable tuples to edges and finding a corner of the hypergraph where the densities of the two hypergraphs formed by the other~$(k-1)$-subsets of these edges add up to more than~$1$.

We will consider \emph{ordered} tuples along regular complexes.
Given a~$(k-1,k)$-complex~$\cP$ with vertex partition~$V_1\cup\cdots\cup V_k$ and an unordered tuple~$x\in \cK_k(\cP^{(k-1)})$ we will often write~$\seq x=(x_1,\dots, x_k) \in V^k$ to refer to an \emph{ordered tuple} for which~$x_i\in V_i$ for every~$i\in [k]$.
Similarly, for a~$(k,k)$-complex~$\cS$ and an unordered tuple~$x\in \cS^{(k)}$, we denote by 
\[
	\seq x=(x_1,\dots, x_k)\in V^k
\] 
the ordering where~$x_i\in V_i$.
The sets of all such ordered tuples are denoted by~$\cK_k(\seq\cP^{(k-1)})$ and~$\seq\cS^{(k)}$, respectively.

\begin{lemma}
	\label{lemma:everywhere}
	For every integer~$k\geq 3$ and
	for every~$d, \beta>0$ there exist~$d',\zeta>0$ such that for every~$\rho'>0$ there exist~$\rho>0$ and~$n_0\in \NN$ for which the following holds. 
	
	For every~$(\rho,d,\Qplus)$-dense~$k$-uniform hypergraph~$H$ on~$n\geq n_0$ vertices and
	for every integer $\l \in \{0,\dots,k-1\}$ and every~$\beta$-connectable tuple~$\seq v\in V(H)^{k-1}$ the directed hypergraph~$\seq \cR(\seq v, \l + k-1, \zeta\beta^\l)$ is~$(\rho',d', [k-1]^{(k-2)})$-dense.
\end{lemma}

The proof of Lemma~\ref{lemma:everywhere} is sketched as follows. First we greedily find tight walks starting from~$\seq v$ by walking $\l+k-1$ steps. Since~$\seq v$ is connectable, we find $\Omega(n^{\l+k-1})$ such walks.
We save for later the directed $(k-1)$-uniform hypergraph consisting of the tuples in which many of these walks end and call it~$P$.
We then consider an arbitrary collection $\{\cF_i\}_{i\in[k-1]}$ of $(k-2)$-uniform hypergraphs and we aim to prove that a positive proportion of the $(k-1)$-cliques induced by them belongs to the set of reachable tuples of~$\seq v$.

By a standard application of the Regularity Method to these hypergraphs~$\cF_i$, we are able to prove that most of the $(k-1)$-cliques lie in regular $(k-2,k-1)$-complexes.
In the next lemma we show how to connect~$P$ to a regular $(k-2,k-1)$-complex by carefully building walks in an upward fashion with respect to the different uniformities of the complex, i.e.\ after~$j\leq k-2$ steps the last~$j$ vertices form an edge of the~$j$-uniform hypergraph of the complex.

\subsection{Reachable tuples on regular complexes}

We now prove the following lemma.

\begin{lemma}\label{lemma:prereachable}
	Let~$k\geq 3$.
	Given~$d,\xi\in (0,1)$ there is~$\zeta>0$ such that for any given~$d_{k-2}>0$ there is a~$\delta_{k-2}>0$ such that for every $d_0>0$
	there are constants~$\delta, \rho>0$ and~$n_0$ for which the following holds.
	Let $\boldsymbol{d} = (d_1,\dots, d_{k-2})$ with~$d_i\geq d_0$ for every~$i\in [k-3]$ and let $\boldsymbol \delta_{k-2} = (\delta, \dots, \delta, \delta_{k-2})\in (0,1]^{k-2}$.
	Let~$H=(V,E)$ be a~$(\rho, d, \Qplus)$-dense~$k$-uniform hypergraph on $n\geq n_0$ vertices, let~$V_1,\dots,V_{k-1}\subseteq V$, and suppose that
	\begin{enumerate}[label=\nlabel]
		\item $P\subseteq V^{k-1}$ is a set of at least $\xi n^{k-1}$ ordered~$(k-1)$-tuples and
		\item $\cS=(\cS^{(1)},\dots,\cS^{(k-2)})$ is a $(\boldsymbol \delta_{k-2}, \boldsymbol{d})$-regular $(k-2, k-1)$-complex with vertex partition $V_1\cup\dots \cup V_{k-1}$, that is, $\cS^{(1)}=V_1\cup\dots\cup V_{k-1}$ with~$|V_i|=(1\pm\delta)d_1n$ for every~$i\in[k-1]$, $\cS^{(j)}$ is $(\delta,d_j)$-regular w.r.t.~$\cS^{(j-1)}$ for every~$2\leq j\leq k-3$, and, if~$k\geq 4$, for every~$\Lambda\in[k-1]^{(k-2)}$ the hypergraph~$\cS^{(k-2)}[\Lambda]$ is $(\delta_{k-2},d_\Lambda)$-regular w.r.t.~$\cS^{(k-3)}[\Lambda]$ for some~$d_\Lambda\geq d_{k-2}$.
	\end{enumerate}
	Then there are at least~$\zeta|\cK_{k-1}({\cS}^{(k-2)})|$ tuples~$\seq v\in \cK_{k-1}({\seq\cS}^{(k-2)})$ for which there are at least~$\zeta n^{k-1}$ paths on~$2k-2$ vertices starting at~$P$ and ending at~$\seq v$.
\end{lemma}

\begin{proof}
	We define auxiliary constants~$\zeta_1,\dots,\zeta_{k-1}$ recursively by taking~$\zeta_1=\xi d/2$ and
	\begin{align}\label{eq:zeta}
		\zeta_{j+1} = \frac{\zeta_j^{4}d}{128}\,,
	\end{align}
	then let~$\zeta=\zeta_{k-1}^2/8$.
	Given~$d_{k-2}$ choose~$\delta_{k-2}>0$ sufficiently small, in particular small enough for applications of Lemmata~\ref{lemma:CountingLemma} and~\ref{lemma:CountingLemmaLoc} with~$k-2$ instead of~$k$, $\l=k-1$, $d_{k-2}/2$ instead of~$d_k$, and~$\mu = \zeta_{k-2}^2/12$.
	Similarly, given~$d_0$ choose~$\delta>0$ sufficiently small, in particular~$\delta \leq \delta(\lceil 1/d_0\rceil, \dots, \lceil 1/d_0\rceil)$ for both functions~$\delta\colon\NN^{k-4} \to (0,1]$ given by Lemmata~\ref{lemma:CountingLemma} and~\ref{lemma:CountingLemmaLoc} with~$k-2$ instead of~$k$.
	Finally, choose~$\rho>0$ to be sufficiently small and~$n_0$ to be sufficiently large.
	If~$k=3$, then the complex consists of the vertex classes~$V_1$ and~$V_2$ only, its~$2$-cliques are the pairs in~$V_1\times V_2$, and every vertex of~$V_1$ lies in exactly~$|V_2|$ of them. In this case the applications of Lemmata~\ref{lemma:CountingLemma} and~\ref{lemma:CountingLemmaLoc} below are replaced by these facts, $\delta_{k-2}$ plays no r\^ole, and~$\delta$ only needs to be sufficiently small.

	Given~$\boldsymbol{d} = (d_1,\dots, d_{k-2})$ with~$d_i\geq d_0$ for all~$i\in [k-3]$ and~$\boldsymbol \delta = (\delta, \dots, \delta, \delta_{k-2})\in (0,1]^{k-2}$ let~$\boldsymbol{d}_i = (d_1,\dots, d_i)$ for every~$i\in [k-2]$ and~$\boldsymbol \delta_i = (\delta, \dots, \delta)\in (0,1]^i$ for~$i\in [k-3]$.
	Moreover, for~$j\in [k-2]$ we set
	\[
		\Pi_j
		= \prod_{i=1}^j d_i^{\binom{j}{i}}\ \qquad \text{and} \qquad \Pi_{k-1}
		=\prod_{i=1}^{k-2}d_i^{\binom{k-1}{i}}\,.
	\]

	Here, if~$k\geq 4$, the factors~$d_{k-2}$ of~$\Pi_{k-2}$ and~$d_{k-2}^{k-1}$ of~$\Pi_{k-1}$ are replaced by~$d_{[k-2]}$ and by the product of all~$d_\Lambda$ with~$\Lambda\in[k-1]^{(k-2)}$, respectively.
	For~$i\in [k-2]$ let~${\cS}_i$ be the~$(i,i)$-complex induced by $V_1,\dots, V_i$. At this point we will not go all the way to~$V_{k-1}$ because the last step in our proof asks for a slightly different argument.
	It should be clear from the definition of complexes that~$\cS_i$ is~$(\boldsymbol\delta_i, \boldsymbol{d}_i)$-regular for every~$i\in [k-2]$, which is inherited from~${\cS}$.
	We iteratively construct sets~$X_1, \dots, X_{k-2}\subseteq V^k$ such that
	\begin{enumerate}[label=\jalabel]
		\item the number of $(k-1+j)$-paths between~$P$ and~$X_j$ is at least~$\zeta_j^2 \Pi_j n^{k-1+j}$,
		      \label{it:paths}
		\item $|X_j|\geq \zeta_j \Pi_j n^k$, and \label{it:size}
		\item for every~$\seq x = (x_1,\dots, x_k)\in X_j$ we have that~$x_{k-j+i}\in V_{i}$ for every~$i\in [j]$ and the~$j$-tuple~$(x_{k-j+1}, \dots, x_k)\in {\seq \cS}_j^{(j)}$.\label{it:XinR}
	\end{enumerate}
	Here a~$(k-1+j)$-path between~$P$ and~$X_j$, or from~$P$ to~$X_j$, is a tight path on~$k-1+j$ vertices whose first~$k-1$ vertices form a tuple in~$P$ and whose last~$k$ vertices form a tuple in~$X_j$.
	Note that by construction, for~$\seq x=(x_1,\dots, x_k)\in X_j$ we have~$x_1\cdots x_k\in E(H)$.

	For the first step, note that the~$\Qplus$-density of~$H$ implies that
	\[
		|E(P,V_1)|
		\geq d|P||V_1|-\rho n^k
		\geq \frac{d\xi d_1}{2}n^k
		= \zeta_1\Pi_1 n^k\,.
	\]
	Therefore, if we set $X_1=E(P,V_1)$ then \hyperref[it:size]{(\textit{b\,})$_1$} is given by the equation above.
	Moreover, \hyperref[it:paths]{(\textit{a\,})$_1$} follows directly since every edge in~$X_1$ is itself a~$k$-path between~$P$ and~$X_1$ and \hyperref[it:XinR]{(\textit{c\,})$_1$} is true since ${\cS}_1^{(1)}=V_1$.

	We suppose~\ref{it:paths},~\ref{it:size}, and~\ref{it:XinR} hold for some $j\in [k-3]$ and we shall find~$X_{j+1}$.
	Let
	\begin{multline*}
		Y_j= \big\{\seq y\in {\seq\cS}_j^{(j)} \colon
		\text{the number of $(k-1+j)$-paths } \\
		\text{from~$P$ to~$X_j$ ending in~$\seq y$ is at least $\zeta_j^2n^{k-1}/2$}\big\}\,.
	\end{multline*}
	\noindent Due to~\ref{it:paths} the number of $(k-1+j)$-paths between~$P$ and~$X_j$ is at least $\zeta_j^2\Pi_j n^{k+j-1}$.
	Noting that~$\delta\ll d_i$ for every~$i\in [j]$, a double-counting argument (over elements $\seq y\in \seq\cS_j^{(j)}$ and paths from~$P$ to~$X_j$ which end in~$\seq y$) gives us that
	\begin{align*}
		\zeta_j^2\Pi_{j}n^{k+j-1}
		\leq
		|{\cS}_j^{(j)}| \cdot \frac{\zeta_j^2n^{k-1}}{2} + |Y_j|n^{k-1}
		\leq
		\frac{3}{4}\Pi_j\zeta_j^2n^{k+j-1} + |Y_j|n^{k-1}\,.
	\end{align*}
	This implies
	\begin{align}\label{eq:boundY}
		|Y_j|\geq \frac{\zeta_j^2\Pi_j}{4}n^j\,.
	\end{align}

	To find~$X_{j+1}$ we will let go of the first coordinate of the elements of~$X_j$ to obtain a set of $(k-1)$-tuples that will fit into the next application of the~$\Qplus$-density.
	Moreover, we will also impose that they end in elements of~$Y_j$, which yields many candidates for edges, and that they are popular (see below), which ensures that \hyperref[it:paths]{(\textit{a\,})$_{j+1}$} will hold.
	More precisely, we define
	\[
		X_j'
		= \{\seq x=(x_1,\dots, x_{k-1})\in V^{k-1}\colon (x_{k-j}, \dots, x_{k-1})\in Y_j\text{ and~$\seq x$ is popular}\}\,,
	\]
	where we call a tuple in~$V^{k-1}$ \emph{popular} if it is the end of at least~$\zeta_j^2n^j/4$ paths from~$P$ to~$X_j$.
	Recall that~$\cK_k(X_j',{\seq\cS}_{j+1}^{(j+1)})$ is the set of~$k$-tuples whose first~$k-1$ entries form a tuple in~$X_j'$ and whose last~$j+1$ entries form a tuple in~${\seq\cS}_{j+1}^{(j+1)}$.
	We want to show that there are many~$k$-tuples in~$\cK_k(X_j',{\seq \cS}_{j+1}^{(j+1)})$ so that later we can prove that some of them are actually edges in~$H$.
	We claim that, by definition of~$Y_j$, for every~$\seq y\in Y_j$ we have
	\[
		|\{\seq x\in X_j'\colon \text{ there is a~$\seq x_0\in V^{k-j-1}$ with~$(\seq x_0, \seq y)=\seq x$}\}|
		\geq \frac{\zeta_j^2}{4}n^{k-1-j}\,.
	\]
	To see why, note that each~$\seq y\in Y_j$ has at least~$\zeta^2_j n^{k-1}/2$ paths from~$P$ to~$X_j$ that end in~$\seq y$, and fewer than~$n^{k-1-j}\cdot\zeta_j^2n^j/4$ of them end in a~$(k-1)$-tuple that is not popular.
	Since each popular tuple is the end of at most~$n^j$ such paths, at least~$\zeta_j^2n^{k-1-j}/4$ popular tuples end in~$\seq y$, and all of them belong to~$X_j'$.
	Moreover, since~${\cS}_{j+1}$ is $(\boldsymbol\delta_{j+1},\boldsymbol{d}_{j+1})$-regular, almost all~$j$-tuples in~${\cS}_{j}$ have roughly the average degree in~${\cS}_{j+1}$.
	In particular, as~$\delta\ll \zeta, d_i$ for every~$i\in [j+1]$ (and, if~$j=k-3$, as~$\delta_{k-2}\ll \zeta_{k-3}^2d_{k-2}$), there are at least~$|Y_j|/2$ tuples in~$Y_j$ whose degree into~${\cS}_{j+1}$ is at least~$ \frac{\Pi_{j+1}}{2\Pi_j}n$, i.e.\ half of the average degree.
	Putting all these together we obtain
	\begin{align}\label{eq:cliquebound}
		|\cK_k(X_j', {\seq \cS}_{j+1}^{(j+1)})|
		\overset{\phantom{\eqref{eq:boundY}}}{\geq}
		\frac{\zeta_j^2}{4}n^{k-1-j}
		\cdot
		\frac{|Y_j|}{2}\cdot
		\frac{\Pi_{j+1}}{2\Pi_j}n
		\overset{\eqref{eq:boundY}}{\geq}
		\frac{\zeta_j^4}{64} \Pi_{j+1} n^k\,.
	\end{align}
	Define~$X_{j+1}=E(X_j', {\seq \cS}_{j+1}^{(j+1)})$ and note that this directly entails~\hyperref[it:XinR]{(\textit{c\,})$_{j+1}$}.
	The fact that~$H$ is~$\Qplus$-dense implies that it is~$\{[k-1], [k-j,k]\}$-dense as well, which means exactly that
	\[
		|X_{j+1}|
		\overset{\phantom{\eqref{eq:cliquebound}}}{\geq}
		d|\cK_k(X_j', {\seq\cS}_{j+1}^{(j+1)})| - \rho n^k
		\overset{\eqref{eq:cliquebound}}{\geq}
		\frac{d\zeta_j^4}{128}\Pi_{j+1} n^k
		\overset{\eqref{eq:zeta}}{=}
		\zeta_{j+1} \Pi_{j+1} n^k\,.
	\]
	In other words, \hyperref[it:size]{(\textit{b\,})$_{j+1}$} holds.

	To see~\hyperref[it:paths]{(\textit{a\,})$_{j+1}$}, let~$(\seq x',x)\in X_{j+1}$, so that~$\seq x'\in X_j'$ is popular.
	All but at most~$jn^{j-1}$ of the at least~$\zeta_j^2n^j/4$ paths from~$P$ to~$X_j$ ending in~$\seq x'$ avoid~$x$, and each of them extends by~$x$ to a path from~$P$ to~$X_{j+1}$, since its last~$k$ vertices form~$(\seq x',x)\in X_{j+1}$.
	Hence there are at least~$|X_{j+1}|\cdot\zeta_j^2n^j/8\geq \zeta_j^2\zeta_{j+1}\Pi_{j+1}n^{k+j}/8\geq\zeta_{j+1}^2\Pi_{j+1}n^{k+j}$ paths between~$P$ and~$X_{j+1}$.

	After finding sets~$X_1,\dots, X_{k-2}$, each of them satisfying~\ref{it:paths}--\ref{it:XinR} for~$j\in[k-2]$, respectively, we shall finally construct a set~$X_{k-1}$ satisfying~\hyperref[it:paths]{(\textit{a\,})$_{k-1}$},~\hyperref[it:size]{(\textit{b\,})$_{k-1}$}, and such that $(x_2,\dots,x_k)\in \cK_{k-1}({\seq\cS}^{(k-2)})$ for every~$(x_1,\dots,x_k)\in X_{k-1}$.
	Let~$Y_{k-2}$ and~$X_{k-2}'$ be defined analogously to~$Y_j$ and~$X_{j}'$ before.
	Roughly speaking, we need to extend the paths ending in~$X_{k-2}$ to tuples in the set~$\cK_{k-1}({\cS}^{(k-2)})$, which are not themselves part of the complex~${\cS}$ as before.
	However, the Counting Lemma will allow us to proceed.

	More precisely, since~$\cS$ is~$(\boldsymbol{\delta}_{k-2},\boldsymbol{d}_{k-2})$-regular, Lemma~\ref{lemma:CountingLemmaLoc} implies that most~$(k-2)$-tuples in~${\cS}^{(k-2)}$ are contained in roughly the average number of cliques in $\cK_{k-1}({\cS}^{(k-2)})$.
	Note that~$\cK_k(X_{k-2}',\cK_{k-1}({\seq\cS}^{(k-2)}))=\cK_k(\ccG)$ for the~$\cQ$-family~$\ccG$ with
	\[
		\cQ=\{[k-1]\}\cup[2,k]^{(k-2)}\preceq\Qplus
	\]
	given by~$G_{[k-1]}=X_{k-2}'$ and, for~$Q\in[2,k]^{(k-2)}$, by the set~$G_Q\subseteq V^Q$ of all~$(x_q)_{q\in Q}$ with~$x_q\in V_{q-1}$ for every~$q\in Q$ and, if~$k\geq 4$, with~$\{x_q\colon q\in Q\}\in\cS^{(k-2)}$.
	Proceeding as before, we obtain the following bound analogous to~\eqref{eq:cliquebound}
	\[
		|\cK_k(X_{k-2}', \cK_{k-1}({\seq\cS}^{(k-2)}))|
		\geq
		\frac{\zeta_{k-2}^4}{64} \Pi_{k-1} n^k
		=
		\frac{2\zeta_{k-1}}{d}\Pi_{k-1}n^k\,.
	\]
	Thus, take~$X_{k-1} = E_H(\ccG)$, and observe that the~$\Qplus$-density of~$H$ yields
	\[
		|X_{k-1}|
		\geq
		d|\cK_k(\ccG)| - \rho n^k
		\geq
		\zeta_{k-1}\Pi_{k-1}n^k\,.
	\]
	In other words, \hyperref[it:size]{(\textit{b\,})$_{k-1}$} holds, and \hyperref[it:paths]{(\textit{a\,})$_{k-1}$} follows exactly as \hyperref[it:paths]{(\textit{a\,})$_{j+1}$} above, since the first~$k-1$ entries of every element of~$X_{k-1}$ form a popular tuple in~$X_{k-2}'$.
	Finally, the set of $(k-1)$-tuples from the statement of the lemma is~$Y_{k-1}$, defined analogously to how we defined~$Y_1,\dots, Y_{k-2}$.
	More precisely, let
	\begin{multline*}
		Y_{k-1}= \big\{\seq y\in \cK_{k-1}\big({\seq\cS}^{(k-2)}\big) \colon
		\text{the number of $(2k-2)$-paths} \\
		\text{from~$P$ to~$X_{k-1}$ that end in~$\seq y$ is at least $\zeta_{k-1}^2n^{k-1}/2$}\big\}\,.
	\end{multline*}
	As in~\eqref{eq:boundY}, now using~$|\cK_{k-1}({\cS}^{(k-2)})|\leq \frac{3}{2}\Pi_{k-1}n^{k-1}$ (Lemma~\ref{lemma:CountingLemma}), it can be proven that $|Y_{k-1}|\geq \zeta_{k-1}^2\Pi_{k-1}n^{k-1}/4$.
	Owing to the choice of~$\zeta$ we have~$|Y_{k-1}|\geq \zeta|\cK_{k-1}({\cS}^{(k-2)})|$, which concludes the proof.
\end{proof}

\subsection{Proof of Lemma~\ref{lemma:everywhere}}

Fix~$k$, $d$, and~$\beta$, where we may assume~$d,\beta<1$, and let $\xi_*=\beta^{2k-2}/2$, and for the~$\l\in\{0,\dots,k-1\}$ under consideration let $\xi=\beta^{\l+k-1}/2\geq\xi_*$.
First, apply Lemma~\ref{lemma:prereachable} with~$\xi_*$ instead of~$\xi$ to obtain~$\zeta_0>0$ and set~$\zeta=\zeta_0\beta^{k-1}/4$.
Let
\[
	d'
	= \frac{\zeta_0}{2(k-1)^{k-1}}\,,
\]
and given~$\rho'>0$ consider auxiliary variables~$\mu \ll d_{k-2} \ll \rho'$.
Moreover, let~$\delta_{k-2}\leq d_{k-2}$ be obtained through Lemma~\ref{lemma:prereachable} and, if~$k\geq 4$, set the map~$\delta\colon\NN^{k-3}\to (0,1]$ where~$\delta(t_1, \dots, t_{k-3})$~is obtained from Lemma~\ref{lemma:prereachable} with~$d_0 = \min_{i\in [k-3]} 1/t_i$.
Thus, if~$k\geq 4$, Lemma~\ref{lemma:regularity}, with~$k-2$ instead of~$k$ and in the version with an initial partition into~$k-1$ classes used below, yields an integer~$T_0$, and for~$k=3$ we set~$T_0=1$, as no regularity is needed then (see below).
We finally choose~$\rho$ to be small enough for an application of Lemma~\ref{lemma:prereachable} with~$d_0\geq 1/T_0$.
Let~$n_0$ be sufficiently large w.r.t.\ all other variables.
Let~$H$ be as in the statement of the lemma.

Let $Q_i=[k-1]\setminus \{i\}$ and let $\cF_i\subseteq V^{Q_i}$ and $\cF=\bigcup_{i\in [k-1]}\cF_i$.
Note that $\cK_{k-1}(\cF)$ is the set of ordered $(k-1)$-tuples for which the removal of the~$i$-th entry yields an element from~$\cF_i$.
Our goal is to show that
\[
	|\seq \cR(\seq v, \l+k-1,\zeta\beta^{\l})\cap \cK_{k-1}(\cF)|
	\geq d'|\cK_{k-1}(\cF)| - \rho'n^{k-1}\,,
\]

\noindent and therefore we may assume that $|\cK_{k-1}(\cF)|\geq \rho'n^{k-1}$.

Since~$\seq v$ is~$\beta$-connectable, there exists a~$\beta$-connecting subhypergraph $H_\beta\subseteq H$ with $d_{H_\beta}(\seq v)>0$, and hence $d_{H_\beta}(\seq v)\geq \beta n$.
Since every $(k-1)$-tuple in~$H_\beta$ has codegree either~$0$ or at least $\beta n$, and the last~$k-1$ vertices of a tight walk in~$H_\beta$ lie in its last edge, we can find at least $(\beta n)^{\l+k-1}=2\xi n^{\l+k-1}$ walks starting at~$\seq v$ with $\l+k-1$ additional vertices. If $P\subseteq V^{k-1}$ is the set of $(k-1)$-tuples~$\seq w$ for which there are at least $\xi n^\l$ $\seq v \seq w$-walks with~$\l$ inner vertices then
\[
	|P|
	\geq \xi n^{k-1}\,.
\]
We intend to use~$P$ in an application of Lemma~\ref{lemma:prereachable}, so we will apply the Regularity Lemma to find a complex supporting edges from~$\cF$.
In order to keep track of the order of vertices in~$\cF_i$, we take a random equipartition $V=V_1\cup \dots \cup V_{k-1}$.
We call $\cT_i=\{\seq u \in \cF_i \colon u_j\in V_j \text{ for every } j\in Q_i\}$ the set of \emph{transversal} elements of~$\cF_i$ and set~$\cT=\bigcup_{i\in [k-1]}\cT_i$.
The \emph{transversal cliques} $\cK_{k-1}(\cT)\subseteq \cK_{k-1}(\cF)$ are the cliques formed by transversal elements of~$\cF$.
Since~$|\cK_{k-1}(\cF)|\geq\rho'n^{k-1}$, we have~$|\cF_i|\geq\rho'n^{k-2}$ for every~$i\in[k-1]$, and a standard probabilistic argument yields a realisation of the random partition that satisfies
\[
	|\cT_i|\geq \frac{|\cF_i|}{2(k-1)^{k-2}}
	\qand
	|\cK_{k-1}(\cT)| \geq \frac{|\cK_{k-1}(\cF)|}{2(k-1)^{k-1}}\,,
\]
for every $i\in [k-1]$.

If~$k=3$, then~$\cK_2(\cT)=\cT_2\times\cT_1$, no regularity is needed, and the argument of Lemma~\ref{lemma:prereachable} applies directly to the vertex classes~$\cT_2$ and~$\cT_1$ (with~$\Pi_1=|\cT_2|/n$ and~$\Pi_2=|\cT_2||\cT_1|/n^2$, where~$|\cT_i|\geq|\cF_i|/4\geq\rho'n/4\geq d_{k-2}n$).
It yields at least~$\zeta_0|\cK_2(\cT)|$ tuples~$\seq u\in\cK_2(\cT)$ that are end points of at least~$\zeta_0n^2$ paths starting from~$P$ on~$4$ vertices, and we conclude as below with~$\cT'=\cT$ and this single complex in place of the complexes~$\cS_K$ defined below (the cleaning step is only needed for~$k\geq 4$).
For~$k\geq 4$, the Regularity Lemma (Lemma~\ref{lemma:regularity}) yields a vector~$\boldsymbol{t}=(t_1,\dots, t_{k-3})\in \NN^{k-3}_{>0}$ with~$t_i\leq T_0$ for every~$i\in [k-3]$ and a family of partitions $\mathbfcal{P}=\mathbfcal{P}(k-3,\boldsymbol{t})$ for~$\cT$ satisfying the conclusions of the lemma, which we state when needed. Here we use the version of the lemma with an initial partition (see~\cite{hypregularity}*{Lemma~4.1}), so that~$\cP^{(1)}$ refines~$V_1\cup\dots\cup V_{k-1}$.

As usual in regularity proofs, we throw away all edges from~$\cT$
\begin{itemize}
	\item which do not belong to $\cK_{k-2}(\cP^{(1)})$: at most $\mu n^{k-2}$, due to property~\ref{equitable-it:fewsparce} of $(\mu,\delta)$-equitable partitions,

	\item which belong to a polyad~$\hat{P}_K^{(k-3)}$ of some $K\in \cK_{k-2}(\cP^{(1)})$ with $d\big(\cT|\hat{P}_K^{(k-3)}\big)<d_{k-2}$: at most $d_{k-2}n^{k-2}$, since each such set belongs to only one polyad, or

	\item that are supported by a polyad~$\hat{P}_K^{(k-3)}$ of some $K\in \cK_{k-2}(\cP^{(1)})$ such that~$\cT$ is not $(\delta_{k-2}, d_K)$-regular w.r.t.\ $\hat{P}_K^{(k-3)}$: at most $\delta_{k-2} n^{k-2}$, according to property~\ref{reg-it:fewirregular} from Lemma~\ref{lemma:regularity}.
\end{itemize}

Let $\cT'$ be the $(k-2)$-uniform hypergraph obtained after this cleaning process.
Since each edge is contained in at most~$n$ cliques of size $k-1$, the hierarchy~$\mu, \delta_{k-2}, d_{k-2}\ll \rho'$ yields
\[
	|\cK_{k-1}(\cT')|
	\geq
	|\cK_{k-1}(\cT)| - (\mu + d_{k-2}+\delta_{k-2})n^{k-1}
	\geq
	|\cK_{k-1}(\cT)| - \rho'n^{k-1}\,.
\]
Given $K\in \cK_{k-1}(\cT')$ let $\cT'_K=\cT'\cap\cK_{k-2}(\hat{P}^{(k-3)}_K)$ and let ${\cS}_K=(\hat{P}^{(1)}_{K}, \dots, \hat{P}^{(k-3)}_K, \cT'_K)$ be the~$(k-2,k-1)$-complex with~$\boldsymbol{\delta}= (\delta,\dots,\delta,\delta_{k-2})\in (0,1]^{k-2}$ and $\boldsymbol{d}=(1/t_1,\dots,1/t_{k-3}, d_{k-2})$ as in Lemma~\ref{lemma:prereachable}, where the top layer is $(\delta_{k-2},d_\Lambda)$-regular with~$d_\Lambda\geq d_{k-2}$ on every~$(k-2)$-subset~$\Lambda$ of the vertex classes of~$K$.
Therefore, we can apply Lemma~\ref{lemma:prereachable} to~$P$ and~${\cS}_{K}$ and find at least $\zeta_0 |\cK_{k-1}({\cS}_K^{(k-2)})|$ tuples $\seq u \in \cK_{k-1}({\seq\cS}_K^{(k-2)})$, with $u_i\in V_i$ for every~$i\in [k-1]$, that are end points of at least $\zeta_0n^{k-1}$ paths starting from~$P$ on~$2k-2$ vertices.
Consequently, each such~$\seq u$ belongs to the set of reachable tuples $\seq \cR(\seq v, \l+k-1, \zeta')$ with $\zeta'=\zeta_0\xi/2=\zeta\beta^{\l}$: combining these paths with the walks from~$\seq v$ in the definition of~$P$ yields at least~$\zeta_0\xi n^{\l+k-1}$ walks from~$\seq v$ to~$\seq u$ with~$\l+k-1$ inner vertices, and all but~$O(n^{\l+k-2})$ of them are paths.
Summing that over all complexes that contain an element from $\cK_{k-1}(\cT')$ we finally obtain that
\begin{align*}
	|\seq \cR(\seq v, \l+k-1, \zeta')\cap \cK_{k-1}(\cF)|
	 & \geq
	\sum_{K} \zeta_0 |\cK_{k-1}({\cS}_K^{(k-2)})|
	\geq
	\zeta_0 |\cK_{k-1}(\cT')| \\
	 & \geq \frac{\zeta_0|\cK_{k-1}(\cF)|}{ 2(k-1)^{k-1}}-\rho' n^{k-1}\,,
\end{align*}
where the sum runs over the distinct complexes~$\cS_K$ with~$K\in \cK_{k-1}(\cT')$.%
\qed

\section{Connecting Lemmata}
\label{section:connecting}

In this section we prove the Connecting Lemmata~\ref{lemma:connecting} and~\ref{lemma:CherryConnecting}.
Together with Theorem~\ref{thm:meta} they yield our main results, as we verify at the end of this section.

\subsection{Connecting Lemma for~\texorpdfstring{$\Qplus$}{Q+}-dense hypergraphs}
\begin{lemma}[Connecting Lemma for~$\Qplus$-dense hypergraphs]\label{lemma:connecting}
	Let~$k\geq 3$ be an integer and~$\eps, \beta >0$.
	There exist~$\rho, \alpha>0$ and~$n_0\in\NN$ such that every~$(\rho, 2^{1-k}+\eps, \Qplus)$-dense~$k$-uniform hypergraph~$H$ on~$n\geq n_0$ vertices is~$(\beta,\alpha, 4k-3)$-connectable. \end{lemma}

We need the following simple consequence of the AM-GM inequality.

\begin{fact}\label{fact:AMGM}
	Given~$\l \in \NN$ and~$\eps>0$ there is an $\eta>0$ such that if there are real numbers~$0<a_1,\dots, a_\l \leq 1$ satisfying $1/2^{\l} + \eps \leq \prod_{i=1}^\l a_i$ then
	\[
		\sum_{i=1}^\l a_i
		\geq \Big(\frac{1}{2} + \eta\Big)\l\,.
	\]
\end{fact}

\begin{proof}
	The AM-GM inequality entails
	\[
		\bigg(\sum_{i=1}^\l a_i \bigg)^\l
		\geq
		\l^\l \prod_{i\in [\l]} a_i
		\geq
		\l^\l \Big(\frac{1}{2^\l} + \eps \Big)
		\geq
		\l^\l \Big(\frac{1}{2} + \eta \Big)^\l\,,
	\]
	where~$\eta=\eta(\l,\eps)>0$ is chosen so small that~$(1/2+\eta)^\l\leq 1/2^\l+\eps$, and the claim follows by taking~$\l$-th roots.
\end{proof}

\begin{proof}[Proof of Lemma~\ref{lemma:connecting}]
	Given~$k\geq 3$, $\eps$, and~$\beta$ we choose auxiliary variables as follows.
	\begin{itemize}
		\item Pick~$\eta$ given by Fact~\ref{fact:AMGM} with~$\l=k-1$ and with~$\eps/4$ in place of~$\eps$,
		\item choose~$d'$ and~$\zeta$ by an application of Lemma~\ref{lemma:everywhere} with~$d=\frac{1}{2^{k-1}}$ and let~$\gamma \ll \frac{\eps d'}{(2k)^k}, \zeta$,
		\item choose~$\delta_{k-1}\leq 1/(8k^k)$ and a function~$\delta\colon\NN^{k-3}\to (0,1]$ by an application of the Counting Lemma (Lemma~\ref{lemma:CountingLemma}) with~$k-1$ instead of~$k$ and with~$\mu \ll d_{k-1}\ll \gamma$,
		\item apply the Regularity Lemma (Lemma~\ref{lemma:regularity}) with~$k-1$ instead of~$k$, with~$\mu$, $\delta_{k-1}$, and the function~$(t_1,\dots,t_{k-2})\mapsto\delta(t_2,\dots,t_{k-2})$, in the version with an initial partition into~$k$ classes and for two hypergraphs (see~\cite{hypregularity}*{Lemma~4.1}), to obtain~$T_0$, let~$\rho'\ll d'/T_0^{k^k}$ be the constant for Lemma~\ref{lemma:everywhere}, and
		\item finally choose~$\lambda \ll \xi \ll \eta\cdot \frac{1}{T_0^{k^k}}$.
	\end{itemize}
	Then, let $\alpha = \lambda \xi \gamma^2\zeta^2\beta^{k}/4$ and take~$\rho\ll \eps d'/T_0^{k^k}$ and~$1/n_0$ sufficiently small. In particular, Lemma~\ref{lemma:everywhere} applies with~$\rho'$ to~$(\rho,2^{1-k},\Qplus)$-dense hypergraphs on~$n\geq n_0$ vertices.

	Let~$H=(V,E)$ be as in the statement of the lemma, let~$\seq u,\seq v\in V^{k-1}$ be two~$\beta$-connectable tuples, and let~$\l\in\{0,\dots,k-1\}$.
	Let $V=V_1\cup\dots\cup V_k$ be an equipartition of~$V$ and let $Q_i= [k]\setminus \{i\}$.
	Define the~$k$-partite~$(k-1)$-uniform hypergraph $H_u=\bigcup_{j\in [k]}H_j(u)$ where
	\[
		H_k(u)
		=\left\{\{w_i\}_{i\in Q_k} \in V^{(k-1)} \colon (w_i)_{i\in Q_k} \in \seq \cR(\seq u, \l+k-1, \zeta\beta^{\l}) \text{ and } w_i \in V_i \text{ for every } i\in Q_k \right\}
	\]

	\noindent and for $j\in[k-1]$ we set $H_{j}(u)$ to be the tuples $\{w_i\}_{i\in Q_j} \in V^{(k-1)}$ such that

	\begin{enumerate}[label=\rmlabel]
		\item \label{it:Vi} $w_i\in V_i$ for every $i\in Q_j$ and
		\item \label{it:edge} there exist at least~$\gamma n$ vertices $w_j\in V_j$ with $\{w_i\}_{i\in Q_k} \in H_k(u)$ and $\{w_i\}_{i\in [k]}\in H$.
	\end{enumerate}

	We define~$H_k(v)$ similarly to~$H_k(u)$, but with the set of reachable tuples `reversed' and with simply~$k-1$ inner vertices instead of~$\l+k-1$:
	\[
		H_k(v)
		=\left\{\{w_i\}_{i\in Q_k} \in V^{(k-1)} \colon (w_{k-i})_{i\in Q_k} \in \seq \cR(\seq v, k-1, \zeta) \text{ and } w_i \in V_i \text{ for every } i\in Q_k \right\}\,.
	\]
	Define~$H_j(v)$ for every~$j\in [k-1]$ and~$H_v$ simply by replacing~$u$ with~$v$ in the definitions above.%
	\footnote{Note that~$w_{k-1}, w_{k-2},\dots, w_1$ is a reachable tuple, keeping in mind that~$w_i\in V_i$ for both~$H_u$ and~$H_v$.}

	\begin{clm}\label{clm:intersection}
		There exists~$j\in [k-1]$ such that~$|H_j(u)\cap H_j(v) | \geq \xi n^{k-1}$.
	\end{clm}

	\begin{proof}
		Apply the Regularity Lemma (Lemma~\ref{lemma:regularity}) with~$k-1$ instead of~$k$, with parameters~$\mu, \delta_{k-1}$, and function~$(t_1,\dots,t_{k-2})\mapsto\delta(t_2,\dots,t_{k-2})$, in the version with initial partition~$V_1\cup\dots\cup V_k$ and simultaneously for~$H_u$ and~$H_v$ (see~\cite{hypregularity}*{Lemma~4.1}), to obtain a family of partitions $\mathbfcal{P}=\mathbfcal{P}(k-2,\boldsymbol{t})$ with~$\cP^{(1)}$ refining~$V_1\cup\dots\cup V_k$ that satisfies the conclusion of Lemma~\ref{lemma:regularity} for both~$H_u$ and~$H_v$.
		Recall that for most of the tuples~$K\in \cK_{k-1}(\cP^{(1)})$ the hypergraphs~$H_u$ and~$H_v$ are~$\delta_{k-1}$-regular (with their respective relative densities) w.r.t.\ the polyad~$\hat{P}^{(k-2)}_K\in \hat{\cP}^{(k-2)}$.
		Thus, if~$K$ is chosen uniformly at random among the~$k$-sets with one vertex in each~$V_i$, then, as~$\delta_{k-1}\leq 1/(8k^{k})$, with probability at least~$3/4$ for every subset~$K'\subseteq K$ of size~$k-1$ both~$H_u$ and~$H_v$ are~$\delta_{k-1}$-regular w.r.t.\ the polyad~$\hat{P}^{(k-2)}_{K'}\in \hat{\cP}^{(k-2)}$.
		Fix such a tuple~$K\in \cK_k(\cP^{(1)})$ and for every~$j\in [k]$, let~$K_j = K\setminus V_{j}$ and let
		$P_j = \hat{P}^{(k-2)}_{K_j}$.
		Moreover, from now on, we only consider
		\begin{equation}\label{eq:ignoreoutofcomplex}
			H_u,H_v\subseteq \cK_{k-1}(\hat P_K^{(k-2)})\,.
		\end{equation}

		Observe that Lemma~\ref{lemma:everywhere} implies~$d(H_k(u)|P_k), d(H_k(v)|P_k) \geq d'/2>d_{k-1}$.
		Moreover, certainly~$\cK_{k-1}(P_j)$ is~$\delta_{k-1}$-regular w.r.t.~$P_j$ (and with relative density~$1$) for every~$j\in[k-1]$.
		Thus, we may apply Lemma~\ref{lemma:CountingLemma} to the~$(k-1)$-uniform hypergraph~$H_k(u)\cup \bigcup_{j\in [k-1]} \cK_{k-1}(P_j)$ and obtain
		\begin{align*}
			\bigg|\cK_k\bigg(H_k(u)\cup \bigcup_{j\in [k-1]} \cK_{k-1}(P_j)\bigg)\bigg|
			 & =
			|\cK_k(H_k(u), P_1,\dots, P_{k-1})| \\
			 & \geq (1-\mu)\, d(H_k(u)|P_k) \cdot \prod_{j=1}^{k-2} \Big(\frac{1}{t_j}\Big)^{\binom{k}{j}}n^{k}\,,
		\end{align*}
		where the~$t_1,\dots, t_{k-2}$ are given by the application of the Regularity Lemma above.
		Now, note that~$\{H_k(u), P_1, \dots, P_{k-1}\}$ is a~$\Qplus$-family, so, applying the~$\Qplus$-density condition, we obtain
		\begin{align}\label{eq:lowerbound}
			e(H_k(u), P_1, \dots, P_{k-1})
			 & \geq
			\Big(\frac{1}{2^{k-1}} + \eps \Big)|\cK_{k}(H_k(u),P_1, \dots, P_{k-1})| - \rho n^k \nonumber \\
			 & \geq
			\Big(\frac{1}{2^{k-1}} +\frac{\eps}{2}\Big)
			d(H_k(u)|P_k)
			\prod_{j=1}^{k-2} \Big(\frac{1}{t_j}\Big)^{\binom{k}{j}}n^{k}\,,
		\end{align}
		where we use~$\mu \ll \eps$ and~$\rho\ll \eps d'/T_0^{k^k}$.

		For an upper bound, let~$e_{\mathrm{bad}}(u)$ be the number of edges counted in~\eqref{eq:lowerbound} with a~$Q_j$-face outside~$H_j(u)$ for some~$j\in[k-1]$.
		By~\ref{it:edge}, and disregarding the restriction~\eqref{eq:ignoreoutofcomplex}, fewer than~$(k-1)\gamma n^k$ edges of~$H$ with one vertex in each~$V_i$ and~$Q_k$-face in~$H_k(u)$ have a~$Q_j$-face outside~$H_j(u)$ for some~$j\in[k-1]$, so by averaging we may assume that~$K$ was chosen with~$e_{\mathrm{bad}}(u), e_{\mathrm{bad}}(v)\leq 8k^{k+1}\gamma\,|\cK_k(\hat P_K^{(k-2)})|$.
		Recall~$d(H_k(u)|P_k)\geq d'/2>d_{k-1}$.
		If~$d(H_j(u)|P_j)\leq d_{k-1}$ for some~$j\in[k-1]$, we first add to~$H_j(u)$ a random subset of~$\cK_{k-1}(P_j)$ that contains every element independently with probability~$2d_{k-1}$, and a.a.s.\ the new~$H_j(u)$ is still~$\delta_{k-1}$-regular w.r.t.~$P_j$, with relative density in~$(d_{k-1},4d_{k-1})$ (we shall see that this case does not occur).
		Thus, another application of Lemma~\ref{lemma:CountingLemma}, now for the hypergraph~$H_u$, and recalling~\eqref{eq:ignoreoutofcomplex} yields
		\begin{align}\label{eq:upperbound}
			e(H_k(u), P_1, \dots, P_{k-1})
			 & \leq
			|\cK_{k}(H_1(u), \dots, H_{k}(u))| + e_{\mathrm{bad}}(u) \nonumber \\
			 & \leq
			\prod_{j=1}^{k-2} \Big(\frac{1}{t_j}\Big)^{\binom{k}{j}} \cdot
			(1+\mu)\prod_{j=1}^{k} d(H_j(u)|P_j) n^k + e_{\mathrm{bad}}(u)
			\,.
		\end{align}

		Putting~\eqref{eq:lowerbound} and~\eqref{eq:upperbound} together, we divide both by~$d(H_k(u)|P_k)\prod_{j=1}^{k-2}(1/t_j)^{\binom{k}{j}}$ and use~$d(H_k(u)|P_k)\geq d'/2$, the bound
		\[
			|\cK_k(\hat P_K^{(k-2)})|
			\leq
			(1+\mu)\prod_{j=1}^{k-2} \Big(\frac{1}{t_j}\Big)^{\binom{k}{j}}n^k
		\]
		given by Lemma~\ref{lemma:CountingLemma}, $\mu\ll\eps$, and~$\gamma\ll\eps d'/(2k)^k$ to get
		\begin{align}\label{eq:concluding-rem1}
			\Big(\frac{1}{2^{k-1}} +\frac{\eps}{2}\Big)n^{k}
			\leq
			\prod_{j=1}^{k-1} d(H_j(u)|P_j) n^k + \frac{\eps}{4} n^k\,.
		\end{align}
		Since all factors are at most~$1$, this yields~$d(H_j(u)|P_j)>2^{1-k}>4d_{k-1}$ for every~$j\in[k-1]$, so no elements were added to the hypergraphs~$H_j(u)$ above (and likewise for~$v$).
		Therefore, reasoning analogously for~$H_j(v)$ and~$H_v$, and applying Fact~\ref{fact:AMGM} we deduce
		\begin{align}\label{eq:concluding-rem2}
			(1 + 2\eta)(k-1)
			\leq
			\sum_{j=1}^{k-1} \big(d(H_j(u)|P_j) + d(H_j(v)|P_j)\big)\,.
		\end{align}
		In particular, this yields a~$j_{\star}\in [k-1]$ such that~$d(H_{j_\star}(u)|P_{j_\star}) + d(H_{j_\star}(v)|P_{j_\star}) > 1 + \eta$.
		Hence
		\[
			|H_{j_\star}(u)\cap H_{j_\star}(v)|
			\geq
			\eta |\cK_{k-1}(P_{j_\star})|
			\geq
			\frac{\eta}{2}\prod_{j=1}^{k-2} \Big(\frac{1}{t_j}\Big)^{\binom{k-1}{j}} n^{k-1}
			\geq \xi n^{k-1}\,,
		\]
		where we used Lemma~\ref{lemma:CountingLemma} again.
		This proves the claim with~$j=j_\star$.%
	\end{proof}

	Let~$j$ be given by Claim~\ref{clm:intersection}.
	The next claim follows from a standard supersaturation argument.
	\begin{clm}\label{clm:manypaths}
		There are at least~$\lambda\xi\gamma^2 n^{2k-1}/4$ paths on~$2k-1$ vertices between~$H_k(u)$ and~$H_k(v)$.
	\end{clm}
	\begin{proof}
		Given a $(k-1)$-tuple~$w=\{w_i\}_{i\in Q_j} \in H_{j}(u)\cap H_{j}(v)$, observe that~\ref{it:edge} yields at least~$\gamma^2 n^2/2$ pairs of distinct vertices~$w_{j}(u), w_{j}(v)\in V_{j}$ for which
		\begin{align}\label{eq:inclusions}
			\begin{aligned}
				w \cup \{w_{j}(u)\}
				 & \in H,
				\\
				w \cup \{w_{j}(v)\}
				 & \in H, \text{ and }
			\end{aligned}
			 &
			 &
			\begin{aligned}
				(w\setminus \{w_k\})\cup \{w_{j}(u)\}
				 & \in H_k(u),
				\\
				(w\setminus \{w_k\})\cup \{w_{j}(v)\}
				 & \in H_k(v)\,.
			\end{aligned}
		\end{align}
		Now, given distinct vertices~$w_j(u), w_j(v) \in V_j$ and a vertex~$w_k\in V_k$, let~$G_{u,v,k}=G(w_j(u), w_j(v), w_k)$ be the set of~$(k-2)$-tuples~$w' = \{w_i'\}_{i\in Q_j\setminus \{k\}}$ such that $w=w'\cup \{w_k\}$ satisfies~\eqref{eq:inclusions}, and we suppress the arguments where they are clear from the context.
		Since~$|H_j(u)\cap H_j(v)|\geq \xi n^{k-1}$ there are at least~$\xi \gamma^2 n^3/4$ triples~$w_j(u), w_j(v), w_k$ for which~$|G_{u,v,k}|\geq \xi \gamma^2 n^{k-2}/4$.
		Thus, due to a result by Erd\H os~\cite{Er64}, such a~$G_{u,v,k}$ contains at least~$\lambda n^{2k-4}$ copies of~$K_{2,\dots, 2}^{(k-2)}$.
		Now, let~$\{w_i',w_i''\}_{i\in Q_j\setminus \{k\}}$ be the vertices of such a copy of~$K_{2,\dots, 2}^{(k-2)}$ with~$w_i',w_i''\in V_i$ and, for brevity, write~$x_i'=w_i'$ and~$x_i''=w_i''$ for~$i\in Q_j\setminus\{k\}$ as well as~$x_j'=w_j(u)$ and~$x_j''=w_j(v)$.
		We claim that
		\begin{equation}\label{eq:connectingpath}
			x_1', \dots, x_{k-1}', w_k, x_1'', \dots, x_{k-1}''
		\end{equation}
		forms a path between~$H_k(u)$ and~$H_k(v)$.
		Indeed, for~$m\in[k]$ the~$m$-th sequential set of~$k$ vertices of~\eqref{eq:connectingpath} is
		\[
			F_m
			= \{x_i'\}_{i=m}^{k-1}
			\cup \{w_k\}
			\cup \{x_i''\}_{i=1}^{m-1}\,,
		\]
		which contains exactly one vertex of~$V_i$ for every~$i\in[k]$ and exactly one of~$w_j(u)$ and~$w_j(v)$, the former if~$m\leq j$ and the latter otherwise.
		Deleting that vertex from~$F_m$ leaves~$w_k$ together with a transversal~$(k-2)$-tuple of the copy of~$K_{2,\dots,2}^{(k-2)}$, which hence belongs to~$G_{u,v,k}$.
		Consequently, the two conditions on the left of~\eqref{eq:inclusions} give~$F_m\in H$ for every~$m\in[k]$.
		Moreover, applying the two conditions on the right of~\eqref{eq:inclusions} to~$w'$ and to~$w''$ shows that the first~$k-1$ vertices of~\eqref{eq:connectingpath} form a tuple of~$H_k(u)$ and that the last~$k-1$ vertices form a tuple of~$H_k(v)$.

		In other words, there are at least $\xi \gamma^2 n^3/4$ triples~$w_j(u), w_j(v), w_k$ for which~$G_{u,v,k}$ contains at least~$\lambda n^{2k-4}$ copies of~$K_{2,\dots,2}^{(k-2)}$.
		As we saw that each of them yields a path between~$H_k(u)$ and~$H_k(v)$, we obtain at least
		\[
			\frac{\xi \gamma^2}{4} n^3 \cdot \lambda n^{2k-4}
			= \frac{\xi \gamma^2 \lambda}{4} n^{2k-1}
		\]
		such paths, as desired.
	\end{proof}

	To conclude, recall that the tuples in~$H_k(u)$ belong to $\seq \cR(\seq u, \l+k-1, \zeta\beta^{\l})$ and that the reverse of a tuple in~$H_k(v)$ belongs to $\seq \cR(\seq v, k-1, \zeta)$.
	This means that Claim~\ref{clm:manypaths} yields at least~$\zeta^2\beta^{\l} \xi \gamma^2 \lambda n^{4k-3+\l}/4$ walks between~$\seq u$ and~$\seq v$ with~$4k-3+\l$ inner vertices.
	At most~$O(n^{4k-4+\l})$ of them have two equal inner vertices or an inner vertex in~$\seq u$ or~$\seq v$, so, since~$\beta^{\l}\geq\beta^{k-1}>\beta^{k}$ (note that~$\beta<1$, as~$\seq u$ is~$\beta$-connectable), at least~$\alpha n^{4k-3+\l}$ of them are paths, as desired.
\end{proof}

\subsection{Connecting Lemma for~\texorpdfstring{$\protect\cherry$}{cherry}-dense hypergraphs}

Recall that~$\cherry= \{[k-1], [2,k]\}$.
Every $(\rho, d,\cherry)$-dense hypergraph is~$(\rho, d,\cQ)$-dense for every~$\cQ\preceq\cherry$.
This excludes~$\Qplus$ if~$k\geq 4$ (a~$(k-2)$-set containing~$1$ and~$k$ lies in no member of~$\cherry$), but the proof of Lemma~\ref{lemma:prereachable} uses only families~$\cQ\preceq\{[k-1]\}\cup[2,k]^{(k-2)}\preceq\cherry$. Consequently, Lemmata~\ref{lemma:prereachable} and~\ref{lemma:everywhere} hold, with the same constants, for~$(\rho,d,\cherry)$-dense hypergraphs as well.

\begin{lemma}[Connecting Lemma for~$\cherry$-dense hypergraphs]\label{lemma:CherryConnecting}
	Let~$k\geq 3$ and~$d, \beta >0$.
	There exist~$\rho, \alpha>0$ and~$n_0\in\NN$ such that every~$(\rho, d, \cherry)$-dense~$k$-uniform hypergraph~$H$ on~$n\geq n_0$ vertices is $(\beta, \alpha, 3k-2)$-connectable.
\end{lemma}

\begin{proof}
	Let~$k\geq 3$ and $d,\beta>0$.
	Apply Lemma~\ref{lemma:everywhere} to first obtain auxiliary constants~$d'\leq d$ (decreasing~$d'$ if necessary) and~$\zeta$ and then, after taking~$\rho'\ll d', \zeta$, also~$\rho>0$, which we may assume to satisfy~$\rho\leq d'^4/64$.
	Let~$\alpha \leq d'^4\zeta^2\beta^{k}/64$ and take~$n_0$ to be sufficiently large.

	Let~$H$ be as in the statement of the lemma, let~$\seq u,\seq v\in V^{k-1}$ be two~$\beta$-connectable tuples, and let~$\l\in\{0,\dots,k-1\}$.
	By the observation above, Lemma~\ref{lemma:everywhere} applies to~$H$ and implies that~$\seq \cR(\seq u, \l+k-1,\zeta\beta^{\l})$ is~$(\rho', d', [k-1]^{(k-2)})$-dense, and~$|\seq \cR(\seq u, \l+k-1,\zeta\beta^{\l})| \geq {d'}n^{k-1}/2$.
	Let
	\begin{multline*}
		\seq G = \{(x_1,\dots, x_{k-2})\in V^{k-2} \colon \text{ there are at least~$d'n/4$ vertices~$x\in V$} \\
		\text{with }
		(x, x_{k-2}, \dots, x_{1})\in \seq \cR(\seq u, \l+k-1,\zeta\beta^{\l})\}\,.
	\end{multline*}
	That is to say, $\seq G$ is the set of~$(k-2)$-tuples whose reverse can be extended by a first vertex into a tuple of~$\seq \cR(\seq u, \l+k-1,\zeta\beta^{\l})$ in at least~$d'n/4$ different ways.
	By a double-counting argument it is easy to see that~$|\seq G|\geq d'n^{k-2}/4$.
	Then, Lemma~\ref{lemma:everywhere} entails
	\[
		|\seq \cR(\seq v, k-1,\zeta)\cap \cK_{k-1}(V,\seq G)|
		\geq
		d' |\cK_{k-1}(V,\seq G)| -\rho'n^{k-1}
		\geq \frac{d'^2}{8} n^{k-1}\,,
	\]
	where~$\cK_{k-1}(V,\seq G)$ is the set of~$(k-1)$-tuples whose last~$(k-2)$ elements form a tuple in~$\seq G$ and whose first element is an arbitrary vertex.

	Let~$\seq R_2\subseteq V^{k-1}$ be the set of tuples whose reverse belongs to~$\seq \cR(\seq v, k-1,\zeta)\cap \cK_{k-1}(V,\seq G)$.
	That is,~$\seq R_2= \{(x_1, \dots, x_{k-1})\in V^{k-1}\colon (x_{k-1}, \dots, x_1)\in \seq \cR(\seq v, k-1,\zeta)\cap \cK_{k-1}(V,\seq G)\}$.
	Observe that the first~$(k-2)$ elements of any tuple in~$\seq R_2$, read in reverse order, form a tuple in~$\seq G$.
	This implies, by definition of~$\seq G$, that
	\[
		|\cK_{k}(\seq \cR(\seq u, \l+k-1, \zeta\beta^{\l}), \seq R_2)|
		\geq \frac{d'}{4}n \cdot |\seq R_2|
		\geq \frac{d'^3}{32} n^k\,,
	\]
	where~$\cK_{k}(\seq \cR(\seq u, \l+k-1, \zeta\beta^{\l}), \seq R_2)$ is the set of~$k$-tuples whose first~$(k-1)$ elements form a tuple from~$\seq \cR(\seq u, \l +k-1, \zeta\beta^{\l})$ and whose last~$(k-1)$ elements form a tuple from~$\seq R_2$.
	The~$\cherry$-density condition yields
	\[
		|E(\seq \cR(\seq u, \l +k-1, \zeta\beta^{\l}), \seq R_2)|
		\geq
		d'|\cK_{k}(\seq \cR(\seq u, \l +k-1, \zeta\beta^{\l}), \seq R_2)| -\rho n^{k}
		\geq
		\frac{d'^4}{64}n^k\,.
	\]
	By construction each edge~$e\in E(\seq \cR(\seq u, \l +k-1, \zeta\beta^{\l}), \seq R_2)$ gives rise to walks between~$\seq u$ and~$\seq v$ with~$3k+\l-2$ inner vertices.
	Moreover, the first~$k-1$ vertices of~$e$ can be joined to~$\seq u$ in at least~$\zeta\beta^{\l}n^{\l+k-1}$ ways and its last~$k-1$ vertices to~$\seq v$ in at least~$\zeta n^{k-1}$ ways.
	That yields at least
	\[
		\frac{d'^4\zeta^2\beta^{\l}}{64}n^{3k+\l-2}
	\]
	such walks.
	At most~$O(n^{3k+\l-3})$ of them have two equal inner vertices or an inner vertex in~$\seq u$ or~$\seq v$, so, since~$\beta^{\l}\geq\beta^{k-1}>\beta^{k}$ (note that~$\beta<1$), at least~$\alpha n^{3k+\l-2}$ of them are paths, as desired.
\end{proof}

\begin{proof}[Proof of Theorems~\ref{thm:main} and~\ref{thm:main2}]
	Let~$\eps>0$ be given and let~$\beta>0$ be provided by Theorem~\ref{thm:meta} applied with~$d=2^{1-k}$, $\eps$, and~$r=4k-3$.
	Lemma~\ref{lemma:connecting} yields~$\rho_2,\alpha>0$ such that every sufficiently large~$(\rho_2,2^{1-k}+\eps,\Qplus)$-dense hypergraph~$H$ is~$(\beta,\alpha,4k-3)$-connectable, and Theorem~\ref{thm:meta} applied with this~$\alpha$ yields~$\rho_1>0$.
	Let~$\rho=\min\{\rho_1,\rho_2\}$.
	Since~$\edgedot\preceq\Qplus$, every sufficiently large~$(\rho,2^{1-k}+\eps,\Qplus)$-dense~$H$ is~$(\beta,\alpha,4k-3)$-connectable and~$(\rho_1,2^{1-k},\edgedot)$-dense. Moreover,~$\delta_1(H)\geq\eps n^{k-1}\geq\eps\binom{n}{k-1}$, so Theorem~\ref{thm:meta} applies and yields a tight Hamilton cycle.
	The proof of Theorem~\ref{thm:main2} is identical, with~$d$ in place of both~$2^{1-k}$ and~$2^{1-k}+\eps$ and with~$3k-2$ in place of~$4k-3$, using Lemma~\ref{lemma:CherryConnecting} instead and the fact that every~$(\rho,d,\cherry)$-dense hypergraph is~$(\rho,d,\edgedot)$-dense, since~$\edgedot\preceq\cherry$.
\end{proof}

\section{Absorption Method}
\label{section:absorption}
In this section we prove Theorem~\ref{thm:meta} via the Absorption Method.
The proof is very similar to the~$3$-uniform case~\cite{3uniformpaper}, with a different choice of constants and a divisibility issue that we relocated to the Connecting Lemmata in this paper.
We include the proof in this paper for completeness and, more importantly, because Theorem~\ref{thm:meta} can be applied to a wider range of problems of tight Hamiltonicity in uniformly dense hypergraphs.
To find paths with~$\beta$-connectable ends, we shall pass to the subhypergraph~$H_\beta$ given by the following lemma.
\begin{lemma}\label{cleaning}
	For every $\beta>0$ and every~$n$-vertex~$k$-uniform hypergraph~$H$ there exists a hypergraph $H_\beta\subseteq H$ on the same vertex set with $e(H)-e(H_\beta)\leq \beta n^k$ such that the codegree in~$H_\beta$ of every $(k-1)$-tuple is either~$0$ or at least $\beta n$.\qed
\end{lemma}

The proof is standard and follows by iteratively removing edges containing $(k-1)$-tuples with codegree less than $\beta n$.
We omit further details.
Note that if~$H$ is $(\rho,d, \cQ)$-dense for some $\cQ\subseteq \powerset([k])$, then~$H_\beta$ is $(\rho+k!\,\beta, d, \cQ)$-dense.

If~$H$ is $(\rho,d,\edgedot)$-dense and~$\beta\leq d/(2k)$, then the hypergraph~$H_\beta$ obtained by this procedure satisfies the much stronger bound~$e(H)-e(H_\beta)\leq\rho n^k/k!$, and hence it is $(2\rho,d,\edgedot)$-dense.
Indeed, let~$\cT\subseteq V^{k-1}$ be the set of all orderings of those~$(k-1)$-sets that triggered a removal.
Each of these sets triggered the removal of fewer than~$\beta n$ edges, and so~$e(H)-e(H_\beta)\leq|\cT|\beta n/(k-1)!$.
Moreover, these sets have codegree~$0$ in~$H_\beta$, i.e.\ every edge of~$H$ containing one of them was removed.
Since every removed edge contains at most~$k$ of these sets, we arrive at
\[
	e_H(\cT,V)
	\leq k!\,\big(e(H)-e(H_\beta)\big)
	\leq k\,|\cT|\,\beta n
	\leq\frac{d}{2}|\cT|n\,.
\]
On the other hand, the~$\edgedot$-density of~$H$ yields~$e_H(\cT,V)\geq d|\cT|n-\rho n^k$. Consequently we have~$|\cT|\leq 2\rho n^{k-1}/d$ and
\[
	e(H)-e(H_\beta)
	\leq\frac{|\cT|\,\beta n}{(k-1)!}
	\leq\frac{2\beta\rho n^k}{d\,(k-1)!}
	\leq\frac{\rho n^k}{k!}\,.
\]

\subsection{Almost covering}

The first ingredient for the Absorption Method is to find a bounded collection of connectable paths covering almost all vertices. Later, we will connect these paths into a cycle, and therefore build an almost spanning tight cycle. The almost covering follows from the weakest uniform density given by the singletons $\cQ=[k]^{(1)}$, which guarantees that every linear-sized subset of a $(\rho,d,[k]^{(1)})$-dense hypergraph, with $\rho\ll d$, contains $\Omega(n^{k})$ edges and therefore a long path.
\begin{lemma}[Almost Covering Lemma]\label{lemma:almost}
	Let~$k\geq 3$, let~$d, \gamma \in (0,1]$, and let~$0<\rho\leq d\gamma^k/8$.
	For every~$(\rho, d, [k]^{(1)})$-dense~$k$-uniform hypergraph~$H$ on~$n$ vertices and every~$U\subseteq V(H)$ there exists a collection of at most~$4k/(d\gamma)$ disjoint tight paths in~$H[U]$ that cover all but at most~$\gamma n$ vertices of~$U$.
	In particular, if~$H$ is a~$\beta$-connecting spanning subhypergraph of a hypergraph~$H'$, then these paths are~$\beta$-connectable in~$H'$.
\end{lemma}

\begin{proof}
	Set~$\lambda=d\gamma/(4k)$. We show that every set~$X\subseteq V(H)$ with at least~$\gamma n$ vertices contains a tight path on at least~$\lambda n$ vertices. The~$(\rho, d, [k]^{(1)})$-density of~$H$ implies that in such a set~$X$, we have
	\[
		e(X)
		\geq \frac{d|X|^k-\rho n^k}{k!}
		\geq \frac{7d|X|^k}{8\,k!}\,,
	\]

	\noindent where we discounted the~$k!$ orderings of each edge and used~$\rho n^k\leq d\gamma^kn^k/8\leq d|X|^k/8$. In~$H[X]$ we remove, iteratively, every edge that contains an (unordered) set of $k-1$ vertices with codegree smaller than~$\lambda n$. Each such set is a $(k-1)$-subset of~$X$, it triggers a removal at most once, and each removal deletes fewer than~$\lambda n$ edges. In this way, we remove at most
	\[
		\binom{|X|}{k-1}\lambda n
		\leq \frac{\lambda n\,|X|^{k-1}}{(k-1)!}
		\leq \frac{d|X|^k}{4\,k!}
	\]
	edges, where we used~$\lambda n\leq d|X|/(4k)$. Hence the remaining hypergraph~$H_X\subseteq H[X]$ is not empty, and every~$(k-1)$-subset of an edge of~$H_X$ has codegree at least~$\lambda n$ in~$H_X$.
	Starting with an arbitrary edge of~$H_X$, we greedily extend a tight path in~$H_X$ until it has at least~$\lambda n$ vertices. This is possible, since as long as the path has fewer than~$\lambda n$ vertices, its last~$k-1$ vertices have at least~$\lambda n$ neighbours in~$H_X$, and one of them does not lie on the path.
	Applying this repeatedly to the set of vertices of~$U$ not covered so far, until fewer than~$\gamma n$ of them remain, yields at most~$1/\lambda=4k/(d\gamma)$ disjoint tight paths in~$H[U]$ with the desired property.
	Finally, if~$H$ is a~$\beta$-connecting spanning subhypergraph of~$H'$, then~$H$ contains all edges of these paths, and so their end tuples have positive codegree in~$H$. Hence, these paths are~$\beta$-connectable in~$H'$.
\end{proof}

\subsection{Absorbers}
\label{subs:abs}

We dedicate this subsection to the construction of \textit{absorbers}, which are small structures that we will build into a tight path called the \textit{absorbing path}.
This path will be able to absorb any sufficiently small linear-sized set of vertices into a new path with the same ends.
As in~\cite{5/9} and in~\cite{3uniformpaper}, the absorbers we consider here have two parts. Moreover, we use an idea
of Polcyn and Reiher~\cite{PR}, which reduces the abundant existence of absorbers
to a degenerate Tur\'an problem
at the price of only being able to absorb exactly~$k$ vertices at a time.

Consider the complete~$k$-partite hypergraph~$\Kthree$ with parts~$\{x_i,y_i,z_i\}$, $i\in[k]$. Note that this hypergraph contains the tight paths
\begin{equation}
	\label{path}
	x_1 x_2\cdots x_k y_1 y_2\cdots y_k z_1 z_2\cdots z_k\,,
\end{equation}
and
\begin{equation}
	\label{path'}
	x_1 x_2\cdots x_k z_1 z_2\cdots z_k\,.
\end{equation}

In every copy of~$\Kthree$, we can remove the~$k$ vertices~$y_1,y_2,\dots,y_k$ from~\eqref{path} to obtain the tight path~\eqref{path'} with the same ends. Moreover, many copies of~$\Kthree$ can be found in our setting since it is~$k$-partite and since we only work in dense hypergraphs. Therefore, it is a good candidate for an absorbing structure. However, not every~$k$-tuple is necessarily contained in a~$\Kthree$, which is the reason why we need to absorb vertices in two stages.

Suppose we want to absorb some arbitrary vertices~$v_1,v_2,\dots, v_k$. The idea is to exchange~$v_i$ with the vertex~$y_i$ of a copy of~$\Kthree$.
For this we also need, for each~$i\in[k]$, a $(k-1)$-uniform tight path~$P_i$ on $2k-2$ vertices whose edges lie in both links~$N_H(v_i)$ and~$N_H(y_i)$ (see Definition~\ref{defabs}), where these~$k$ paths and the copy of~$\Kthree$ are pairwise vertex-disjoint.
Together they form a structure that can absorb the vertices~$v_1,v_2,\dots,v_k$.
Indeed, for~$P_i=(p_1,\dots,p_{2k-2})$, inserting~$v_i$ or~$y_i$ between~$p_{k-1}$ and~$p_k$ yields~$k$-uniform tight paths~$P(v_i)=p_1\cdots p_{k-1}\,v_i\,p_k\cdots p_{2k-2}$ and~$P(y_i)$, respectively, with the same ends.

If we choose to absorb~$v_1,v_2,\dots,v_k$, we will consider the tight paths~$P(v_1),\allowbreak P(v_2),\allowbreak\dots,\allowbreak P(v_k)$ and the tight path of~$\Kthree$ as in~\eqref{path}.
On the other hand, if we choose not to absorb them, then we consider the tight paths~$P(y_1),\allowbreak P(y_2),\allowbreak\dots,\allowbreak P(y_k)$ and the tight path of~$\Kthree$ as in~\eqref{path'}.
We will also show that for each~$k$-tuple of vertices we can find many of these configurations, so that we can choose a small number of them that can still absorb every~$k$-tuple.
This chosen structure will be connected into a single tight path.
Observe that this absorbing path can only absorb sets of vertices with size divisible by~$k$, which is an issue that will be addressed by our Connecting Lemmata.

\begin{dfn}
	\label{defabs}
	Let~$H=(V,E)$ be a~$k$-uniform hypergraph and let~$(v_i)_{i\in[k]}\in V^{k}$. For~$v\in V$ let~$N_H(v)=\{f\in V^{(k-1)}\colon f\cup\{v\}\in E\}$ denote the link of~$v$. We say
	\begin{equation}\label{eq:absdef}
		A=(K,P_1,P_2,\dots,P_k)\,,
	\end{equation}
	with~$K\in V^{3k}$ and~$P_i\in V^{2k-2}$,
	is an \emph{absorber for~$(v_1,v_2,\dots,v_k)$} if
	\begin{enumerate}[label=\rmlabel]
		\item $K=(x_1,\dots,x_k,y_1,\dots,y_k,z_1,\dots,z_k)$ and~$H$ contains the copy of~$\Kthree$ with parts~$\{x_i,y_i,z_i\}$, $i\in[k]$,
		\item any~$k-1$ consecutive vertices of~$P_i$ form an edge of~$N_H(v_i)\cap N_H(y_i)$ for every $i\in [k]$, and
		\item the~$2k^2+k$ vertices of~$A$ are distinct and none of them lies in~$\{v_1,\dots,v_k\}$.
	\end{enumerate}

\end{dfn}
Formally, an absorber is defined as the $(k+1)$-tuple in~\eqref{eq:absdef}.
However, it will also be convenient to view an absorber as the set of its~$2k^2+k$ vertices, i.e.\ of the entries of~$K,P_1,\dots,P_k$.
Now we state the main result of this subsection.
\begin{lemma}
	\label{abs}
	Let~$k\geq 3$. For all~$d$, $\eps \in (0,1]$ there exist~$\rho$, $\xi>0$ such that for
	sufficiently large~$n$ the following holds. Every~$(\rho,d, \edgedot)$-dense~$k$-uniform hypergraph~$H=(V,E)$ on~$n$ vertices
	with~$\delta_1(H)\geq \eps n^{k-1}$ has at least $\xi n^{2k^2+k}$ absorbers for each $\seq v \in V^{k}$.
\end{lemma}

\begin{proof}
	We use the following hierarchy
	\[
		0< \frac{1}{n}\ll \rho\ll \xi \ll \xi_1,\xi_2\ll d,\eps
		\leq 1\,.
	\]
	Let~$H=(V,E)$ be a~$(\rho, d, \edgedot)$-dense~$k$-uniform hypergraph on~$n$ vertices, and consider $\seq v=(v_i)_{i\in[k]}\in V^{k}$. Note that $\seq N_H(v_i)=\{\seq u \in V^{k-1}\colon u\in N_H(v_i)\}$ is a set of ordered $(k-1)$-tuples satisfying $|\seq N_H(v_i)|\geq \eps (k-1)! n^{k-1}$. Let $X_i\subseteq V$ be the set of vertices~$w$ for which there are fewer than $d\eps(k-1)!\,n^{k-1}/2$ tuples $\seq u\in \seq N_H(v_i)$ such that $\{w\}\cup u \in E(H)$. Using the~$\edgedot$-density, we infer that
	\[
		d(k-1)!\eps|X_i|n^{k-1} -\rho n^{k}
		\leq e(\seq N_H(v_i),X_i)
		\leq \frac{d(k-1)!\eps}{2}|X_i|n^{k-1}\,,
	\]
	\noindent which implies that
	\[
		|X_i|
		\leq \frac{2\rho}{d\eps(k-1)!}n
		\leq \sqrt{\rho}n\,.
	\]

	Moreover, the $(\rho, d, \edgedot)$-density of~$H$ implies that the edge density of~$H$ is at least $d-\rho\geq d/2$, and since the extremal number of any fixed~$k$-partite hypergraph
	is~$o(n^k)$, we have~$\Kthree\subseteq H$ for sufficiently large~$n$. In fact, the supersaturation phenomenon implies that there are actually at least
	$\xi_1n^{3k}$ such ordered copies. Consequently, for sufficiently large~$n$
	there are at least
	\[
		\xi_1n^{3k}-3k\cdot k\sqrt{\rho}n\cdot n^{3k-1}
		\geq \frac{\xi_1}{2}n^{3k}
	\]
	copies of~$\Kthree$ in~$H$ that contain no vertex from $\bigcup_{i\in[k]}X_i$. Let $\cL=\cL_{\seq v}\subseteq V^{3k}$
	be the set of these~$\Kthree$ in~$H$. Fix~$K=(x_1,\dots,x_k,y_1,\dots,y_k,z_1,\dots,z_k)\in \cL$.
	Since none of the vertices of~$K$ is in~$\bigcup_{i\in[k]}X_i$, we have $|N_H(v_i)\cap N_H(y_i)|\geq d\eps n^{k-1}/k$ for every $i\in[k]$, where we discounted the orderings.
	In particular, supersaturation implies that there are at least~$\xi_2 n^{2k-2}$ $(k-1)$-uniform tight paths on $2k-2$ vertices with edges from $N_H(v_i)\cap N_H(y_i)$.
	Consequently, there exist at least
	\[
		|\cL|\cdot \left(\xi_2 n^{2k-2}\right)^k
		\geq
		\frac{\xi_1\xi_2^k}{2}n^{2k^2+k}
		\geq 2\xi n^{2k^2+k}
	\]
	$(k+1)$-tuples $A=(K,P_1,P_2,\dots, P_k)$ such that~$K\in\cL$ and~$P_i$ is a~$(k-1)$-uniform tight path in~$N_H(v_i)\cap N_H(y_i)$ for~$i\in[k]$. Such an~$A$ may only
	fail to be an absorber for~$\seq v$ if it contains some vertex from~$\seq v$ itself or if
	its $2k^2+k$ vertices are not distinct. However, since there are at most $O(n^{2k^2+k-1})$ such
	`degenerate'~$A$'s, the lemma follows for sufficiently large~$n$.
\end{proof}

\subsection{Proof of Theorem~\ref{thm:meta}}

Now we are ready to put all the pieces together into a proof of Theorem~\ref{thm:meta}. Before that, we will briefly sketch it.
We start by choosing a set of $\Omega(n)$ vertex-disjoint absorbers~$\cB$ such that each $\seq v \in V^{k}$ has at least $\Omega(n)$ absorbers for~$\seq v$ in~$\cB$. This collection can be obtained by taking a random subset of the set of all absorbers for all tuples and then greedily deleting absorbers that are not disjoint from the others. We then build a~$\beta$-connectable tight path~$A$, containing the absorbers from~$\cB$. This path is then capable of absorbing any small linear-sized set of vertices into a new path with the same ends.
Next we take a small but linear-sized random set~$R$ outside~$V(A)$, which we call the \textit{reservoir}.
We will use this set to connect paths found by Lemma~\ref{lemma:almost} so that these connections do not intersect the paths. Then we find a set of paths that cover almost all vertices outside $R\cup V(A)$ using Lemma~\ref{lemma:almost}. We connect all these paths, together with~$A$, into a cycle that covers almost all vertices, and the leftover vertices are then absorbed by~$A$, thus creating a tight Hamilton cycle.

\begin{proof}[Proof of Theorem~\ref{thm:meta}]

	Given~$d,\eps>0$ and~$r\in\NN$, let~$\rho_0,\xi>0$ be provided by Lemma~\ref{abs} applied with~$d$ and with~$\eps/(2(k-1)!)$ in place of~$\eps$, and set~$\beta=d/(2k)$.
	For a given~$\alpha>0$ we choose~$\gamma$ and~$\rho\leq\rho_0$ according to the hierarchy
	\[
		0
		<\rho\ll \gamma\ll \alpha,\xi,d,1/r
	\]
	and we pick~$n$ to be sufficiently large compared with all other constants.
	Let~$H$ be a~$(\rho, d, \edgedot)$-dense~$(\beta, \alpha,r)$-connectable~$k$-uniform hypergraph on~$n$ vertices with $\delta_1(H)\geq \eps \binom{n}{k-1}$.

	\subsubsection*{Finding absorbers for all tuples}
	Let~$H_\beta\subseteq H$ be the hypergraph obtained from~$H$ by the iterative removal procedure described after Lemma~\ref{cleaning}. We recall that the codegree of every $(k-1)$-tuple is either~$0$ or at least $\beta n$ in~$H_\beta$.
	Moreover, since~$\beta=d/(2k)$, the discussion following Lemma~\ref{cleaning} shows that~$e(H)-e(H_\beta)\leq\rho n^k/k!$ and that~$H_\beta$ is $(2\rho,d,\edgedot)$-dense.

	For~$\seq v\in V^{k}$, let~$\mathcal{A}_{\seq v}$ be the set of those absorbers for~$\seq v$ in~$H$ all of whose edges not touching~$\seq v$ belong to~$H_\beta$. Notice that at most $(2k^2+k)^k\rho n^{2k^2+k}\leq \xi n^{2k^2+k}/2$ absorbers may have an edge that does not touch~$\seq v$ and that belongs to $H\setminus H_\beta$.
	It follows from
	Lemma~\ref{abs}, applied with~$\eps/(2(k-1)!)$ in place of~$\eps$ (note that~$\binom{n}{k-1}\geq n^{k-1}/(2(k-1)!)$), that
	\[
		|\mathcal{A}_{\seq v}|
		\geq 	\dfrac{\xi}{2}n^{2k^2+k}\,.
	\]

	Let $\cA=\bigcup_{\seq v}\cA_{\seq v}$ be the union over all $\seq v\in V^{k}$ and
	consider a random collection of absorbers~$\mathcal{C}\subseteq \mathcal{A}$ in which each element of~$\mathcal{A}$ is present independently with probability
	\[
		p
		=\dfrac{\gamma ^{4/3}n}{2|\mathcal{A}|}\,.
	\]
	Note that~$\xi n^{2k^2+k}/2\leq|\mathcal{A}_{\seq v}|\leq|\mathcal{A}|\leq n^{2k^2+k}$ for every~$\seq v\in V^{k}$, so in particular~$p\leq 1$.
	Since~$\EE[|\mathcal{C}|] = p|\mathcal{A}| = \gamma^{4/3}n/2$, Markov's inequality ensures that
	\begin{equation}
		\label{abs1}
		\PP\big(|\mathcal{C}|\geq \gamma^{4/3}n\big) \leq \dfrac{1}{2}\,.
	\end{equation}
	Moreover, for every~$\seq v\in V^{k}$ we have
	\[
		\EE[|\mathcal{C}\cap \mathcal{A}_{\seq v}|]
		=p|\mathcal{A}_{\seq v}|
		\geq
		\frac{\gamma ^{4/3}n}{2|\cA|}\cdot\frac{\xi n^{2k^2+k}}{2}
		\geq
		\dfrac{\gamma^{4/3} \xi n}{4}
		\geq
		5\gamma^{2} n\,.
	\]
	Chernoff's inequality combined with the union bound over all tuples yields
	\begin{equation}
		\label{abs2}
		\PP\big( \exists \seq v\in V^{k}\colon |\mathcal{C}\cap \mathcal{A}_{\seq v}|< 4 \gamma ^2n \big)
		\leq
		o(1)\,.
	\end{equation}
	Letting~$Z$ be the number of pairs of distinct absorbers in~$\cC$ that share a vertex, we note that
	\[
		\EE Z
		\leq
		p^2 \cdot(2k^2+k)^2 \cdot n^{2(2k^2+k)-1}
		=
		\frac{\gamma^{8/3}}{|\mathcal{A}|^2} \cdot O(n^{2(2k^2+k)+1})
		\leq
		\dfrac{\gamma^{8/3}}{\xi^2} \cdot O(n)
		\leq
		\dfrac{\gamma^2n}{4}\,,
	\]
	and by Markov's inequality, we have
	\begin{equation}
		\label{abs3}
		\PP(Z\geq \gamma^2n) \leq \dfrac{1}{4}\,.
	\end{equation}

	Consequently, with positive probability none of the bad events
	from~\eqref{abs1}, \eqref{abs2}, and~\eqref{abs3} happen. In particular, there exists a realisation of~$\mathcal{C}$ such that
	\[
		|\cC|< \gamma^{4/3}n\,,\qquad
		|\cC\cap \cA_{\seq v}|\geq 4 \gamma ^2n\ \text{for every $\seq v\in V^{k}$,}\qqand
		Z< \gamma^2n\,.
	\]
	For every pair of absorbers counted by~$Z$ we remove one of the involved absorbers in an arbitrary way and obtain a subset $\cB\subseteq \cC$ of pairwise vertex-disjoint absorbers satisfying
	\[
		|\cB|\leq |\cC|< \gamma^{4/3}n\qqand
		|\cB\cap \cA_{\seq v}| > |\cC\cap \cA_{\seq v}| - \gamma^2n \geq 3 \gamma ^2n\ \text{for every $\seq v\in V^{k}$}\,.
	\]

	\subsubsection*{Building an absorbing path}
	Recall that each absorber is a tuple~$(K,P_1,P_2,\dots, P_k)$, where we see~$K$ as a tight path on $3k$ vertices as in~\eqref{path} and~$P_i$ as a $(2k-2)$-tuple. Note that we can also see an absorber as a tight path on $2k$ vertices as in~\eqref{path'} and~$k$ tight paths~$P(y_1),\dots,P(y_k)$ on $2k-1$ vertices. The ends of these paths are~$\beta$-connectable, since every absorber in~$\cB$ lies in~$\cA_{\seq v}$ for some~$\seq v$ and no edge of these paths contains an entry of~$\seq v$, so that all edges of these paths belong to~$H_\beta$. So we have in total $t=(k+1)|\cB|$ tight paths coming from absorbers from~$\cB$ that we wish to connect into a single path. Let $Q_1,Q_2,\dots, Q_t$ be an arbitrary enumeration of such paths. Suppose that we are able to connect $Q_1,\dots, Q_i$ into a single path~$Q$ using $r(i-1)$ extra vertices. Since~$Q_i$ and~$Q_{i+1}$ have~$\beta$-connectable ends, we have by assumption at least $\alpha n^r$ paths connecting those ends in~$H$.
	By discounting any such paths that intersect~$Q$ or any~$Q_j$, we find at least
	\[
		\alpha n^r - r\,(2k+r)\,t\,n^{r-1}
		\geq \alpha n^r - r(2k+r)(k+1)\gamma^{4/3}n^r
		\geq \frac{\alpha n^r}{2}
	\]

	\noindent good paths, where we used~$t<(k+1)\gamma^{4/3}n$ and~$\gamma\ll\alpha,1/r$. We choose an arbitrary one to connect~$Q_i$ to~$Q_{i+1}$. We end up with a~$\beta$-connectable tight path~$A$ with $|V(A)|\leq (2k^2+k+(k+1)r)\gamma^{4/3}n\leq \gamma n$, and we claim that for any set $U\subseteq V\smallsetminus V(A)$, with $|U|\leq 3\gamma^2 n$ and with $|U|$ divisible by~$k$, there exists a tight path in~$H$ with vertex set~$U\cup V(A)$ and with the same ends as~$A$. Indeed, divide~$U$ into $|U|/k$ $k$-tuples. For each such tuple, there are at least $3\gamma ^2 n$ absorbers in~$\cB$ that were built into~$A$. Since $|U|/k \leq 3 \gamma^2 n$, we can assign disjoint absorbers in a greedy manner. For each such tuple $v_1,\dots,v_k$ we replace the paths $P(y_1),\dots, P(y_k)$ by $P(v_1),\dots, P(v_k)$, respectively, as explained in \ssign\ref{subs:abs} and allocate the vertices $y_1,\dots, y_k$ to~$K$ as in~\eqref{path}.

	\subsubsection*{Finding a reservoir}
	We consider a random set~$R\subseteq V\smallsetminus V(A)$, in which each vertex of~$V\smallsetminus V(A)$ is present independently with probability~$\gamma^2$.
	Consider two~$\beta$-connectable tuples $\seq u, \seq w \in V^{k-1}$. Since~$H$ is $(\beta,\alpha,r)$-connectable, for each $\l\in\{0,\dots,k-1\}$ there are at least~$\alpha n^{r+\l}$ paths with~$r+\l$ inner vertices that connect~$\seq u$ and~$\seq w$, and at most~$(r+\l)|V(A)|n^{r+\l-1}\leq(r+k)\gamma n^{r+\l}\leq\alpha n^{r+\l}/2$ of them have an inner vertex in~$V(A)$. Let~$Y=Y(\l, \seq u, \seq w)$ count the number of such paths whose inner vertices are contained in~$R$. We point out that~$Y$ is a function determined by at most~$n$ independent random variables, each of which can influence the value of~$Y$ by at most~$(r+\l)n^{r+\l-1}$. Since~$\EE Y\geq \gamma^{2(r+\l)}\alpha n^{r+\l}/2$, a standard application of Azuma's inequality (see~\cite{randomgraphs}*{Section~2.4}) implies that
	\begin{equation}
		\label{conecR}
		\PP\left(Y \leq \dfrac{\gamma^{2(r+\l)}}{4} \cdot \alpha n^{r+\l} \right)
		= \exp(-\Omega(n))
		< \dfrac{1}{2}\cdot\dfrac{1}{kn^{2(k-1)}}\,,
	\end{equation}

	\noindent for any fixed~$\l$,~$\seq u$, and~$\seq w$. Moreover, by Markov's inequality we have that
	\begin{equation}
		\label{sizeR}
		\PP\big( |R| \geq 2\gamma^2 n \big) \leq \dfrac{1}{2}\,.
	\end{equation}

	Therefore, there exists a realisation of~$R$, which from now on will take over the name~$R$, that is not in the event considered in~\eqref{sizeR} and not in any of the events considered in~\eqref{conecR}
	(all pairs of~$(k-1)$-tuples and values of~$\l$).

	\subsubsection*{Finishing the proof}
	Let~$V'=V\smallsetminus (V(A)\cup R)$. Since~$H_\beta$ is $(2\rho,d,\edgedot)$-dense, it is in particular $(2\rho,d,[k]^{(1)})$-dense, and~$2\rho\leq d\gamma^{2k}/8$. Therefore, Lemma~\ref{lemma:almost}, applied to~$H_\beta$ with~$\gamma^2$ in place of~$\gamma$ and with~$U=V'$, yields a collection of at most~$4k/(d\gamma^2)$ disjoint tight paths in~$H_\beta[V']$ that cover all but at most~$\gamma^2n$ vertices of~$V'$. Since~$H_\beta$ is a~$\beta$-connecting spanning subhypergraph of~$H$, these paths are~$\beta$-connectable in~$H$.

	Let~$W_1,\dots,W_s$ be an arbitrary enumeration of the paths from the almost covering, so that~$s\leq 4k/(d\gamma^2)$, and set~$W_{s+1}$ to be the absorbing path.
	We connect~$W_1,\dots,W_{s+1}$ cyclically, using only inner vertices from~$R$, and we choose the lengths of the connections in such a way that the number of leftover vertices is divisible by~$k$.
	For that, let~$\l,\l'\in \{0,\dots,k-1\}$ be such that~$r+\l'\equiv 0 \mod k$ and
	\begin{equation}\label{eq:div}
		r+\l \equiv \big|V\setminus (R\cup \textstyle\bigcup_{i\in [s+1]}V(W_i))\big| + |R| \mod k\,.
	\end{equation}
	We first connect~$W_{s+1}$ and~$W_1$ by a path with exactly~$r+\l$ inner vertices, and then, for~$i=1,\dots,s$, we connect~$W_i$ and~$W_{i+1}$ by a path with~$r+\l'$ inner vertices.
	Since the ends of the paths~$(W_i)_{i\in [s+1]}$ are~$\beta$-connectable, the choice of the reservoir~$R$ guarantees~$\Omega(n^{r+\l})$ and~$\Omega(n^{r+\l'})$ such paths, respectively, all of whose inner vertices are in~$R$.
	Moreover, in each step the previous connections used at most~$(r+k)s\leq 4k(r+k)/(d\gamma^2)$ vertices from~$R$.
	The number of paths with~$r+\l'$ inner vertices that use any of these vertices is $O(n^{r+\l'-1})=o(n^{r+\l'})$, and therefore we can always find one that is disjoint from all the previous connections, as long as~$n$ is sufficiently large.

	Let~$C$ be the resulting cycle.
	As~$C$ includes all the tight paths in the almost covering, the number of vertices not covered by~$C$ is at most
	\[
		|V\smallsetminus V(C) |
		\leq |R| + \gamma^2 n
		\leq 3 \gamma^2 n\,.
	\]
	Moreover, since the number of inner vertices used by connections between~$W_i$ and~$W_{i+1}$ for~$i\in [s]$ is divisible by~$k$ and due to~\eqref{eq:div}, we have that~$|V\smallsetminus V(C)|$ is divisible by~$k$.
	Consequently, the absorbing path~$A$, which is part of~$C$, can absorb all vertices of~$V\smallsetminus V(C)$ into a new path with the same ends, and this turns~$C$ into a tight Hamilton cycle.
\end{proof}

\section{Extremal problems for cycles of fixed length}\label{sec:ConcludingRemarks}

Motivated by a problem suggested by Erd\H os and S\'os~\cite{ErdosSos}, finding the maximum possible density of an~$F$-free hypergraph under different kinds of uniform density conditions has been intensively studied in recent years (see, e.g., the survey~\cite{Christiansurvey} and~\cite{BCL22}*{Section~2.2}).
The following is the central parameter of this line of research.

\begin{dfn}
	Given a finite family~$\mathcal F$ of~$k$-uniform hypergraphs (\emph{$k$-graphs} for short) and a family~$\cQ\subseteq \powerset([k])$ we define the \textit{$\cQ$-Turán density of~$\mathcal F$} as
	\begin{multline*}
		\pi_{\cQ}(\mathcal F) = \sup \{d\in [0,1]\colon \text{ for every~$\rho>0$ and~$n\in \NN$ there exists a~$(\rho,d,\cQ)$-dense} \\
		\text{$k$-graph~$H$ with $F\not\subseteq H$ for every~$F\in\mathcal F$ and~$|V(H)|\geq n$}\}\,.
	\end{multline*}
\end{dfn}

A direct application of Lemma~\ref{lemma:CherryConnecting} yields the following theorem for the~$\cherry$-Tur\'an density of the~$k$-uniform tight cycle~$C_{\l}^{(k)}$ on~$\l$ vertices, where we write~$\pi_{\cQ}(F_1,\dots,F_m)$ for~$\pi_{\cQ}(\{F_1,\dots,F_m\})$.
Indeed, given~$d>0$ and~$\l\geq 4k-3$, let~$\beta\ll d$, and let~$H$ be a sufficiently large~$(\rho,d,\cherry)$-dense~$k$-uniform hypergraph, where~$\rho$ and~$\alpha$ are given by Lemma~\ref{lemma:CherryConnecting} applied with~$d$ and~$\beta$.
Since~$\beta\ll d$, the hypergraph~$H_\beta$ given by Lemma~\ref{cleaning} has edges, and one greedily finds in it a~$\beta$-connectable tight path~$P$ on~$\l-3k+2\geq k-1$ vertices.
One of the at least~$\alpha n^{3k-2}$ paths with~$3k-2$ inner vertices between the ends of~$P$ avoids~$V(P)$ and closes~$P$ into a copy of~$C_{\l}^{(k)}$.

\begin{thm}\label{thm:turan1}
	For every~$k\geq 3$ and every~$\l\geq 4k-3$ we have
	$\picherry\big(C_{\l}^{(k)}\big)=0$.
	\qed
\end{thm}

Furthermore, we may adapt the proof of Lemma~\ref{lemma:connecting} to study the~$\Qplus$-Tur\'an density of long tight cycles whose length is not divisible by~$k$.
More precisely, it can be modified to obtain the following variation, which connects two out of any~$k$ given~$\beta$-connectable tuples.
Note that, unlike for the~$\seq u, \seq v$-paths in Definition~\ref{dfn:connectable}, the entries of~$\seq v$ appear at the end in their given order, and that we only obtain tight walks, which may repeat vertices.

\begin{lemma}\label{lemma:connecting-Turan}
	Let~$k\geq 3$ and~$\eps, \beta>0$, and let~$r=3k^2-2k+1$.
	There exist~$\rho, \alpha>0$ and~$n_0\in \NN$ such that for every~$(\rho, 1/k^{k-1} + \eps, \Qplus)$-dense~$k$-uniform hypergraph~$H$ on~$n\geq n_0$ vertices and every set~$T\subseteq V(H)^{k-1}$ of~$k$ tuples that are~$\beta$-connectable in~$H$ there are distinct~$\seq u, \seq v\in T$ and at least~$\alpha n^{3k+3}$ sequences~$x_1,\dots,x_r$ of vertices, each with at most~$3k+3$ distinct entries that are not entries of~$\seq u$ or~$\seq v$, such that any~$k$ consecutive vertices of the sequence formed by the entries of~$\seq u$, then~$x_1,\dots,x_r$, then the entries of~$\seq v$ in their given order form an edge of~$H$.
\end{lemma}

\begin{proof}[Sketch of proof]
	The proof is very similar to the proof of Lemma~\ref{lemma:connecting}, and we only highlight the main differences.
	Given~$k$, $\eps$, and~$\beta$ we choose the auxiliary constants as in that proof, with~$1/k^{k-1}$ in place of~$2^{1-k}$ and with the following changes.
	We use Fact~\ref{fact:AMGM} with~$1/k$ in place of~$1/2$, which holds with the same proof, and we apply the Regularity Lemma simultaneously to~$k$ hypergraphs instead of two, so we take~$\delta_{k-1}\leq 1/(4k^{k+1})$ and~$\gamma\ll \eps d'/(2k)^{k+2},\zeta$.
	Moreover, we set~$\alpha=\xi\gamma^2\zeta^2\beta^4$, and the constant~$\lambda$ is not needed.
	Let~$H=(V,E)$ be a~$(\rho, 1/k^{k-1}+\eps,\Qplus)$-dense~$k$-uniform hypergraph on~$n$ vertices, where~$n$ is sufficiently large, and let~$T\subseteq V^{k-1}$ be a set of~$k$ tuples that are~$\beta$-connectable in~$H$.
	As before, we start with an equipartition~$V=V_1\cup\dots\cup V_k$ and let~$Q_i= [k]\setminus \{i\}$.
	For every~$\seq u\in T$ we define the~$k$-partite~$(k-1)$-uniform hypergraph~$H_{\seq u}=\bigcup_{j\in [k]}H_j(\seq u)$ exactly as~$H_u$ in the proof of Lemma~\ref{lemma:connecting}, where the reachable tuples have~$k+1$ inner vertices.
	That is,~$H_k(\seq u)$ consists of the sets~$\{w_i\}_{i\in Q_k}$ with~$(w_i)_{i\in Q_k}\in \seq \cR(\seq u, k+1, \zeta\beta^2)$ and~$w_i\in V_i$ for every~$i\in Q_k$, and for~$j\in [k-1]$ the hypergraph~$H_j(\seq u)$ consists of the sets~$\{w_i\}_{i\in Q_j}$ satisfying~\ref{it:Vi} and~\ref{it:edge}.
	Since we do not know in advance which two tuples of~$T$ will be connected, the reachable tuples are not reversed for any member of~$T$.

	We shall prove an analogue of Claim~\ref{clm:intersection}.
	That is, there exist distinct~$\seq u, \seq v\in T$ and~$j\in [k-1]$ such that
	\begin{align}\label{eq:claim}
		|H_j(\seq u) \cap H_j(\seq v)| \geq \xi n^{k-1}\,.
	\end{align}
	The proof follows with similar arguments as those above, including the application of the Regularity Lemma, now for all the hypergraphs~$H_{\seq u}$ with~$\seq u\in T$.
	Using the standard notation for the Regularity Lemma and defining~$e_{\mathrm{bad}}(\seq u)$ as in the proof of Claim~\ref{clm:intersection}, we can find a tuple~$K\in \cK_k(\cP^{(1)})$ with one vertex in each~$V_i$ such that for every~$\seq u\in T$ the hypergraph~$H_{\seq u}$ is regular with respect to the polyad~$\hat P_{K'}^{(k-2)}$ for every set~$K'\in K^{(k-1)}$ and~$e_{\mathrm{bad}}(\seq u)\leq 4k^{k+2}\gamma\,|\cK_k(\hat P_K^{(k-2)})|$.
	For every~$j\in [k]$ let~$K_j = K\setminus V_j$ and let~$P_j = \hat P_{K_j}^{(k-2)}$ be the polyad coming from~$K_j$.
	Lemma~\ref{lemma:everywhere} implies~$d(H_k(\seq u)|P_k)\geq d'/2$, and with similar steps as in the proof of Lemma~\ref{lemma:connecting}, we deduce the following analogue of inequality~\eqref{eq:concluding-rem1} for every~$\seq u\in T$
	\begin{align*}
		\bigg(\frac{1}{k^{k-1}} + \frac{\eps}{2}\bigg)n^k \leq \prod_{j=1}^{k-1}d(H_j(\seq u) \vert P_j)n^k + \frac{\eps}{4}n^k\,.
	\end{align*}
	Therefore, Fact~\ref{fact:AMGM} with~$1/k$ in place of~$1/2$ yields
	\begin{align*}
		\bigg(\frac{1}{k} + \eta\bigg)(k-1)\leq \sum_{j=1}^{k-1} d(H_j(\seq u) \vert P_j)\,.
	\end{align*}
	Taking all hypergraphs~$H_{\seq u}$ for~$\seq u\in T$ we obtain the following inequality, analogous to~\eqref{eq:concluding-rem2}
	\begin{align*}
		(1 + k\eta)(k-1)
		\leq
		\sum_{j=1}^{k-1} \sum_{\seq u\in T}d(H_j(\seq u) \vert P_j)\,.
	\end{align*}
	Hence, there is~$j_\star\in [k-1]$ such that
	\begin{align*}
		(1 + k\eta)
		\leq
		\sum_{\seq u\in T}d(H_{j_\star}(\seq u) \vert P_{j_{\star}})\,.
	\end{align*}
	Writing~$N=|\cK_{k-1}(P_{j_\star})|$ and recalling that we only consider~$H_{\seq u}\subseteq \cK_{k-1}(\hat P_K^{(k-2)})$ (see~\eqref{eq:ignoreoutofcomplex}), we infer
	\[
		\sum_{\{\seq u,\seq v\}\in T^{(2)}}|H_{j_\star}(\seq u)\cap H_{j_\star}(\seq v)|
		\geq
		\sum_{\seq u\in T}|H_{j_\star}(\seq u)| - N
		\geq
		k\eta N\,.
	\]
	Consequently, there are distinct~$\seq u,\seq v\in T$ with~$|H_{j_\star}(\seq u)\cap H_{j_\star}(\seq v)|\geq 2\eta N/(k-1)$, and as at the end of the proof of Claim~\ref{clm:intersection} the Counting Lemma yields~\eqref{eq:claim} for~$j=j_\star$.

	It remains to turn~\eqref{eq:claim} into the desired walk.
	Consider some~$\{w_i\}_{i\in Q_j}\in H_j(\seq u)\cap H_j(\seq v)$.
	By~\ref{it:edge} and the definitions of~$H_k(\seq u)$ and~$H_k(\seq v)$ there are tight walks
	\[
		\seq u\,a_1\cdots a_{k+1}\,w_1^{\seq u}\cdots w_k^{\seq u}
		\qquad\text{and}\qquad
		\seq v\,b_1\cdots b_{k+1}\,w_1^{\seq v}\cdots w_k^{\seq v}
	\]
	with~$w_i^{\seq u}=w_i^{\seq v}=w_i$ for every~$i\in Q_j$.
	Since~$\{w_1^{\seq u},\dots,w_k^{\seq u}\}$ is an edge of~$H$, we may extend the first walk by~$w_1^{\seq u}\cdots w_{j-1}^{\seq u}$, going around this edge, and similarly the second walk by~$w_1^{\seq v}\cdots w_{j-1}^{\seq v}$.
	We denote the resulting tight walks by~$z_1\cdots z_m$ and~$y_1\cdots y_m$, where~$m=3k+j-1$.
	Both end with the same~$(k-1)$-tuple~$(w_{j+1},\dots,w_k,w_1,\dots,w_{j-1})$, which avoids the index~$j$.
	For~$i\in [m-k+2]$ let~$\seq y_i=(y_i,\dots,y_{i+k-2})$ and note that for~$i\leq m-k+1$ any~$k$ consecutive vertices of the concatenation~$\seq y_{i+1}\seq y_i$ form the edge~$\{y_i,\dots,y_{i+k-1}\}$.
	Consequently,
	\[
		z_1\cdots z_m\,\seq y_{m-k+1}\,\seq y_{m-k}\cdots \seq y_1
	\]
	is a tight walk that starts with the entries of~$\seq u=(z_1,\dots,z_{k-1})$ and ends with the entries of~$\seq v=\seq y_1$ in their given order.
	In other words, after reaching the common~$(k-1)$-tuple~$\seq y_{m-k+2}$ we walk backwards along the second walk, keeping the orientation of its~$(k-1)$-tuples, at the cost of~$k-1$ vertices per step.
	This tight walk has~$m+(k-1)(m-k-1)=k(2k+j-1)+1$ inner vertices.
	Inserting~$k-1-j$ further rounds~$w_1^{\seq u}\cdots w_k^{\seq u}$ around this edge directly after~$w_k^{\seq u}$ adds~$k(k-1-j)$ inner vertices and yields a walk as desired with~$k(3k-2)+1=r$ inner vertices.
	The~$3k+3$ vertices~$a_1,\dots,a_{k+1}$, $b_1,\dots,b_{k+1}$, $w_j^{\seq u}$, $w_j^{\seq v}$, and~$w_i$ for~$i\in Q_j$ appear among its inner vertices at positions depending only on~$j$, and all its other inner vertices are entries of~$\seq v$.
	By~\eqref{eq:claim}, \ref{it:edge}, and the definitions of~$H_k(\seq u)$ and~$H_k(\seq v)$ there are at least~$\xi n^{k-1}\cdot(\gamma n)^2\cdot(\zeta\beta^2n^{k+1})^2=\alpha n^{3k+3}$ choices for these vertices, and distinct choices yield distinct walks.
\end{proof}

The following theorem is a direct application of Lemma~\ref{lemma:connecting-Turan}.

\begin{thm}\label{thm:turan2}
	For every~$k\geq 3$ and every~$s\geq k(4k+1)$ we have
	\[
		\pi_{\Qplus}\big(C_{ks + 1}^{(k)},\dots,C_{k(s+1)-1 }^{(k)}\big)
		= \frac{1}{k^{k-1}}\,.
	\]
	Moreover, if~$k$ is prime, then the~$\Qplus$-Tur\'an density of a single cycle is given by
	\[
		\pi_{\Qplus}\big(C_{ks+a}^{(k)}\big)
		= \frac{1}{k^{k-1}}
	\]
	for every~$s\geq k(4k+1)$ and every~$a\in [k-1]$.
\end{thm}

\begin{proof}[Sketch of proof]
	For the lower bound we consider the following construction.
	Take a map
	\[
		\phi\colon E(K_n^{(k-1)})
		\to V\cup\{\star \}\,,
	\]
	where~$V=V(K_n^{(k-1)})$ and~$\star\notin V$ is a special symbol.
	Define a~$k$-graph~$H_n^{\phi}$ with vertex set~$V$ whose edges are all~$e\in V^{(k)}$ for which there is a vertex~$v_e\in e$ with
	\[
		\phi(f) = \begin{cases}
			v_e \quad \text{ if }v_e\in f \\
			\star \quad \text{ otherwise}
		\end{cases}
	\]
	for every~$f\in e^{(k-1)}$.
	Note that~$v_e$ is unique, since for distinct~$v,v'\in e$ with this property we would have~$\phi(e\setminus\{v'\})=v$ and~$\phi(e\setminus\{v'\})=\star$.

	\begin{clm}
		If~$\l$ is not divisible by~$k$, then
		$C_\l^{(k)}\not\subseteq H_n^{\phi}$.
	\end{clm}
	\begin{proof}
		Suppose that~$H_n^{\phi}$ contains a copy of~$C_{\l}^{(k)}$, which we also denote by~$C_{\l}^{(k)}$.
		We shall first prove the following statement
		\begin{enumerate}[label=($\ast$)]
			\item\label{property:cycle} for every~$e, h\in C_{\l}^{(k)}$,
			      if~$v_{e}\in h$ then~$v_h= v_e$.
		\end{enumerate}
		Note that the edges of~$C_{\l}^{(k)}$ containing a fixed vertex~$v$ are~$k$ consecutive edges of the cycle, any two neighbouring ones sharing~$k-1$ vertices.
		For two of them, we call the number of steps between them along these~$k$ edges their \emph{distance at~$v$}.
		Suppose for a contradiction that we take~$e,h\in C_{\l}^{(k)}$ for which~\ref{property:cycle} fails and whose distance at~$v_e$ is minimum.
		That is,~$v_e\in h\cap e$ but~$v_h\neq v_e$.
		Let~$g$ be the neighbour of~$e$ on the way from~$e$ to~$h$ along the edges containing~$v_e$.
		Then~$v_e\in g$, $|e\cap g| = k-1$, and the distance of~$g$ and~$h$ at~$v_e$ is one less than that of~$e$ and~$h$.
		If~$v_{e}=v_{g}$ then~$g$ and~$h$ fail to satisfy~\ref{property:cycle} with smaller distance at~$v_g=v_e$, which contradicts the minimality of our choice.
		Hence we may assume~$v_e\neq v_g$.
		Since~$e$ is an edge of~$H_n^{\phi}$ and~$v_e\in e\cap g$, we have~$\phi(e\cap g)=v_e\neq\star$, and since~$g$ is an edge of~$H_n^{\phi}$ as well, this forces~$v_g\in e\cap g$.
		Hence
		\begin{align*}
			v_e
			=\phi(e\cap g)
			= v_{g}\,,
		\end{align*}
		which contradicts~$v_e\neq v_g$.

		Thus,~\ref{property:cycle} holds.
		In other words, if for a vertex~$v\in V$ there is an~$e\in C_{\l}^{(k)}$ with~$v_e=v$, then for every~$h\in C_{\l}^{(k)}$ with~$v\in h$ we have~$v_h=v$.
		Since~$C_{\l}^{(k)}$ is~$k$-regular, we have that for every~$v\in V$,
		\[
			\big|\big\{e\in C_{\l}^{(k)} \colon v_e = v\big\}\big|
			\equiv 0 \mod k\,.
		\]
		Therefore, since for every edge~$e$ there is exactly one vertex~$v_e$, we have
		\begin{align*}
			\l
			= \sum_{v\in V} \big|\big\{e\in C_{\l}^{(k)} \colon v_e = v\big\}\big|
			\equiv 0 \mod k\,,
		\end{align*}
		which contradicts the assumption that~$\l$ is not divisible by~$k$.
	\end{proof}

	Let~$\phi$ be defined randomly as follows.
	For every~$f\in V^{(k-1)}$ and~$v\in f$ we take~$\phi(f)=v$ with probability~$1/k$ and~$\phi(f)=\star$ also with probability~$1/k$.
	These choices are made independently for all~$f\in V^{(k-1)}$.
	For every~$\rho>0$ the hypergraph~$H_{n}^{\phi}$ is a.a.s.~$(\rho, 1/k^{k-1}, \Qplus)$-dense, and this can be shown as in the proof of Lemma~\ref{cor:Q^+}.
	Indeed, fix a~$\Qplus$-family~$\ccG$, let~$x\in\cK_k(\ccG)$ have distinct entries, and let~$e$ be its underlying set.
	The value of~$\phi$ on the set of the first~$k-1$ entries of~$x$ determines the only candidate for~$v_e$ (namely~$x_k$ if this value is~$\star$, and this value itself otherwise), and, as with the colour~$c$ in the proof of Lemma~\ref{cor:Q^+}, we treat the~$k$ possible values separately.
	Given this value,~$e$ is an edge if and only if~$\phi$ takes a prescribed value on each of the other~$k-1$ sets in~$e^{(k-1)}$, and each of these values is~$\star$ or the entry of~$x$ in a prescribed position.
	Since Fact~\ref{fact:disc} concerns colourings of sets, we fix a linear order of~$V$ and split~$V$ into~$M$ intervals of almost equal size, where~$1/M\ll\rho$.
	At most~$k^2n^k/M$ tuples have two entries in the same interval, and for all other tuples the intervals containing their entries determine the rank of each prescribed entry within its set.
	Restricting to one of the at most~$M^k$ choices of these intervals only adds conditions on single entries, which can be absorbed into~$\ccG$.
	So we can apply Fact~\ref{fact:disc} to~$(k-1)$-sets with~$p=1/k$ and~$\xi\ll 1/M$ for the random sets~$\{f\colon \phi(f)=\star\}$ and~$\{f\colon \phi(f)\text{ is the~$j$-th smallest element of~$f$}\}$ for~$j\in[k-1]$, and replace the indicator functions of the events that~$\phi$ takes the~$k-1$ prescribed values one by one by~$1/k$ as in the proof of Lemma~\ref{cor:Q^+}.

	Since~$H_n^{\phi}$ contains no tight cycle whose length is not divisible by~$k$, this yields the lower bound in Theorem~\ref{thm:turan2} for every~$s\in\NN$.

	For the upper bound we apply Lemma~\ref{lemma:connecting-Turan}.
	Given~$\eps>0$, let~$\beta\ll 1/k^{k-1}$, let~$\rho$, $\alpha$, and~$n_0$ be given by Lemma~\ref{lemma:connecting-Turan} applied with~$\eps$ and~$\beta$, and let~$H$ be a~$k$-uniform $(\rho, 1/k^{k-1} + \eps,\Qplus)$-dense hypergraph on~$n$ vertices, where~$n\geq n_0$ is sufficiently large.
	We omit some details and first look for closed tight walks instead of cycles.

	Let~$H_\beta\subseteq H$ be given by Lemma~\ref{cleaning}. Then~$e(H_\beta)\geq e(H)-\beta n^k=\Omega(n^k)$, and every ordering of a~$(k-1)$-subset of an edge of~$H_\beta$ is~$\beta$-connectable.
	A classical result by Erd\H os~\cite{Er64} implies that~$H_\beta$ contains a cycle~$C_{kt}^{(k)}$ with~$t=k+1$ and vertices~$v_1\cdots v_{kt}$.
	Let~$m_i = 1 + (i-1)(k+1)$ for~$i\in [k]$ and consider the set of~$\beta$-connectable tuples~$T = \{\seq u_i \colon \seq u_i = (v_{m_i},\dots, v_{m_i+(k-2)}) \text{ for }i\in [k]\}$.
	For all distinct~$p,q\in [k]$ we have~$m_p-m_q=(p-q)(k+1)$ and hence
	\begin{align}\label{eq:notzero}
		m_p - m_q
		\equiv p - q
		\not\equiv 0 \mod k\,.
	\end{align}
	Lemma~\ref{lemma:connecting-Turan} yields distinct~$p,q\in [k]$ and vertices~$x_1,\dots,x_r$ with~$r=3k^2-2k+1$ such that~$\seq u_p\,x_1\cdots x_r\,\seq u_q$ is a tight walk.
	Taking indices modulo~$kt$, we follow~$C_{kt}^{(k)}$ from~$\seq u_q$ to~$\seq u_p$ and return to~$\seq u_q$ along this walk, i.e.\ we take the closed tight walk
	\[
		\underbrace{v_{m_q}\cdots v_{m_q+(k-2)}}_{\seq u_q}
		\,v_{m_q+k-1}\cdots v_{m_p-1}\,
		\underbrace{v_{m_p}\cdots v_{m_p+(k-2)}}_{\seq u_p}
		\,x_1\cdots x_r\,.
	\]
	Let~$D\in [kt-1]$ satisfy~$D\equiv m_p-m_q \mod kt$.
	Since~$kt\equiv 0$ and~$r\equiv 1 \mod k$, the length of this walk, i.e.\ its number of vertices counted with multiplicity, satisfies
	\[
		L
		= D+k-1+r
		\overset{\eqref{eq:notzero}}{\equiv} p-q
		\not\equiv 0 \mod k\,.
	\]
	Moreover,~$L\leq kt+k+r-2=4k^2-1<k(4k+1)$.
	Going around one of its edges once more increases the length of a closed tight walk by~$k$, and traversing it~$c$ times multiplies its length by~$c$.
	Hence, for every~$s\geq k(4k+1)$ the hypergraph~$H$ contains a closed tight walk whose length lies in~$\{ks+1,\dots,k(s+1)-1\}$.
	If~$k$ is prime, then for every~$a\in [k-1]$ there is some~$c\in [k-1]$ with~$c(p-q)\equiv a \mod k$, and since~$cL<ks$, the hypergraph~$H$ even contains a closed tight walk of length~$ks+a$.

	It remains to pass from closed tight walks to tight cycles.
	By supersaturation,~$H_\beta$ contains~$\Omega(n^{kt})$ copies of~$C_{kt}^{(k)}$, and we may assume that Lemma~\ref{lemma:connecting-Turan} yields the same~$p$ and~$q$ for~$\Omega(n^{kt})$ of them.
	For each of these copies the lemma provides at least~$\alpha n^{3k+3}$ choices for~$x_1,\dots,x_r$.
	Since the closed tight walk above involves only~$D+k-1$ vertices of the cycle, each such walk arises from at most~$n^{kt-D-k+1}$ of these copies, and so we obtain~$\Omega(n^{D+4k+2})$ distinct such closed tight walks.
	By the pigeonhole principle,~$\Omega(n^{D+4k+2})$ of them share the same pattern of equalities among their vertices.
	Fix one of them and let~$F$ be the~$k$-graph formed by its edges.
	Owing to Lemma~\ref{lemma:connecting-Turan} we have~$|V(F)|\leq D+4k+2$, and each walk with this pattern yields a distinct copy of~$F$, so~$H$ contains~$\Omega(n^{|V(F)|})$ copies of~$F$.
	Applying~\cite{Er64} to the auxiliary~$|V(F)|$-partite~$|V(F)|$-uniform hypergraph formed by those copies that map every vertex~$x$ of~$F$ into the class~$U_x$ of a suitable partition~$V(H)=\bigcup_{x\in V(F)}U_x$, we obtain a blow-up of~$F$ in~$H$ with large vertex classes.
	The closed tight walks of the desired lengths obtained from this fixed walk as above use only edges of~$F$, and since a closed tight walk of length~$L'$ in~$F$ is a homomorphic image of~$C_{L'}^{(k)}$, this blow-up contains the desired tight cycle.
\end{proof}

\begin{rem}\label{rem:even}
	The assumption that~$k$ is prime cannot be dropped from the second part of Theorem~\ref{thm:turan2}, at least not for even~$k$.
	In fact, for every even~$k\geq 4$ and every odd~$\l\geq 5k-3$ we have
	\[
		\pi_{\Qplus}\big(C_{\l}^{(k)}\big)
		= 2^{1-k}
		> \frac{1}{k^{k-1}}\,,
	\]
	and~$ks+a$ is such an~$\l$ for every~$s\geq k(4k+1)$ and every odd~$a\in[k-1]$.
	The construction below is no counterexample to the first part of Theorem~\ref{thm:turan2}, since for even~$k$ the family considered there also contains cycles of even length, which this construction does not exclude.

	The upper bound~$\pi_{\Qplus}\big(C_{\l}^{(k)}\big)\leq 2^{1-k}$ holds for every~$k\geq 3$ and every~$\l\geq 5k-4$, and it follows from Lemma~\ref{lemma:connecting} in the same way as Theorem~\ref{thm:turan1} follows from Lemma~\ref{lemma:CherryConnecting}.
	Here one of the paths with~$4k-3$ inner vertices between the ends of a~$\beta$-connectable tight path~$P$ on~$\l-4k+3\geq k-1$ vertices avoids~$V(P)$ and closes~$P$ into a copy of~$C_{\l}^{(k)}$.

	For the lower bound, let~$V$ be an~$n$-element set with a linear order and let~$\sigma\colon V^{(k-1)}\to\{-1,1\}$ be a random map with~$\PP(\sigma(f)=1)=1/2$, independently for every~$f\in V^{(k-1)}$.
	Let~$H_n^{\sigma}$ be the~$k$-graph on~$V$ whose edges are the sets~$e=\{y_1,\dots,y_k\}$ with~$y_1<\dots<y_k$ for which~$(-1)^i\sigma(e\setminus\{y_i\})$ takes the same value~$c_e$ for every~$i\in[k]$.
	As for~$H_n^{\phi}$ in the proof of Theorem~\ref{thm:turan2}, one can show that for every~$\rho>0$ the hypergraph~$H_n^{\sigma}$ is a.a.s.~$(\rho,2^{1-k},\Qplus)$-dense.
	Indeed, for a~$\Qplus$-family~$\ccG$ and~$x\in\cK_k(\ccG)$ with distinct entries and underlying set~$e$, the value of~$\sigma$ on the set of the first~$k-1$ entries of~$x$ and the relative order of the entries of~$x$ determine the values that~$\sigma$ has to take on the other~$k-1$ sets in~$e^{(k-1)}$ for~$e$ to be an edge.
	We treat the two possible values of~$\sigma$ on the set of the first~$k-1$ entries separately, fix the relative order by means of intervals as before, apply Fact~\ref{fact:disc} to~$(k-1)$-sets with~$p=1/2$ for the random sets~$\{f\colon\sigma(f)=1\}$ and~$\{f\colon\sigma(f)=-1\}$, and replace the indicator functions of the events that~$\sigma$ takes the~$k-1$ prescribed values one by one by~$1/2$.

	It remains to show that~$H_n^{\sigma}$ contains no tight cycle of odd length if~$k$ is even.
	For a~$(k-1)$-tuple~$\seq w$ with distinct entries let~$\tau(\seq w)$ be the value of~$\sigma$ on its underlying set times the sign of the permutation that sorts~$\seq w$ increasingly.
	Let~$(w_1,\dots,w_k)$ be an ordering of an edge~$e$ of~$H_n^{\sigma}$, where~$w_1$ and~$w_k$ are the~$i$-th and~$j$-th smallest elements of~$e$, respectively, and let~$\theta$ be the sign of the permutation that sorts~$(w_1,\dots,w_k)$ increasingly.
	Since exactly~$k-j$ of~$w_1,\dots,w_{k-1}$ are larger than~$w_k$ and exactly~$i-1$ of~$w_2,\dots,w_k$ are smaller than~$w_1$, we have
	\[
		\tau(w_1,\dots,w_{k-1})
		= c_e(-1)^j\cdot\theta(-1)^{k-j}
		\qquad\text{and}\qquad
		\tau(w_2,\dots,w_k)
		= c_e(-1)^i\cdot\theta(-1)^{i-1}\,,
	\]
	and so~$\tau(w_2,\dots,w_k)=(-1)^{k-1}\tau(w_1,\dots,w_{k-1})$.
	Consequently, for every tight cycle~$v_1\cdots v_{\l}$ in~$H_n^{\sigma}$, applying this to~$(v_m,\dots,v_{m+k-1})$ for~$m\in[\l]$, with indices taken modulo~$\l$, yields~$\tau(v_1,\dots,v_{k-1})=(-1)^{(k-1)\l}\,\tau(v_1,\dots,v_{k-1})$, which forces~$\l$ to be even if~$k$ is even.
\end{rem}

After Theorems~\ref{thm:turan1} and~\ref{thm:turan2}, all the most commonly studied variations of the Tur\'an density are fully determined for sufficiently large~$3$-uniform tight cycles.
Interestingly, they are distinct for lengths that are not divisible by three.
More precisely, for every sufficiently large~$\l\in \NN$ not divisible by~$3$ we have the following values.
\par\vspace{0.5cm}

\begin{center}
	\begin{tabular}{|c|c|c|}
		\hline
		$\star$           & $\pi_{\star}\big(C_{\l}^{(3)}\big)$ & Reference                \\
		\hline
		$\ee$             & $0$                                 & Theorem~\ref{thm:turan1} \\
		\hline
		$\ev$             & $\frac19$                           & Theorem~\ref{thm:turan2} \\
		\hline
		$\vvv$            & $\frac{4}{27}$                      & \cite{unifcycles}        \\
		\hline
		codegree          & $\frac13$                           & \cite{DGHH26}            \\
		\hline
		classical         & $2\sqrt{3}-3$                       & \cite{turancycle}        \\
		\hline
		positive codegree & $\frac12$                           & \cites{Wu22,HLP25}       \\
		\hline
	\end{tabular}
\end{center}

The upper bound for the positive codegree follows from the corresponding result for~$C_5^{(3)}$ due to Wu~\cite{Wu22}, since for every~$\l\geq 8$ the cycle~$C_{\l}^{(3)}$ is contained in a blow-up of~$C_5^{(3)}$ and passing to blow-ups does not change the density~\cite{HLP25}.
For the lower bound, consider a partition~$V=A\dcup B$ into sets of (almost) equal size and the~$3$-graph of all triples with exactly one vertex in~$B$, in which every pair contained in an edge has codegree at least~$|V|/2-2$ and the length of every tight cycle is divisible by~$3$.


\begin{bibdiv}
	\begin{biblist}

		\bib{QR}{article}{
			author={Aigner-Horev, Elad},
			author={Conlon, David},
			author={H\`an, Hi\cfudot{e}p},
			author={Person, Yury},
			author={Schacht, Mathias},
			title={Quasirandomness in hypergraphs},
			journal={Electron. J. Combin.},
			volume={25},
			date={2018},
			number={3},
			pages={Paper No.~3.34, 22},
			review={\MR{3853886}},
			doi={10.37236/7537},
		}

		\bib{cherry}{article}{
			author={Aigner-Horev, Elad},
			author={Levy, Gil},
			title={Tight Hamilton cycles in cherry-quasirandom 3-uniform hypergraphs},
			journal={Combin. Probab. Comput.},
			volume={30},
			date={2021},
			number={3},
			pages={412--443},
			issn={0963-5483},
			review={\MR{4247633}},
			doi={10.1017/s0963548320000486},
		}

		\bib{3uniformpaper}{article}{
			author={Ara\'{u}jo, Pedro},
			author={Piga, Sim\'{o}n},
			author={Schacht, Mathias},
			title={Localized codegree conditions for tight Hamilton cycles in
					3-uniform hypergraphs},
			journal={SIAM J. Discrete Math.},
			volume={36},
			date={2022},
			number={1},
			pages={147--169},
			issn={0895-4801},
			review={\MR{4359272}},
			doi={10.1137/21M1408531},
		}

		\bib{BCL22}{article}{
			author={Balogh, J\'{o}zsef},
			author={Clemen, Felix Christian},
			author={Lidick\'{y}, Bernard},
			title={Hypergraph Tur\'{a}n problems in $\ell_2$-norm},
			conference={
					title={Surveys in combinatorics 2022},
				},
			book={
					series={London Math. Soc. Lecture Note Ser.},
					volume={481},
					publisher={Cambridge Univ. Press, Cambridge},
				},
			isbn={978-1-009-09622-5},
			date={2022},
			pages={21--63},
			review={\MR{4421399}},
			doi={10.1017/9781009093927.003},
		}

		\bib{unifcycles}{article}{
			author={Buci\'{c}, Matija},
			author={Cooper, Jacob W.},
			author={Kr\'{a}\v{l}, Daniel},
			author={Mohr, Samuel},
			author={Munh\'{a} Correia, David},
			title={Uniform Tur\'{a}n density of cycles},
			journal={Trans. Amer. Math. Soc.},
			volume={376},
			date={2023},
			number={7},
			pages={4765--4809},
			issn={0002-9947},
			review={\MR{4608432}},
			doi={10.1090/tran/8873},
		}

		\bib{CGW89}{article}{
			author={Chung, F. R. K.},
			author={Graham, R. L.},
			author={Wilson, R. M.},
			title={Quasi-random graphs},
			journal={Combinatorica},
			volume={9},
			date={1989},
			number={4},
			pages={345--362},
			issn={0209-9683},
			review={\MR{1054011}},
			doi={10.1007/BF02125347},
		}

		\bib{chvatalerdos}{article}{
			author={Chv\'{a}tal, V.},
			author={Erd\H{o}s, P.},
			title={A note on Hamiltonian circuits},
			journal={Discrete Math.},
			volume={2},
			date={1972},
			pages={111--113},
			issn={0012-365X},
			review={\MR{297600}},
			doi={10.1016/0012-365X(72)90079-9},
		}

		\bib{DGHH26}{article}{
			author={Dai, Hanle},
			author={Gan, Luyining},
			author={Han, Jie},
			author={Hu, Jie},
			title={The codegree Tur\'{a}n density of the $3$-uniform tight cycles $C_5$ and~$C_7$},
			date={2026},
			eprint={2612.24708},
		}

		\bib{Er64}{article}{
			author={Erd\H{o}s, P.},
			title={On extremal problems of graphs and generalized graphs},
			journal={Israel J. Math.},
			volume={2},
			date={1964},
			pages={183--190},
			issn={0021-2172},
			review={\MR{183654}},
			doi={10.1007/BF02759942},
		}

		\bib{ErdosSos}{article}{
			author={Erd\H{o}s, P.},
			author={S\'{o}s, Vera T.},
			title={On Ramsey--Tur\'{a}n type theorems for hypergraphs},
			journal={Combinatorica},
			volume={2},
			date={1982},
			number={3},
			pages={289--295},
			issn={0209-9683},
			review={\MR{698654}},
			doi={10.1007/BF02579235},
		}

		\bib{cherry2}{article}{
			author={Gan, Luyining},
			author={Han, Jie},
			title={Hamiltonicity in cherry-quasirandom 3-graphs},
			journal={European J. Combin.},
			volume={102},
			date={2022},
			pages={Paper No.~103457, 7},
			issn={0195-6698},
			review={\MR{4342433}},
			doi={10.1016/j.ejc.2021.103457},
		}

		\bib{HLP25}{article}{
			author={Halfpap, Anastasia},
			author={Lemons, Nathan},
			author={Palmer, Cory},
			title={Positive co-degree density of hypergraphs},
			journal={J. Graph Theory},
			volume={110},
			date={2025},
			number={2},
			pages={209--222},
			issn={0364-9024},
			review={\MR{4946424}},
			doi={10.1002/jgt.23260},
		}

		\bib{randomgraphs}{book}{
			author={Janson, Svante},
			author={\L uczak, Tomasz},
			author={Ruci\'{n}ski, Andrzej},
			title={Random graphs},
			series={Wiley-Interscience Series in Discrete Mathematics and
					Optimization},
			publisher={Wiley-Interscience, New York},
			date={2000},
			pages={xii+333},
			isbn={0-471-17541-2},
			review={\MR{1782847}},
			doi={10.1002/9781118032718},
		}

		\bib{turancycle}{article}{
			author={Kam\v{c}ev, Nina},
			author={Letzter, Shoham},
			author={Pokrovskiy, Alexey},
			title={The Tur\'{a}n density of tight cycles in three-uniform
					hypergraphs},
			journal={Int. Math. Res. Not. IMRN},
			date={2024},
			number={6},
			pages={4804--4841},
			issn={1073-7928},
			review={\MR{4721657}},
			doi={10.1093/imrn/rnad177},
		}

		\bib{LSM22}{article}{
			author={Lang, Richard},
			author={Sanhueza-Matamala, Nicol\'{a}s},
			title={Minimum degree conditions for tight Hamilton cycles},
			journal={J. Lond. Math. Soc. (2)},
			volume={105},
			date={2022},
			number={4},
			pages={2249--2323},
			issn={0024-6107},
			review={\MR{4440536}},
			doi={10.1112/jlms.12561},
		}

		\bib{rinregularity}{article}{
			author={Nagle, Brendan},
			author={R\"{o}dl, Vojt\v{e}ch},
			author={Schacht, Mathias},
			title={Equivalent regular partitions of three-uniform hypergraphs},
			journal={Random Structures Algorithms},
			volume={65},
			date={2024},
			number={4},
			pages={703--718},
			issn={1042-9832},
			review={\MR{4816408}},
			doi={10.1002/rsa.21229},
		}

		\bib{PR}{misc}{
			author={Reiher, Chr.},
			note={Personal communication},
			date={2018},
		}

		\bib{Christiansurvey}{article}{
			author={Reiher, Chr.},
			title={Extremal problems in uniformly dense hypergraphs},
			journal={European J. Combin.},
			volume={88},
			date={2020},
			pages={103117, 22},
			issn={0195-6698},
			review={\MR{4111729}},
			doi={10.1016/j.ejc.2020.103117},
		}

		\bib{5/9}{article}{
			author={Reiher, Chr.},
			author={R\"{o}dl, Vojt\v{e}ch},
			author={Ruci\'{n}ski, Andrzej},
			author={Schacht, Mathias},
			author={Szemer\'{e}di, Endre},
			title={Minimum vertex degree condition for tight Hamiltonian cycles in
					3-uniform hypergraphs},
			journal={Proc. Lond. Math. Soc. (3)},
			volume={119},
			date={2019},
			number={2},
			pages={409--439},
			issn={0024-6115},
			review={\MR{3959049}},
			doi={10.1112/plms.12235},
		}

		\bib{RRS18}{article}{
			author={Reiher, Chr.},
			author={R\"{o}dl, Vojt\v{e}ch},
			author={Schacht, Mathias},
			title={On a generalisation of Mantel's theorem to uniformly dense
					hypergraphs},
			journal={Int. Math. Res. Not. IMRN},
			date={2018},
			number={16},
			pages={4899--4941},
			issn={1073-7928},
			review={\MR{3848224}},
			doi={10.1093/imrn/rnx017},
		}

		\bib{RRSz}{article}{
			author={R\"{o}dl, Vojt\v{e}ch},
			author={Ruci\'{n}ski, Andrzej},
			author={Szemer\'{e}di, Endre},
			title={A Dirac-type theorem for 3-uniform hypergraphs},
			journal={Combin. Probab. Comput.},
			volume={15},
			date={2006},
			number={1-2},
			pages={229--251},
			issn={0963-5483},
			review={\MR{2195584}},
			doi={10.1017/S0963548305007042},
		}

		\bib{RRSz2}{article}{
			author={R\"{o}dl, Vojt\v{e}ch},
			author={Ruci\'{n}ski, Andrzej},
			author={Szemer\'{e}di, Endre},
			title={An approximate Dirac-type theorem for~$k$-uniform hypergraphs},
			journal={Combinatorica},
			volume={28},
			date={2008},
			number={2},
			pages={229--260},
			issn={0209-9683},
			review={\MR{2399020}},
			doi={10.1007/s00493-008-2295-z},
		}

		\bib{countinglemma}{article}{
			author={R\"{o}dl, Vojt\v{e}ch},
			author={Schacht, Mathias},
			title={Regular partitions of hypergraphs: counting lemmas},
			journal={Combin. Probab. Comput.},
			volume={16},
			date={2007},
			number={6},
			pages={887--901},
			issn={0963-5483},
			review={\MR{2351689}},
			doi={10.1017/s0963548307008565},
		}

		\bib{hypregularity}{article}{
			author={R\"{o}dl, Vojt\v{e}ch},
			author={Schacht, Mathias},
			title={Regular partitions of hypergraphs: regularity lemmas},
			journal={Combin. Probab. Comput.},
			volume={16},
			date={2007},
			number={6},
			pages={833--885},
			issn={0963-5483},
			review={\MR{2351688}},
			doi={10.1017/s0963548307008553},
		}

		\bib{Towsner}{article}{
			author={Towsner, Henry},
			title={$\sigma$-algebras for quasirandom hypergraphs},
			journal={Random Structures Algorithms},
			volume={50},
			date={2017},
			number={1},
			pages={114--139},
			issn={1042-9832},
			review={\MR{3583029}},
			doi={10.1002/rsa.20641},
		}

		\bib{Wu22}{article}{
			author={Wu, Zhuo},
			title={Positive co-degree Tur\'{a}n number for~$C_5$ and~$C_5^{-}$},
			journal={J. Graph Theory},
			volume={109},
			date={2025},
			number={1},
			pages={25--30},
			issn={0364-9024},
			review={\MR{4879217}},
			doi={10.1002/jgt.23206},
		}

	\end{biblist}
\end{bibdiv}
\end{document}